\documentclass[12pt,a4paper,reqno]{amsart}

\usepackage[utf8]{inputenc}

\usepackage{mathptmx} 
\DeclareMathAlphabet{\mathcal}{OMS}{cmsy}{m}{n}
\usepackage{amsmath,amssymb,amsthm,amsfonts}
\usepackage{latexsym}
\usepackage{mathrsfs}
\usepackage{bbm}

\usepackage{titlesec}
\usepackage[table]{xcolor}

\usepackage{url}

\usepackage{graphicx}

\usepackage{graphicx}
\usepackage[pdfencoding=auto,colorlinks,allcolors=blue]{hyperref}
\usepackage{todonotes}

\usepackage{enumitem}
\usepackage{bm}

\usepackage[nameinlink]{cleveref}

\newtheorem{thm}{Theorem}[section]
\newtheorem{cor}[thm]{Corollary}
\newtheorem{lem}[thm]{Lemma}
\newtheorem{prop}[thm]{Proposition}

\crefname{thm}{Theorem}{Theorems}
\crefname{lem}{Lemma}{Lemmas}
\crefname{cor}{Corollary}{Corollaries}
\crefname{prop}{Proposition}{Propositions}

\theoremstyle{definition}
\newtheorem{defn}[thm]{Definition}
\newtheorem{rem}[thm]{Remark}
\newtheorem{ex}[thm]{Example}
\newtheorem{ass}[thm]{Assumption}

\crefname{rem}{Remark}{Remarks}
\crefname{ass}{Assumption}{Assumptions}
\crefname{defn}{Definition}{Definitions}
\crefname{ex}{Example}{Examples}

\makeatletter
\@for\@tmpenv:={cor,lem,prop,defn,rem,ex,ass}\do{%
  \edef\@tmp{\noexpand\AddToHook{env/\@tmpenv/begin}{\noexpand\crefalias{thm}{\@tmpenv}}}\@tmp}
\AddToHook{cmd/appendix/after}{\crefalias{section}{appendix}\crefalias{subsection}{subappendix}}
\makeatother

\numberwithin{equation}{section}

\titleformat{\section}{\normalfont\bfseries\centering}{\thesection.}{.25em}{}
\titleformat{\subsection}{\normalfont\bfseries}{\thesubsection.}{.25em}{}
\titleformat{\subsubsection}{\normalfont\it}{\thesubsubsection.}{.25em}{}
\titleformat{\title}{\normalfont\it}{\thesubsubsection.}{.25em}{}
\titlespacing{\section}{0pt}{*4}{*1.5}
\titlespacing{\subsection}{0pt}{*4}{*0.5}

\allowdisplaybreaks

\usepackage{dsfont}

\newcommand{\wh}{\widehat}

\newcommand{\supp}{\operatorname{supp}}
\newcommand{\rank}{\operatorname{rank}}
\DeclareMathOperator*{\argmin}{arg\,min}

\newcommand{\N}{\ensuremath{\mathbb N}}    

\newcommand{\calF}{\mathcal F}         
         
\newcommand{\calH}{\mathcal H}

\newcommand{\calK}{\mathcal K}         
\newcommand{\calL}{\mathcal L}         
         
\newcommand{\calN}{\mathcal N}         
\newcommand{\calO}{\mathcal O}

\newcommand{\calS}{\mathcal S}         
\newcommand{\calT}{\mathcal T}         
\newcommand{\calU}{\mathcal U}         
\newcommand{\calV}{\mathcal V}         
         
\newcommand{\calX}{\mathcal X}         
\newcommand{\calY}{\mathcal Y}

         \newcommand{\bN}{\mathbb N}

         \newcommand{\bR}{\mathbb R}
         
         \newcommand{\bT}{\mathbb T}

         \newcommand{\bZ}{\mathbb Z}

\newcommand{\veps}{\varepsilon}

\newcommand{\bbK}{\mathbf{K}}

\newcommand{\linspan}{\operatorname{span}}

\newcommand{\codim}{\operatorname{codim}}

\newcommand{\hmix}{H_\mathrm{mix}}

\newcommand{\bsPhi}{\boldsymbol{\Phi}}
\newcommand{\bsPsi}{\boldsymbol{\Psi}}

\newcommand{\bsalpha}{{\boldsymbol{\alpha}}}
\newcommand{\bsbeta}{{\boldsymbol{\beta}}}
\newcommand{\bsgamma}{{\boldsymbol{\gamma}}}
\newcommand{\bsA}{\mathbf{A}}
\newcommand{\bsb}{\mathbf{b}}
\newcommand{\bsf}{\mathbf{f}}

\usepackage[foot]{amsaddr}

\title[Koopman operator recovery in terms of $n$-widths]{Recovery guarantees for the Koopman operator in terms of $n$-widths}

\author[M.\,Hertel]{Maximiliano Hertel$^{1}$}
\address{$^1$Institute of Mathematics,
Technische Universit\"at Ilmenau, Germany
(\textsc{\{maximiliano.hertel, friedrich.philipp, karl.worthmann\}@tu-ilmenau.de}).}%
\author[F.\,M.\,Philipp]{Friedrich M.~Philipp$^{1}$}
\author[M.\,Schaller]{Manuel Schaller$^{2}$}
\address{$^2$Faculty of Mathematics, Chemnitz University of Technology, Germany (\textsc{\{manuel.schaller, tino.ullrich\}@math.tu-chemnitz.de}).}%
\author[T.\,Ullrich]{Tino Ullrich$^{2}$}
\author[K.\,Worthmann]{Karl Worthmann$^{1}$}

\thanks{M. Hertel gratefully acknowledges funding by Carl-Zeiss-Stiftung, project KI-MSO-O: AI-supported analysis, modeling and synthesis (design) of organoids, P2024-02-019. F.\ M. Philipp is thankful for the support of the German Research Foundation (DFG), project number 554600805. 
K.\ Worthmann gratefully acknowledges funding by the DFG, project ALeSCo: Active Learning for Systems and Control, project number 535860958.}

\begin{document}
\begin{abstract}
    We bound the error of extended dynamic mode decomposition (EDMD), a widely used data-driven approximation of the Koopman operator, in terms of $n$-widths from approximation theory.
    If the reproducing kernel Hilbert space (RKHS) underlying kernel EDMD is Koopman-invariant, we show that there exist sets of at most $2n$ sampling points for which the uniform error is bounded, up to a constant, by the Gelfand width, and the $L_2$-error by the Kolmogorov width of the RKHS unit ball in the uniform norm.
    The key observations are that EDMD amounts to sampling recovery of Koopman images, and that the RKHS-orthogonal projection is optimal among all linear recovery operators using the same samples, so that recent sampling recovery bounds transfer directly.
    For surjective dynamics, matching lower bounds show that kernel EDMD is rate-optimal in the uniform norm among all sample-based algorithms, provided that the Gelfand widths decay regularly.
    For Sobolev spaces, we transfer width estimates from periodic to nonperiodic domains and obtain explicit rates for isotropic smoothness of arbitrary real order, where invariance holds under sufficiently smooth dynamics, and for dominating mixed smoothness, where we quantify the loss of smoothness under composition by an interaction degree of the dynamics, with polynomial orders independent of the dimension.
    Finally, without any mapping assumptions on the RKHS, we analyze a decoupled approximant that separates cheap observable values from expensive snapshot pairs; given enough observable values, its error is governed by the Kolmogorov width of the Koopman image of the RKHS unit ball.
\end{abstract}

\maketitle
\smallskip
\noindent\textbf{Keywords.}
Extended dynamic mode decomposition (EDMD), Gelfand widths, kernel EDMD, Kolmogorov widths, Koopman operator, mixed-smoothness spaces, RKHS, error bounds, sampling recovery.

\smallskip
\noindent \textbf{Mathematics subject classifications.}     
37C30, 
41A25, 
41A46, 
41A65, 
46E22, 
47B33.

\section{Introduction}\label{s:intro}
In recent years, the Koopman operator has become an established tool for the data-driven analysis, modeling, and control of dynamical systems, see, e.g., \cite{Mezi05,Mezi13,KlusNusk20:MOR-SysId-control}, the textbook \cite{MaurSusu20:textbook} and the surveys \cite{BrunBudi22:survey,StraWort26}. For a nonlinear map $T:\Omega\to\Omega$ on $\Omega\subset\bR^d$ generating the dynamics $x_{k+1}=T(x_k)$, the Koopman operator $\calK f=f\circ T$ acts linearly on observables $f:\Omega\to\bR$. This trades the nonlinearity of $T$ for linearity on an infinite-dimensional function space, such that linear tools from approximation and spectral theory, e.g., for prediction, spectral analysis via eigenfunctions and modes, or controller design, become available once $\calK$ is learned from data. In practice, this requires a finite-dimensional approximation of $\calK$. A widely used method for this purpose is extended dynamic mode decomposition (EDMD) \cite{WillKevr15,Colb24:multiverse}, which fits a matrix representation of $\calK$ on a dictionary of observables by least squares on snapshot pairs $(x_i,T(x_i))$. Its kernel variant, kernel EDMD \cite{WillRowl:kEDMD,KlusNusk20:kernel,MollKlus22:KME}, uses as dictionary the kernel functions of a reproducing kernel Hilbert space (RKHS) $\calH$ centered at the data points. A central question is how accurately $\calK$ can be recovered from finitely many samples, and which property of the problem determines the achievable rate. Intuitively, the answer should be dictated by how well the observables and their Koopman images can be approximated from point values. The aim of this work is to make this statement rigorous and quantitative in terms of $n$-widths from approximation theory.

Error bounds for kernel EDMD have been established under various assumptions. In \cite{Koeh2025}, uniform error bounds are derived under the assumption that the Koopman operator leaves a Sobolev RKHS invariant, which is verified for sufficiently smooth dynamics, and the rates follow from fill-distance estimates for kernel interpolation. Results for stochastic dynamics are provided in \cite{PhilScha24:ACHA,Hert2025}. In kernel approximation, bounds on the interpolation error are classically formulated in terms of the fill distance of the sampling points \cite{Wend2004}, and the $P$-greedy algorithm constructs sampling points with provable uniform convergence rates \cite{DeVorePetrova2013:greedy_reduced_bases,SantinHaasdonk2017:P-greedy}, which were recently related to Gelfand widths \cite{NeumayerPozharskaUllrich2026:greedy_sampling_uniform}. More generally, the recovery of functions from point values has recently seen substantial progress in approximation theory: linear algorithms using $2n$ suitably chosen samples are, up to constants, as good as the benchmarks given by Kolmogorov and Gelfand $n$-widths \cite{BartelSchaeferUllrich2023:constr_subsampling_recovery,Krie2025:l2_journal,Krie2026,UllrichNeumayer2026:sharp_bound_gelfand}. To the best of our knowledge, these results have not yet been exploited for Koopman operator approximation. Moreover, the available kernel EDMD bounds depend on the particular kernel and on the geometry of the sampling points, and they hinge on the invariance of the RKHS under the Koopman operator, which fails in general, e.g., for spaces of dominating mixed smoothness. In this paper, we bring these results to bear on Koopman operator approximation and remove the invariance assumption in two steps.

\noindent\textbf{Kolmogorov and Gelfand widths as benchmark.}
For the unit ball $B_\calH$ of an RKHS $\calH\hookrightarrow C_b(\Omega)$, the \emph{Kolmogorov width} and the \emph{Gelfand width}
\begin{align*}
    d_n(B_\calH)_\infty := \inf_{V\in\calV_n(C_b(\Omega))}\,\sup_{f\in B_\calH}\,\inf_{g\in V}\|f-g\|_\infty,
    \qquad
    c_n(B_\calH)_\infty := \inf_{\substack{A\in\calL(\calH,\bR^n)\\ \psi:\bR^n\to C_b(\Omega)}}\,\sup_{f\in B_\calH}\|f-\psi(Af)\|_\infty
\end{align*}
answer two optimality questions, cf.\ \Cref{s:kolm_approach}. The Kolmogorov width is the best worst-case error achievable by \emph{any} $n$-dimensional linear space, even if $f$ is completely known. The Gelfand width is the best worst-case error of \emph{any} algorithm, linear or not, that uses $n$ linear measurements of $f$. 
Since point evaluations are particular linear measurements, no reconstruction method based on $n$ samples can achieve a worst-case error smaller than $c_n(B_\calH)_\infty$. Both quantities depend only on $\calH$, and they tend to zero whenever $\calH$ is compactly embedded into $C_b(\Omega)$.

\noindent\textbf{Main idea and main result.}
Given a set $X$ of data points $x_1,\ldots,x_m\in\Omega$ and their images $T(x_1),\ldots,T(x_m)$, kernel EDMD approximates $\calK f$ in matrix form by
\begin{align*}
    \wh\calK f \;=\; \bsPhi_X^\top\,\mathbf K_X^{-1}\mathbf K_{T(X),X}\,\mathbf K_X^{-1}\bsf_X,
\end{align*}
with the kernel matrices and vectors
\begin{align*}
    \mathbf K_X&=\big[k(x_i,x_j)\big]_{i,j=1}^m, &
    \mathbf K_{T(X),X}&=\big[k(T(x_i),x_j)\big]_{i,j=1}^m,\\
    \bsf_X&=\big[f(x_i)\big]_{i=1}^m, &
    \bsPhi_X&=\big[k(x_i,\cdot)\big]_{i=1}^m,
\end{align*}
where the kernel EDMD matrix $\mathbf K_X^{-1}\mathbf K_{T(X),X}$ represents the compression of $\calK$ onto the span $V_X$ of the kernel functions $k(x_i,\cdot)$, cf.\ \eqref{e:kedmd_formula}. The structural observation behind this formula is that $\wh\calK=P_X\calK P_X$, where $P_X$ is the $\calH$-orthogonal projection onto $V_X$, i.e., kernel interpolation on $X$. Among all linear recovery operators that only use the values of $f$ on $X$, $P_X$ is optimal in the worst case over $B_\calH$, for every error norm in which $\calH$ is continuously embedded (\Cref{thm:rkhs_proj_optimality}). Hence, sampling recovery bounds translate directly into kernel EDMD bounds (\Cref{cor:sampling_recovery_kedmd_bound}). Combined with the sharp bound on linear sampling numbers from \cite{UllrichNeumayer2026:sharp_bound_gelfand}, this shows that kernel interpolation with $2n$ well-chosen points is as good as the best algorithm using $n$ arbitrary linear measurements: $\|I-P_X\|_{\calH\to C_b(\Omega)}\le 2\,c_n(B_\calH)_\infty$ (\Cref{prop:gelfand_proj_error,rem:gelfand_proj_optimal}). In $L_2(\mu)$, the error is even controlled by the Kolmogorov width (\Cref{t:Kolmogorov_L2}). Consequently, if $\calK\calH\subset\calH$, there exist sets $X$ of at most $2n$ points such that
\begin{align*}
    \|\calK - P_X\calK P_X\|_{\calH\to C_b(\Omega)}
    &\le 2\bigl(1+\|\calK\|_{\calH\to\calH}\bigr)\, c_n(B_\calH)_\infty,\\
    \|\calK - P_X\calK P_X\|_{\calH\to L_2(\mu)}
    &\le 58\sqrt{\mu(\Omega)}\,\bigl(\|\calK\|_{L_2(\mu)\to L_2(\mu)}+\|\calK\|_{\calH\to\calH}\bigr)\, d_n(B_\calH)_\infty
\end{align*}
for every finite measure $\mu$ satisfying \Cref{ass:measure} (\Cref{t:Kolmogorov_Koopman_bound}). Hence, the achievable error of kernel EDMD is governed by the intrinsic approximation complexity of the RKHS rather than by the geometry of the sampling points. These are existence results: they guarantee suitable sampling sets, but do not prescribe their construction.

For surjective dynamics, we additionally establish the lower bound
\[
    \inf_{\substack{X\subset\Omega\\ |X|=2n}}
    \|\calK-P_X\calK P_X\|_{\calH\to C_b(\Omega)}
    \ge c_{2n}(B_\calH)_\infty.
\]
Thus, whenever $c_{2n}(B_\calH)_\infty\asymp c_n(B_\calH)_\infty$, kernel EDMD achieves the optimal uniform convergence rate among all recovery algorithms using $2n$ observable samples, including nonlinear algorithms and algorithms with full knowledge of the dynamics (\Cref{rem:koopman_width_optimality}).

We apply this framework in three settings that are motivated by typical situations in applications.
\begin{enumerate}[label=(\roman*)]
    \item \textbf{Smooth dynamics: isotropic Sobolev spaces.} Isotropic Sobolev spaces $H^s(\Omega)$, $s>d/2$, are the native spaces of the widely used Matérn and Wendland kernels, and they are invariant under the Koopman operator of sufficiently smooth dynamics \cite{Koeh2025}, so that the bounds above apply directly. We transfer the classical width estimates from the torus to bounded Lipschitz domains (\Cref{thm:kolm_width_transfer_sobolev_new_cutoff}) and obtain, for arbitrary real $s>d/2$ and suitable sets of at most $2n$ points,
    \begin{align*}
        \|\calK - P_X\calK P_X\|_{H^s(\Omega)\to C_b(\Omega)} \lesssim n^{-s/d+1/2},
        \qquad
        \|\calK - P_X\calK P_X\|_{H^s(\Omega)\to L_2(\mu)} \lesssim n^{-s/d}
    \end{align*}
    (\Cref{c:Kolmogorov_Koop_sobol_kEDMD}); see \Cref{rem:sobolev_projection_comparison} for a comparison with fill-distance and $P$-greedy bounds.

    \item \textbf{High-dimensional dynamics: mixed smoothness.} The rates in (i) deteriorate with the dimension $d$, which is prohibitive for, e.g., spatially discretized PDEs. Sobolev spaces of dominating mixed smoothness $\hmix^s(\Omega)$ have widths whose polynomial order does not depend on $d$ \cite{Dung2018}, but they are in general not invariant under $\calK$ (\Cref{ex:hmix_invariance_counterex}). We quantify the loss of mixed smoothness by the interaction degree $m(T)\in\{1,\ldots,d\}$, the maximal number of variables on which a single component of $T$ depends (\Cref{def:interact_degree_mixing_order}), and prove $\calK\hmix^{j\,m(T)}(\Omega)\subset\hmix^{j}(\Omega)$ (\Cref{t:koop_hmix_inclusion_mixed_order}). For instance, an explicit Euler discretization of a semilinear heat equation has $m(T)=3$ independently of the number of grid points (\Cref{ex:mixed_order_examples}). With separate sets $X_1$, $X_2$ of $2n_1$ and $2n_2$ points, we obtain
    \begin{align*}
        \|\calK - P_{X_2}\calK P_{X_1}\|_{\hmix^{j\,m(T)}(\Omega)\to C_b(\Omega)}
        &\lesssim n_1^{-j\,m(T)+1/2}(\log n_1)^{(d-1)j\,m(T)} \\
        &\quad + n_2^{-j+1/2}(\log n_2)^{(d-1)j}
    \end{align*}
    (\Cref{t:koop_kEDMD_bounds_hmix_mixed_order}), together with an analogous $L_2(\mu)$-bound in terms of Kolmogorov widths.

    \item \textbf{A decoupled approximant for expensive snapshots.} In applications, 
        the two kinds of data entering kernel EDMD differ strongly in cost. Values $f(x_1),\ldots,f(x_m)$ of an observable are cheap, since $f$ is chosen by the user and evaluating it requires no knowledge of the dynamics. Each snapshot pair $(y_i,T(y_i))$, in contrast, requires running a simulation or an experiment. Kernel EDMD couples both through the same set $X$: in the matrix form above, every point $x_i\in X$ also enters through $T(x_i)$ in $\mathbf K_{T(X),X}$, so that every additional point costs an additional snapshot. We therefore analyze the decoupled approximant $S_{V_\ell,Y_L}\calK P_{X_m}$ (\Cref{def:decoupled_approx}), which uses many cheap values on $X_m$ and only few snapshots on $Y_L$. For $m=2n$ and $L=2\ell$,
    \begin{align*}
        \bigl\|\calK - S_{V_\ell,Y_L}\calK P_{X_m}\bigr\|_{\calH\to C_b(\Omega)}
        \le 59\sqrt{\ell}\,\Bigl(d_\ell\bigl(\calK B_\calH\bigr)_\infty + 2\,c_n\bigl(B_\calH\bigr)_\infty\Bigr),
    \end{align*}
    and an analogous $L_2(\mu)$-bound holds without the factor $\sqrt \ell$ (\Cref{c:decoupled_widths}). Since increasing $n$ requires no additional snapshots, the error is eventually governed by the Kolmogorov width of $\calK B_\calH$, which never exceeds $d_\ell(B_\calH)_\infty$ (\Cref{r:decoupled_cost}). As a by-product, this bound only requires $T$ to be continuous and holds without any invariance or inclusion property of $\calH$, which is hard to verify for unknown dynamics.
\end{enumerate}

\noindent\textbf{Outline.}
\Cref{s:setup} formulates EDMD as sampling recovery of Koopman images, recalls the optimality of $P_X$ and states the basic error decompositions. \Cref{s:kolm_approach} contains the projection and kernel EDMD bounds via $n$-widths under invariance and inclusion, and \Cref{s:decoupled} treats the decoupled approximant. Since this part only relies on the abstract results of \Cref{s:setup,s:kolm_approach}, we present it before the
applications. \Cref{s:sobolev_example,s:hmix_example} make the bounds explicit for isotropic and mixed smoothness Sobolev spaces, i.e., for the settings (i) and (ii). \Cref{s:conclusion} concludes the paper, and technical proofs are collected in \Cref{app:proof_material}.

\noindent\textbf{Notation.} 
We write $\bN := \{1, 2, \dots\}$ and $\bN_0 := \bN \cup \{0\}$.
For a normed space $(\calX, \| \cdot \|_\calX)$, we write $B_\calX = \{f \in \calX: \|f \|_\calX \leq 1 \}$ for its closed unit ball. We write $\calL(\calX, \calY)$ for the set of bounded linear operators between Banach spaces $\calX$ and $\calY$. Given a (linear) operator $\calT \in \calL(\calX, \calY)$, we denote its operator norm by $\|\calT \|_{\calX \to \calY} := \sup_{f \in B_\calX} \| \calT f \|_\calY$.  The notation $\calH \hookrightarrow \calX$ denotes that the space~$\calH$ is continuously embedded in~$\calX$. Given $\Omega \subset \bR^d$, $C_b(\Omega)$ denotes the (Banach) space of bounded continuous functions $f: \Omega \to \bR$ equipped with the uniform norm $\|f \|_{C_b(\Omega)} = \|f \|_\infty = \sup_{x \in \Omega} |f(x)|$. As is usual, approximation errors in uniform norm are also referred to as $L_\infty$-errors throughout. When clear from context, we suppress the domain $\Omega$ in notations like $L_2(\mu)$ with measure $\mu$ on $\Omega$ and in operator norm indices, writing for instance $\| \calT \|_{\calH \to C_b}$ for the operator norm of $\calT: \calH \to C_b(\Omega)$.

\section{EDMD as sampling recovery of the Koopman operator}\label{s:setup}

In this section, we recall extended dynamic mode decomposition (EDMD) as a least-squares regression problem for the Koopman operator and show that it amounts to sampling recovery of the Koopman images of the dictionary functions. All approximants analyzed in this paper are instances of EDMD for particular choices of dictionaries and data, cf.\ \Cref{tab:edmd_instances}. Moreover, their errors decompose into two sampling recovery errors, one in the domain and one in the range of the Koopman operator, which we bound in terms of $n$-widths in the subsequent sections.

Let $\Omega\subset\bR^d$ be a bounded domain and let $T:\Omega\to\Omega$ be a continuous map generating the discrete-time dynamics
\begin{align*}
    x_{k+1}=T(x_k), \qquad k\geq 0.
\end{align*}
On a suitable space $\calF$ of real-valued functions on $\Omega$, the associated \emph{Koopman operator} is the composition operator
\begin{align}\label{eq:koopman_identity}
    \calK: \calF \to \widetilde \calF, \quad \calK f=f\circ T,
\end{align}
where $\widetilde \calF$ denotes a suitable target space. If $\calF = \widetilde{\calF}$, the space $\calF$ is called \emph{Koopman-invariant}. Even for nonlinear dynamics $T$, the operator $\calK$ is linear, but in general infinite-dimensional. A particular choice is the space $C_b(\Omega)$ of bounded continuous functions on $\Omega$. Since $T$ is continuous, $f\in C_b(\Omega)$ implies $\calK f\in C_b(\Omega)$ with $\|\calK f\|_\infty\le\|f\|_\infty$, i.e., $\calK : C_b(\Omega)\to C_b(\Omega)$ is a linear contraction. Throughout, we assume that point evaluations $f(x)$ are well-defined. In particular, for $f \in L_2(\Omega)$ we always consider a suitable (e.g., if applicable, continuous) representative of its equivalence class.

\subsection{EDMD as a regression problem for the Koopman operator}\label{subs:setup_edmd_sampl_recov}

EDMD \cite{WillKevr15,Colb24:multiverse} approximates the action of $\calK$ on a finite \emph{dictionary} of linearly independent observables $\psi_1,\ldots,\psi_n\in\calF$, which span the space $V=\linspan\{\psi_1,\ldots,\psi_n\}$. We write $\bsPsi=[\psi_j]_{j=1}^n$, such that $\bsPsi^\top\bsalpha=\sum_{j=1}^n\alpha_j\psi_j$ for $\bsalpha\in\bR^n$. The data consist of snapshot pairs $(x_i,T(x_i))$, $i=1,\ldots,m$, on a set $X=\{x_1,\ldots,x_m\}\subset\Omega$ of pairwise distinct points and enter through the data matrices
\begin{align}\label{e:edmd_data_matrices}
    \bsPsi_X = \bigl[\psi_j(x_i)\bigr]_{i,j=1}^{m,n}, \qquad
    \bsPsi_{T(X)} = \bigl[\psi_j(T(x_i))\bigr]_{i,j=1}^{m,n} = \bigl[(\calK\psi_j)(x_i)\bigr]_{i,j=1}^{m,n} \in\bR^{m\times n}.
\end{align}
EDMD seeks a matrix $\mathbf M\in\bR^{n\times n}$ such that $\calK\psi_j = \psi_j\circ T\approx\sum_{l=1}^n M_{lj}\psi_l$ for $j=1,\ldots,n$, where the approximation is understood in the least-squares sense on the data, i.e.,
\begin{align}\label{e:edmd_regression}
    \min_{\mathbf M\in\bR^{n\times n}}\;\sum_{j=1}^n\sum_{i=1}^m\Bigl|(\calK\psi_j)(x_i)-\sum_{l=1}^n M_{lj}\,\psi_l(x_i)\Bigr|^2
    = \min_{\mathbf M\in\bR^{n\times n}}\;\bigl\|\bsPsi_{T(X)}-\bsPsi_X\mathbf M\bigr\|_F^2 .
\end{align}
If $\bsPsi_X$ has full column rank, i.e., $\rank\bsPsi_X=n$, which requires $m\geq n$, the unique minimizer is the \emph{EDMD matrix} $\mathbf M_X=\bsPsi_X^\dagger\bsPsi_{T(X)}$, where $\bsA^\dagger$ denotes the Moore--Penrose pseudoinverse of a matrix $\bsA$. This is the matrix computed by EDMD in \cite[Section 2.2]{WillKevr15}, where it is written in the equivalent form $(\bsPsi_X^\top\bsPsi_X)^\dagger\,\bsPsi_X^\top\bsPsi_{T(X)}$. We note that only the values of the dictionary functions at the data points and their propagated values $\psi_j(T(x_i))$ are required, where the latter may also be observed directly along trajectories.

The regression problem \eqref{e:edmd_regression} decouples into $n$ independent least-squares problems, one for each column of $\mathbf M$. The $j$-th problem approximates the Koopman image $\calK\psi_j$ by an element of $V$ using only its values at the data points. This is a well-studied recovery problem in approximation theory, which leads to the following operator.

\begin{defn}[Sampling recovery operator]\label{def:sampling_recovery_operator}
    Let $V=\linspan\{\psi_1,\ldots,\psi_n\}$ and $X=\{x_1,\ldots,x_m\}\subset\Omega$ with $\rank\bsPsi_X=n$. The \emph{sampling recovery operator}, or (unweighted) \emph{least-squares operator}, is given by
    \begin{align}\label{eq:def_sampling_recovery_operator_new}
        S_{V,X}:\calF\to V,\qquad S_{V,X}f=\argmin_{g\in V}\sum_{i=1}^m|f(x_i)-g(x_i)|^2=\bsPsi^\top\bsPsi_X^\dagger\bsf_X,
    \end{align}
    where $\bsf_X=[f(x_i)]_{i=1}^m\in\bR^m$ denotes the vector of samples of $f$.
\end{defn}

The operator $S_{V,X}$ is linear, depends on $f$ only through the samples $\bsf_X$, and reproduces $V$, i.e., $S_{V,X}g=g$ for all $g\in V$. Moreover, $S_{V,X}$ is the orthogonal projection onto $V$ with respect to the inner product of $L_2(\mu_X)$ with the empirical measure $\mu_X=\frac1m\sum_{i=1}^m\delta_{x_i}$, where $\delta_x$ denotes the Dirac measure at $x\in\Omega$. In this sense, $S_{V,X}$ is the empirical counterpart of the orthogonal projection onto $V$ that underlies a Galerkin approximation of $\calK$. If the data points are drawn from a distribution with density $\rho$, the EDMD matrix converges almost surely to the matrix of the Galerkin approximation in $L_2(\rho)$ as $m\to\infty$, cf.\ \cite[Section 2.3]{WillKevr15}.

Comparing \eqref{e:edmd_regression} with \eqref{eq:def_sampling_recovery_operator_new} column by column yields $S_{V,X}\calK\psi_j=\bsPsi^\top\bsPsi_X^\dagger(\calK\psi_j)_X=\bsPsi^\top\mathbf M_X\mathbf e_j$, where $\mathbf e_j$ denotes the $j$-th unit vector. By linearity, we obtain
\begin{align*}
    S_{V,X}\calK\,\bsPsi^\top\bsalpha=\bsPsi^\top\mathbf M_X\bsalpha \qquad\text{for all }\bsalpha\in\bR^n,
\end{align*}
i.e., the EDMD matrix is the matrix representation of the compression $S_{V,X}\calK|_V:V\to V$ with respect to the basis $\psi_1,\ldots,\psi_n$. Hence, EDMD is sampling recovery of the Koopman images of the dictionary functions. To apply it to an observable $f\in\calF$ that does not lie in $V$, one first recovers $f$ from its samples, which yields the EDMD approximant
\begin{align}\label{e:edmd_approximant}
    \wh\calK_{\mathrm{EDMD}}=S_{V,X}\calK S_{V,X}:\calF\to V,\qquad
    \wh\calK_{\mathrm{EDMD}}f=\bsPsi^\top\mathbf M_X\bsPsi_X^\dagger\bsf_X=\bsPsi^\top\bsPsi_X^\dagger\bsPsi_{T(X)}\bsPsi_X^\dagger\bsf_X .
\end{align}
More generally, the observable and its Koopman image may be recovered with different dictionaries and from different data. To this end, let $V_\mathrm{dom}=V$ and $X$ be as above, and let $V_\mathrm{ran}=\linspan\{\widetilde\psi_1,\ldots,\widetilde\psi_k\}$, $\widetilde\bsPsi=[\widetilde\psi_l]_{l=1}^k$ and $Y=\{y_1,\ldots,y_L\}\subset\Omega$ with $\rank\widetilde\bsPsi_Y=k$. Then the approximant
\begin{align}\label{e:edmd_general}
    \wh\calK = S_{V_\mathrm{ran},Y}\,\calK\,S_{V_\mathrm{dom},X}:\calF\to V_\mathrm{ran},\qquad
    \wh\calK f=\widetilde\bsPsi^\top\,\widetilde\bsPsi_Y^\dagger\,\bsPsi_{T(Y)}\,\bsPsi_X^\dagger\,\bsf_X,
\end{align}
with $\bsPsi_{T(Y)}=[\psi_j(T(y_i))]_{i,j=1}^{L,n}$, only requires the values of $f$ on $X$ and the snapshot pairs $(y_i,T(y_i))$, $i=1,\ldots,L$. The EDMD approximant \eqref{e:edmd_approximant} is recovered for $V_\mathrm{ran}=V_\mathrm{dom}$ and $Y=X$. This choice is common for dynamical systems, since the resulting approximant maps $V$ into itself and can be iterated for multi-step predictions \cite{Hert2025}. Different spaces in domain and range allow us to account for a loss of regularity under $\calK$, cf.\ \Cref{s:hmix_example}, or for a gain of regularity \cite{Hert2026:ceo_regularity}. Moreover, separating $X$ and $Y$ distinguishes two kinds of data, namely values of the observable, which require no knowledge of the dynamics, and snapshot pairs, each of which requires an evaluation of the dynamics, cf.\ \Cref{s:decoupled}.

By linearity, the error of the approximant \eqref{e:edmd_general} decomposes as
\begin{align}\label{e:edmd_error_decomposition}
    \calK-S_{V_\mathrm{ran},Y}\,\calK\,S_{V_\mathrm{dom},X}
    =\calK\bigl(I-S_{V_\mathrm{dom},X}\bigr)+\bigl(I-S_{V_\mathrm{ran},Y}\bigr)\calK\,S_{V_\mathrm{dom},X}.
\end{align}
The first term is the recovery error of the observable in the domain, propagated by $\calK$, and the second term is the recovery error of the Koopman image of the recovered observable in the range. Hence, error bounds for EDMD rest on two ingredients, namely bounds on sampling recovery errors of the form $I-S_{V,X}$ in suitable norms, and mapping properties of $\calK$ that determine the function spaces in which the observables and their Koopman images lie. The first ingredient is the subject of sampling recovery in approximation theory, which we exploit in \Cref{s:kolm_approach}. Both ingredients depend on the choice of the dictionaries. Common choices are, e.g., polynomials, Fourier modes, radial basis functions or spectral elements, cf.\ \cite[Section 3]{WillKevr15}. In kernel EDMD, the dictionary consists of kernel functions centered at the data points, see \Cref{subs:setup_kedmd}. All approximants analyzed in this paper use such kernel dictionaries in the domain and differ in the range, as summarized in \Cref{tab:edmd_instances}.
\begin{table}[ht]
    \centering
    \caption{Instances of the approximant \eqref{e:edmd_general} considered in this paper. The columns ``Domain'' and ``Range'' list the dictionary and the data used for the recovery in the domain and in the range of $\calK$, respectively.}
    \label{tab:edmd_instances}
    \renewcommand{\arraystretch}{1.25}
    \begin{tabular}{|l|l|l|l|c|}
        \hline
        \rowcolor{gray!10}
        Approximant & Domain & Range & Assumption on $\calK$ & Section \\
        \hline
        $S_{V,X}\,\calK\,S_{V,X}$ (EDMD) & $V$, $X$ & $V$, $X$ & none & \ref{subs:setup_edmd_sampl_recov} \\
        $P_X\,\calK\,P_X$ (kernel EDMD) & $V_X$, $X$ & $V_X$, $X$ & $\calK\calH\subset\calH$ & \ref{s:kolm_approach}, \ref{s:sobolev_example} \\
        $P_{X_2}\,\calK\,P_{X_1}$ & $V_{X_1}$, $X_1$ & $V_{X_2}$, $X_2$ & $\calK\calH_1\subset\calH_2$ & \ref{s:kolm_approach}, \ref{s:hmix_example} \\
        $S_{V_\ell,Y_L}\,\calK\,P_{X_m}$ (decoupled) & $V_{X_m}$, $X_m$ & $V_\ell$, $Y_L$ & none & \ref{s:decoupled} \\
        \hline
    \end{tabular}
\end{table}

\subsection{Kernel EDMD and optimality of orthogonal projection in RKHS}\label{subs:setup_kedmd}
Since EDMD relies on point evaluations of observables, it is natural to require that point evaluation is continuous, which leads to the notion of a \emph{reproducing kernel Hilbert space} (RKHS) \cite{Aronszajn1950RKHS}. An RKHS $(\calH,\langle\cdot,\cdot\rangle_\calH)$ on $\Omega \subset \bR^d$ is generated by a symmetric positive definite kernel\footnote{Often, kernels are defined globally on $\bR^d \times \bR^d$, such that a kernel on $\Omega \times \Omega$ is obtained via restriction.}  $k:\Omega\times\Omega\to\bR$ such that the canonical feature map $\phi_x=k(x,\cdot)$ satisfies the \emph{reproducing property}
\begin{align*}
    f(x)=\langle f,\phi_x\rangle_\calH \qquad \forall f \in \calH,\,x \in \Omega.
\end{align*}
The kernel $k$ is said to be \emph{strictly positive definite} if for each finite set $X\subset\Omega$, the kernel matrix $(k(x,y))_{x,y\in X}$ is positive definite.

Throughout the paper, we make the following standing assumption on the underlying kernel.

\begin{ass}[Kernel]\label{ass:kernel_bounded_continuous}
The kernel $k$ is bounded, continuous, and strictly positive definite. The reproducing kernel Hilbert space induced by $k$ will be denoted by $\calH = \calH_k$.
\end{ass}

Under \Cref{ass:kernel_bounded_continuous}, the embedding $\calH\hookrightarrow C_b(\Omega)$ is continuous. Kernel EDMD chooses the dictionary in a data-driven manner as the kernel functions centered at the data points. Given pairwise distinct points $X=\{x_1,\ldots,x_m\}\subset\Omega$, we set
\begin{align*}
    V_X:=\linspan\{\phi_{x_1},\ldots,\phi_{x_m}\}, \qquad \bsPhi_X:=[\phi_{x_1},\ldots,\phi_{x_m}]^\top,
\end{align*}
where the functions $\phi_{x_i}$ are linearly independent since $k$ is strictly positive definite. In particular, the dictionary size equals the number of data points, i.e., $n=m$. We denote by $P_X:=P_{V_X}:\calH\to V_X$ the $\calH$-orthogonal projection onto $V_X$. For a general subspace $V=\linspan\{\psi_1,\ldots,\psi_n\}\subset\calH$ with linearly independent $\psi_j$, the orthogonal projection onto $V$ is given by
\begin{align}\label{eq:general_orthogonal_proj_formula}
    P_V f = \bsPsi^\top \bsA_{\bsPsi}^\dagger\,\bsb_{f, \bsPsi}, \qquad
    \bsb_{f, \bsPsi} = [\langle f, \psi_i\rangle_\calH]_{i=1}^n \in \bR^n, \quad \bsA_{\bsPsi} = [\langle \psi_i, \psi_j\rangle_\calH]_{i,j=1}^n \in \bR^{n \times n},
\end{align}
where the Gram matrix $\bsA_{\bsPsi}$ is invertible, such that $\bsA_{\bsPsi}^\dagger=\bsA_{\bsPsi}^{-1}$. In general, the inner products in \eqref{eq:general_orthogonal_proj_formula} cannot be computed from data. For the kernel dictionary, however, they reduce to point evaluations by the reproducing property. To make this precise, given $X=\{x_1,\ldots,x_m\}$ and $Y=\{y_1,\ldots,y_L\}$, we introduce the kernel matrices
\begin{align*}
    \mathbf{K}_{X,Y} := (k(x_i, y_j))_{i,j=1}^{m,L} \in \bR^{m \times L}, \qquad \mathbf{K}_X := \mathbf{K}_{X,X}.
\end{align*}
The following theorem summarizes properties of orthogonal projections in RKHS. In particular, part \ref{item:rkhs_proj_sampling_recovery} shows that kernel EDMD is EDMD with the kernel dictionary, and part \ref{item:rkhs_proj_optimal} forms one of the key structural observations underlying this paper.

\begin{thm}[Characterization and optimality of the RKHS projection]\label{thm:rkhs_proj_optimality}
Consider a data set of pairwise distinct points $X = \{x_1,\ldots,x_m\}\subset\Omega$, and denote by $P_X$ the $\calH$-orthogonal projection onto $V_X$. Then the following hold:
\begin{enumerate}[label=(\alph*)]
    \item $\displaystyle P_X f = \bsPhi_X^\top \mathbf{K}_{X}^{-1}\bsf_X$ for all $f \in \calH$.
    \label{item:rkhs_proj_formula}

    \item $\displaystyle P_X = S_{V_X,X}$ (orthogonal projection is a sampling recovery operator).
    \label{item:rkhs_proj_sampling_recovery}

    \item Let $\calX$ be a Banach space of functions on $\Omega$ such that $\calH \hookrightarrow \calX$. Let further $S_X : \calH \to \calX$ be a linear operator such that $S_Xf = A \bsf_X$ holds for all $f\in \calH$, where $\bsf_X = [f(x_i)]_{i=1}^m$ and $A : \bR^m\to \calX$ is linear. Then $\displaystyle\|I - P_X\|_{\calH\to \calX}\le\|I - S_X\|_{\calH\to \calX}$ holds.
    \label{item:rkhs_proj_optimal}
\end{enumerate}
\end{thm}
\begin{proof}
    The assertions of \Cref{thm:rkhs_proj_optimality} are all well-established. In particular, for part \ref{item:rkhs_proj_sampling_recovery} we refer to \cite[Lemma 3.1]{NeumayerPozharskaUllrich2026:greedy_sampling_uniform}, and for part \ref{item:rkhs_proj_optimal} to \cite{MiRiv77} and the references therein. Nonetheless, we provide short proofs in \Cref{app:setup} for the convenience of the reader.
\end{proof}

By \Cref{thm:rkhs_proj_optimality}\,\ref{item:rkhs_proj_sampling_recovery}, the kernel EDMD approximant is the instance of \eqref{e:edmd_approximant} for the kernel dictionary, i.e.,
\begin{align}\label{eq:kernel_edmd_approximation}
    \widehat{\calK} = P_X\calK P_X: \calH \to V_X.
\end{align}
Inserting $\bsPsi_X=\mathbf K_X$ and $\bsPsi_{T(X)}=[k(x_j,T(x_i))]_{i,j=1}^{m}=\mathbf K_{T(X),X}$ into \eqref{e:edmd_approximant} gives
\begin{align}\label{e:kedmd_formula}
    \wh\calK f = P_X \calK P_X f = \bsPhi_X^\top \mathbf K_X^{-1}\mathbf K_{T(X), X}\mathbf K_X^{-1}\bsf_X, \qquad f\in\calH,
\end{align}
which can be calculated explicitly using only evaluations of $f$, $T$, and $k$ on $X$. Since $\mathbf K_X$ and $\mathbf K_{T(X),X}$ do not depend on $f$, they can be computed offline, such that $\wh\calK f$ can be rapidly computed for every $f\in\calH$.

Moreover, \Cref{thm:rkhs_proj_optimality}\,\ref{item:rkhs_proj_optimal} shows that the recovery operator $P_X$ of kernel EDMD is optimal among all linear recovery operators using the same samples, measured in any norm in which $\calH$ is continuously embedded. In particular, $S_X$ may be any sampling recovery operator $S_{V,X}$ with an $n$-dimensional space $V\subset\calX$, $n\leq m$, which need not be related to the kernel. As the following subsection shows, this allows us to transfer approximation results for sampling recovery \cite{Krie2025:l2_journal,BartelSchaeferUllrich2023:constr_subsampling_recovery,UllrichNeumayer2026:sharp_bound_gelfand} to Koopman operator approximation via kernel EDMD.

\subsection{Koopman approximation error bounds for kernel EDMD} \label{subs:koop_err_bounds_kedmd}
For the kernel EDMD approximant, the error decomposition \eqref{e:edmd_error_decomposition} with $S_{V_\mathrm{dom},X}=S_{V_\mathrm{ran},X}=P_X$ yields an elementary error bound, provided that the second term can be controlled in $\calH$, i.e., that $\calH$ is Koopman-invariant.
\begin{thm}[Kernel EDMD approximation error] \label{thm:basic_kedmd_error_bound}
    Let $\calX$ be a Banach space of functions such that $\calK: \calX \to \calX$ is well-defined and bounded. Further, let $\calH \subset \calX$ and assume that $f\circ T\in\calH$ holds for all $f\in\calH$. 
    Then $\calK : \calH\to\calH$ is bounded. Moreover, if $X = \{x_1,\ldots,x_m\}\subset\Omega$, then
\begin{align}\label{e:basic_koopman_error}
    \|\calK - P_X \calK P_X\|_{\calH\to \calX}\,\le\,\big(\|\calK\|_{\calX\to\calX} + \|\calK\|_{\calH\to\calH}\big)\cdot\|I - P_X\|_{\calH\to \calX}.
\end{align}
In particular, for $\calX = C_b(\Omega)$ we have
\begin{align}\label{e:basic_koopman_error_Cb}
    \|\calK - P_X \calK P_X\|_{\calH\to C_b(\Omega)}\,\le\,\big(1 + \|\calK\|_{\calH\to\calH}\big)\cdot\|I - P_X\|_{\calH\to C_b(\Omega)}.
\end{align}
\end{thm}
\begin{proof}
    The invariance $\calK \calH \subset \calH$ implies boundedness of $\calK$ by \cite[Lemma 3.1]{Koeh2025}. 
    Estimate~\eqref{e:basic_koopman_error} is essentially proven as in \cite[Theorem 3.4]{Koeh2025} via the triangle inequality and submultiplicativity of operator norms, which we restate for the reader's convenience:
    \begin{align*}
        \|\calK - P_X\calK P_X\|_{\calH\to\calX} & \le \|\calK - \calK P_X\|_{\calH\to\calX} + \|\calK P_X - P_X\calK P_X\|_{\calH\to\calX} \\
        & \le \|\calK\|_{\calX\to\calX}\|I - P_X\|_{\calH\to\calX} + \|I - P_X\|_{\calH\to\calX}\|\calK P_X\|_{\calH\to\calH}\\
        &\le \big(\|\calK\|_{\calX\to\calX} + \|\calK\|_{\calH\to\calH}\big)\cdot\|I - P_X\|_{\calH\to\calX},
    \end{align*}
    where we used orthogonality of the projection in $\| P_X \|_{\calH \to \calH} = 1$. 
    Estimate~\eqref{e:basic_koopman_error_Cb} follows from $\|\calK\|_{C_b(\Omega)\to C_b(\Omega)} \leq 1$.
\end{proof}

Hence, given the sampling set $X$ and $f\in\calH$,  \Cref{thm:basic_kedmd_error_bound} yields a bound on the uniform error $\|\calK f - \wh\calK f\|_\infty$ that only depends\footnote{For fixed $\calH$, the Koopman operator norm $\|\calK \|_{\calH \to \calH}$ reduces to a constant factor. In the case of a Sobolev RKHS  $\calH = H^s(\Omega)$(generated by Wendland or Matérn kernels, for instance), \cite[Appendix C]{Koeh2025} provides a bound on that norm depending on the (weak derivatives of the) transition map $T$.} on the norm of $f$ in $\calH$ and on $\|I - P_X\|_{\calH\to \calX}$. Bounds on the latter depend on the sampling set $X = \{x_1, \dots, x_m\}$. By \Cref{thm:rkhs_proj_optimality}\,\ref{item:rkhs_proj_optimal}, the projection error may be replaced by the error of any linear recovery operator using the same samples, which constitutes our main lever for deriving such bounds via established results from approximation theory.

\begin{cor}[Kernel EDMD error bound via sampling recovery]\label{cor:sampling_recovery_kedmd_bound}
    Let $X = \{x_1, \dots, x_m\} \subset \Omega$, let the assumptions of \Cref{thm:basic_kedmd_error_bound} hold and let $S_X: \calH \to \calX$ such that $S_Xf = A\bsf_X$, with $A: \bR^m \to \calX$ linear, for all $f \in \calH$, as in \Cref{thm:rkhs_proj_optimality}\,\ref{item:rkhs_proj_optimal}. Then
    \begin{align*}
        \|\calK - P_X \calK P_X \|_{\calH \to \calX} \leq \big(\|\calK\|_{\calX\to\calX} + \|\calK\|_{\calH\to\calH}\big) \, \| I - S_X \|_{\calH \to \calX}.
    \end{align*}
    In particular, if additionally $\calK \in \calL(\calX, \calX)$ and $\calK \in \calL(\calH, \calH)$, and if $S_X = S_{V,X}$ with $V \subset \calH$, $\dim V = n \leq m$, there is $C > 0$ such that
    \begin{align*}
        \|\calK - P_X \calK P_X \|_{\calH \to \calX} \leq \, C \, \| I - S_{V,X} \|_{\calH \to \calX}.
    \end{align*}
\end{cor}
\begin{proof}
    The first statement directly follows from combining \Cref{thm:basic_kedmd_error_bound} with \Cref{thm:rkhs_proj_optimality} \ref{item:rkhs_proj_optimal}. The second statement follows from boundedness of the Koopman operator norms $\|\calK \|_{\calH \to \calH}$ and $\| \calK \|_{\calX \to \calX}$ and the fact that $S_{V,X} f = {\bsPsi}^\top {\bsPsi}_X^\dagger\bsf_X$ is of the prescribed form of $S_X$, with $A: \bR^m \to \calX, A \mathbf{c} = {\bsPsi}^\top {\bsPsi}_X^\dagger \mathbf{c}$.
\end{proof}

Our goal in the following sections is to find sampling sets~$X$ for which $\|I-S_X\|_{\calH \to \calX}$ is small with suitable decay rates. To this end, we mainly consider the cases $\calX = L_2(\mu)$ and $\calX = C_b(\Omega)$.

\begin{rem}[Alternative approximations]\label{rem:edmd_alternative_approx}
    The application of \Cref{thm:basic_kedmd_error_bound} requires the inclusion $\calK \calH \subset \calH$, often termed Koopman invariance of $\calH$, which is either assumed or proven for practical error bounds and might be restrictive. The alternative approximation $\calK \approx \calK P_X$ leads to the error bound
    \begin{align*}
        \|\calK - \calK P_X \|_{\calH \to \calX} \leq \|I - P_X\|_{\calH \to \calX} \, \| \calK \|_{\calX \to \calX},
    \end{align*}
    which only requires the weaker, often easily verified assumption $\calK \calX \subset \calX$. However, the projection formula yields $\calK P_X f = \calK (\bsf_X^\top \mathbf{K}_X^{-1} \bsPhi_X)$, and hence knowledge of the full functions $\calK \phi_{x_i}$, $x_i \in X$, is required for its computation. On the other hand, the approximation $\calK \approx P_X \calK$ gives $\|\calK - P_X \calK \|_{\calH \to \calX} \leq \|I - P_X\|_{\calH \to \calX} \, \| \calK \|_{\calH \to \calH}$. Here, the approximant only requires evaluations of propagated observables along the flow, i.e.,
    \begin{align*}
        P_X \calK f = P_X (f \circ T) = (f \circ T)_X^\top \mathbf{K}_X^{-1} \bsPhi_X.
    \end{align*}
    However, for each individual observable $g \in \calH$, computing $P_X \calK g$ requires propagating $g$ along the flow separately. In contrast, the kernel EDMD approximant \eqref{eq:kernel_edmd_approximation} allows for an offline computation of the kernel matrix $\mathbf{K}_{T(X), X}$, which then predicts the Koopman action for all observables $f \in \calH$ merely via $\bsf_X$. A further alternative is to decouple the dictionaries and data in domain and range as in \eqref{e:edmd_general}. Since $\calK P_X f$ lies in the finite-dimensional space $\calK V_X$, the range recovery then does not require invariance of $\calH$, cf.\ \Cref{s:decoupled}.
\end{rem}

In any case, besides well-definedness and boundedness of $\calK$ as an operator on $\calX$ and $\calH$, it remains to estimate the projection error $\| I - P_X \|_{\calH \to \calX}$, which we accomplish in the next section. However, the condition $\calK \calH \subset \calH$ required in \Cref{thm:basic_kedmd_error_bound} is often hard to verify and does not hold in general, cf.\ \Cref{s:hmix_example}. A viable strategy to relax the invariance assumption is to allow different domain and target spaces for $\calK$, for example to account for a loss or gain of regularity through Koopman composition.

Hence, assume that $\calK: \calH_1 \to \calH_2$ is well-defined as an operator between the reproducing kernel Hilbert spaces $\calH_1$ and $\calH_2$ of functions on $\Omega$. This implies $\| \calK \|_{\calH_1 \to \calH_2} < \infty$ \cite[Lemma 3.1]{Koeh2025}. In this setting, $\calK \calH_1$ need not be contained in $\calH_1$, and we instead consider two data sets
\begin{align*}
    X_1 = \{x_1^{(1)}, \dots, x_{m_1}^{(1)}\} \subset \Omega, \quad X_2 = \{x_1^{(2)}, \dots, x_{m_2}^{(2)}\} \subset \Omega.
\end{align*}
We denote the projection onto the subspaces $V_j = V_{X_j}$ spanned by the corresponding kernel features in $\calH_j$ by $P_{X_j}^{\calH_j}: \calH_j \to \calH_j$ for $j \in \{1,2\}$ and abbreviate $P_{X_j} = P_{X_j}^{\calH_j}$ if the corresponding RKHS is clear from context. This yields the approximant
\begin{align}
    \widetilde \calK = P_{X_2} \calK P_{X_1}: \calH_1 \to V_2,
\end{align}
which is the instance of \eqref{e:edmd_general} with the kernel dictionaries of $\calH_1$ on $X_1$ in the domain and of $\calH_2$ on $X_2$ in the range. Similarly to \eqref{e:kedmd_formula}, this approximation acts on an observable $f: \Omega \to \bR$ via
\begin{align}\label{e:kedmd_formula_h1h2}
    \widetilde\calK f = \left(\bsPhi_{X_2}^{\calH_2}\right)^\top \, \left(\bbK_{X_2}^{\calH_2}\right)^{-1} \,\bbK_{T(X_2), X_1}^{\calH_1} \,\left(\bbK_{X_1}^{\calH_1}\right)^{-1} \,\bsf_{X_1},
\end{align}
where the respective kernel matrices and features must be used. This approximant admits the following error bound.

\begin{thm}[Kernel EDMD approximation error between different spaces]\label{t:koop_bound_h1h2}
    Let $\calH_1, \calH_2 \subset \calX$ be reproducing kernel Hilbert spaces on $\Omega \subset \bR^d$, where $\calX$ is a Banach space for which $\calK: \calX \to \calX$ is well-defined and bounded, and let $X_1 = \{x_1^{(1)}, \dots, x_{m_1}^{(1)}\}, X_2 = \{ x_1^{(2)}, \dots, x_{m_2}^{(2)} \}  \subset \Omega$ with $m_1, m_2 \in \bN$. Moreover, assume the Koopman operator $\calK: \calH_1 \to \calH_2$ is well-defined and bounded. Then we have
    \begin{align}\label{e:koopman_h1_h2_bound_general}
        \| \calK - \widetilde \calK \|_{\calH_1 \to \calX} \leq \| \calK \|_{\calX \to \calX} \,  \| I - P_{X_1} \|_{\calH_1 \to \calX} + \| \calK \|_{\calH_1 \to \calH_2} \, \| I - P_{X_2} \|_{\calH_2 \to \calX}.
    \end{align}
    In the special case that $\calX = C_b(\Omega)$, this means
    \begin{align}\label{e:koopman_h1_h2_bound}
        \| \calK - \widetilde \calK \|_{\calH_1 \to C_b} \leq \| I - P_{X_1} \|_{\calH_1 \to C_b} + \| \calK \|_{\calH_1 \to \calH_2} \,  \| I - P_{X_2} \|_{\calH_2 \to C_b} .
    \end{align}
    Given a linear operator $S_{X_1}: \calH_1 \to \calX$ such that $S_{X_1}f = A_1 \bsf_{X_1}$ with linear $A_1: \bR^{m_1} \to \calX$, and $S_{X_2}: \calH_2 \to \calX$ analogously, we additionally have
    \begin{align}\label{e:koopman_h1_h2_bound_sampl_recov}
        \| \calK - \widetilde \calK \|_{\calH_1 \to \calX} \leq \| \calK \|_{\calX \to \calX} \,  \| I - S_{X_1} \|_{\calH_1 \to \calX} + \| \calK \|_{\calH_1 \to \calH_2} \, \| I - S_{X_2} \|_{\calH_2 \to \calX}.
    \end{align}
\end{thm}
\begin{proof}
    The error decomposition follows the lines of \cite[Theorem 3.4]{Koeh2025} and \Cref{thm:basic_kedmd_error_bound} above via error decomposition and submultiplicativity: 
    \begin{align*}
        \| \calK - \widetilde \calK \|_{\calH_1 \to \calX} &= \| \calK - P_{X_2} \calK P_{X_1} \|_{\calH_1 \to \calX} \\
        &\leq \| \calK - \calK P_{X_1} \|_{\calH_1 \to \calX} + \| \calK P_{X_1} - P_{X_2} \calK P_{X_1} \|_{\calH_1 \to \calX} \\
        &\leq \| \calK \|_{\calX \to \calX} \, \| I - P_{X_1} \|_{\calH_1 \to \calX} + \| I - P_{X_2} \|_{\calH_2 \to \calX} \, \| \calK \|_{\calH_1 \to \calH_2} \, \underbrace{\| P_{X_1}\|_{\calH_1 \to \calH_1}}_{\substack{=1}} \\
        &= \underbrace{\| \calK \|_{\calX \to \calX}}_{\substack{=1~\text{if $\calX = C_b$ }}} \| I - P_{X_1} \|_{\calH_1 \to \calX} +\| \calK \|_{\calH_1 \to \calH_2} \,  \| I - P_{X_2} \|_{\calH_2 \to \calX}. 
    \end{align*}    
    The second part follows analogously as \Cref{cor:sampling_recovery_kedmd_bound}, with the projection error bound from \Cref{thm:rkhs_proj_optimality} \ref{item:rkhs_proj_optimal} applied to $S_{X_1}$ and $S_{X_2}$, respectively.
\end{proof}

In the next section, we combine the basic approximation error bounds from \Cref{thm:basic_kedmd_error_bound,t:koop_bound_h1h2} with projection error estimates in terms of $n$-widths of the underlying RKHS.

\section{Kernel EDMD error bounds via Kolmogorov and Gelfand widths}\label{s:kolm_approach}

By the error decompositions of \Cref{thm:basic_kedmd_error_bound,t:koop_bound_h1h2}, the error of kernel EDMD is controlled by the projection error $\|I-P_X\|_{\calH\to\calX}$ in the ambient spaces $\calX=C_b(\Omega)$ and $\calX=L_2(\mu)$. In this section, we bound this projection error in terms of $n$-widths of the unit ball $B_\calH$. To this end, we first recall Kolmogorov widths, Gelfand widths and linear sampling numbers. Then, we show that suitable sets of $2n$ points achieve the Gelfand width in the uniform norm (\Cref{prop:gelfand_proj_error}), which is optimal up to constants (\Cref{rem:gelfand_proj_optimal}), and the Kolmogorov width for the error in $L_2(\mu)$ (\Cref{t:Kolmogorov_L2}). Finally, combining these bounds with \Cref{s:setup} yields kernel EDMD error bounds under invariance (\Cref{t:Kolmogorov_Koopman_bound}) and under inclusion (\Cref{cor:Kolmogorov_Koopman_bound_h1h2}), i.e., for the settings (i) and (ii) from \Cref{s:intro}. All results are existence results, i.e., they guarantee suitable sampling sets without prescribing their construction.

The following definitions are well-established in approximation theory \cite{Pink1985,Pietsch1987:s_numbers}. Let $\calX$ be a normed space of functions and denote by $\calV_n(\calX)$ the set of all $n$-dimensional linear subspaces of~$\calX$. The \emph{Kolmogorov $n$-width} of a family $\calF\subset\calX$ of functions in $\calX$ is defined by
\begin{align}\label{e:kolm_width_def}
    d_n(\calF)_\calX := \inf_{V\in\calV_n(\calX)}\;\sup_{f\in\calF}\;\inf_{g\in V}\,\|f-g\|_\calX.
\end{align}
This quantity measures the smallest possible worst-case error over all elements of $\calF$ in the $\calX$-norm achievable by approximation from an $n$-dimensional linear subspace.
While the asymptotic behavior of $d_n(\calF)_\calX$ has been extensively studied, an optimal $n$-dimensional subspace~$V$, for which the infimum in \eqref{e:kolm_width_def} is attained, can typically not be constructed explicitly. 
For kernel EDMD, the relevant approximation is based not on direct access to $f$, but on finitely many point evaluations. We therefore also consider Gelfand widths, which provide a benchmark for recovery from $n$ arbitrary linear measurements. Since the measurements act on the observable $f\in\calH$, whereas the quantity to be recovered may be, e.g., $\calK f$, we define them for operators. For a Banach space $\calH$, a bounded linear operator $\calT:\calH\to\calX$ and $n\in\bN_0$, the \emph{Gelfand $n$-width} is
\begin{align}\label{e:gelfand_def}
    c_n(\calT)_\calX := \inf\Big\{\sup_{f\in B_\calH\cap M}\|\calT f\|_\calX \,:\, M\subset\calH \text{ closed subspace},\ \operatorname{codim} M\le n\Big\}.
\end{align}
For a continuous embedding $J:\calH\hookrightarrow\calX$ we write $c_n(B_\calH)_\calX := c_n(J)_\calX$.
The closed subspaces of codimension at most $n$ are precisely the kernels of maps $A\in\calL(\calH,\bR^n)$. If $h\in B_\calH\cap\ker A$, then $Ah=A(-h)=0$, and hence $2\|\calT h\|_\calX\le\|\calT h-\psi(0)\|_\calX+\|{-\calT h}-\psi(0)\|_\calX$ for every map $\psi:\bR^n\to\calX$. Consequently,
\begin{align}\label{e:gelfand_lower_alg}
    c_n(\calT)_\calX \le \inf_{\substack{A\in\calL(\calH,\bR^n)\\ \psi:\bR^n\to\calX}}\ \sup_{f\in B_\calH}\|\calT f-\psi(Af)\|_\calX,
\end{align}
i.e., no algorithm, linear or not, that uses $n$ continuous linear measurements of $f$ achieves a worst-case error below $c_n(\calT)_\calX$. If $\calH$ is a Hilbert space, equality holds in \eqref{e:gelfand_lower_alg}, and linear algorithms are optimal: for $M=\ker A$ and the orthogonal projection $P$ onto $M^\perp$, $Pf$ only depends on $Af$, and $(I-P)f\in B_\calH\cap M$ for $f\in B_\calH$, cf.\ \cite[Theorem 4.11]{NovakWozniakowski2008:linear_information}. In particular,
\begin{align*}
    c_n(\calT)_\calX = \inf_{\substack{L\in\calL(\calH,\calX)\\ \rank(L)\le n}}\|\calT-L\|_{\calH\to\calX} =: a_n(\calT)_\calX,
\end{align*}
i.e., the Gelfand width coincides with the \emph{approximation number} (or linear $n$-width) $a_n$.

\begin{rem}[Gelfand widths and Gelfand numbers]\label{rem:gelfand_terminology}
    The terminology in the literature is not uniform. The quantity \eqref{e:gelfand_def} is the Gelfand number of $\calT$ in the sense of \cite{Pietsch1987:s_numbers}, with the index shifted by one, i.e., $c_n(\calT)$ here corresponds to $c_{n+1}(\calT)$ there. We nevertheless speak of Gelfand widths, as in \cite{UllrichNeumayer2026:sharp_bound_gelfand}, where $c_n(B_\calH)_\infty$ is defined as the right-hand side of \eqref{e:gelfand_lower_alg} with target $B(\Omega)$; since the argument leading to \eqref{e:gelfand_lower_alg} applies verbatim to this target, both quantities coincide for an RKHS $\calH$. In approximation theory, the Gelfand width of a bounded set $\calF\subset\calX$ \cite{Pink1985} instead takes the infimum over closed subspaces of the target space $\calX$, and the corresponding minimal worst-case error with measurements in $\calX^*$ is called compressive $n$-width in \cite[Definition 10.2]{FoucartRauhut2013}. Since every $\lambda\in\calX^*$ restricts to a continuous functional on $\calH$, Gelfand numbers never exceed Gelfand widths, but the two need not be equivalent, see \cite[Remark 2.3]{DirksenUllrich2018}. In information-based complexity, the right-hand side of \eqref{e:gelfand_lower_alg} is called Gelfand number in \cite[Section 5.2]{Krie2026} and coincides with the Gelfand width up to a factor of two \cite[p.~121]{NovakWozniakowski2008:linear_information}. We use the source-space version for three reasons: Gelfand numbers are $s$-numbers, so that \eqref{eq:s_number_submult} applies; measurements only need to be continuous on $\calH$, which includes point evaluations when $\calX=L_2(\mu)$; and the measured function $f$ may differ from the recovered one, as for $\calK f$ in \Cref{s:decoupled}. For the unit ball of a Hilbert space, all algorithmic notions with measurements on $\calH$ coincide with $c_n$ by \eqref{e:gelfand_lower_alg}.
\end{rem}
    In general, $c_n(B_\calH)_\calX$ and $d_n(B_\calH)_\calX$ may behave differently. For instance, for Sobolev spaces in the uniform norm, they differ by a factor $\sqrt n$, cf.\ \Cref{rem:Kolmogorov_Cb}. When the ambient space is equipped with the uniform norm, we write $d_n(\calF)_\infty := d_n(\calF)_{C_b(\Omega)}$ and $c_n(\calT)_\infty := c_n(\calT)_{C_b(\Omega)}$.
    
    If $\calF$ consists of functions over a domain $\Omega$ and one restricts the admissible information to point evaluation (sample information), one obtains the \emph{linear sampling numbers}
    \begin{align*}
        g_m^{\mathrm{lin}}(\calF)_\calX := \inf_{\substack{x_1, \dots, x_m \in \Omega \\ A: \bR^m \to \calX~\text{linear}}} \sup_{f \in \calF} \| f - A(f(x_1), \dots, f(x_m)) \|_\calX = \inf_{\substack{X \subset \Omega, |X| = m \\ A: \bR^{m} \to  \calX~\text{linear}}} \sup_{f \in \calF} \|f - A\bsf_X \|_\calX.
    \end{align*}
    By \Cref{thm:rkhs_proj_optimality}\,\ref{item:rkhs_proj_optimal}, the orthogonal projection $P_X$ is optimal among all linear algorithms using the samples on $X$. Since $P_X$ is itself such an algorithm, we obtain $\inf_{|X|=m}\|I-P_X\|_{\calH\to\calX}=g_m^{\mathrm{lin}}(B_\calH)_\calX$, i.e., bounds on linear sampling numbers are precisely bounds on the best projection error with $m$ points.
    In particular, the sampling recovery operators $S_{V,X}$ with $\dim(V) = n$ and $|X|= m \geq n$ are linear sampling algorithms with \emph{oversampling}. Ideally, the number of samples $m$ is close to the dimension $n$ of $V$ \cite{Krie2026}, and via subsampling methods from \cite{BartelSchaeferUllrich2023:constr_subsampling_recovery} we will see that linear oversampling with $m \leq 2n$ suffices for strong error bounds.
    
    Since every linear sampling algorithm $f\mapsto A\bsf_X$ with $|X|=n$ has rank at most $n$, and every rank-$n$ operator maps into an $n$-dimensional subspace, we obtain $c_n(B_\calH)_\calX \leq a_n(B_\calH)_\calX \leq g_n^\mathrm{lin}(B_\calH)_\calX$. Moreover, the relation
    \begin{align}\label{eq:width_comparisons_an_cn_dn}
        \max\{c_n(B_\calH)_\calX, d_n(B_\calH)_\calX\} \leq a_n(B_\calH)_\calX \leq (\sqrt{n}+1) \min\{c_n(B_\calH)_\calX, d_n(B_\calH)_\calX\}
    \end{align}
    is well-known \cite{KesseWieg2026:approx_order_sobolev,Pink1985, CreutzigWojt2004:lin_nonlin_algo_gelfand, KadetsSnobar1971}.
    Throughout this paper, unless stated otherwise, widths are taken in $\calX = C_b(\Omega)$ for the unit ball $\calF = B_\calH = \{f \in \calH: \|f\|_\calH \leq 1\}$ of an RKHS or for its image under an operator, cf.\ \Cref{s:decoupled}. This also applies to the $L_2(\mu)$-error bounds below, which are formulated in terms of $d_n(B_\calH)_\infty$.

    Widths and approximation numbers can be defined more broadly for a bounded linear operator $\calT: \calX \to \calY$,
    \begin{align*}
        d_n(\calT)_\calY := \inf_{\substack{V \in \calV_n(\calY)}} \sup_{x \in B_\calX} \inf_{y \in V} \|\calT x - y \|_\calY,
    \end{align*}
    and analogously for approximation numbers; for Gelfand widths, the operator version is \eqref{e:gelfand_def}. Equivalently, $d_n(\calT)_\calY = d_n(\calT(B_\calX))_\calY$, and on the other hand for an embedded space $\calH \subset \calY$, we have $d_n(B_\calH)_\calY = d_n(J)_\calY$ with the canonical embedding $J: \calH \to \calY$. We need this operator version for the width transfer from periodic to nonperiodic domains in \Cref{s:sobolev_example,s:hmix_example}, which relies on the following properties.

\begin{rem}[$s$-numbers and useful properties]\label{rem:s_numbers_properties}
    From the Kolmogorov width definition above, a monotonicity and scaling property is immediately apparent. In particular, if sets $\calF_1, \calF_2 \subset \calX$ satisfy $\calF_1 \subset C \calF_2$ for some $C > 0$, then $\sup_{f \in \calF_1} \inf_{g \in V} \|f - g \|_\calX \leq \sup_{f \in C\cdot \calF_2} \inf_{g \in V} \|f - g \|_\calX$ and linearity imply
    \begin{align}\label{eq:dn_monotonous}
        d_n(\calF_1)_\calX = \inf_{V \in \calV_n(\calX)} \sup_{f \in \calF_1} \inf_{g \in V} \|f - g \|_\calX \leq
         \inf_{V \in \calV_n(\calX)} \sup_{f \in \calF_2} \inf_{g \in V} \|Cf - Cg \|_\calX = C\cdot d_n(\calF_2)_\calX.
    \end{align}
    Moreover, it is well-established that Kolmogorov widths $d_n$ and Gelfand widths $c_n$ (as well as many other approximation numbers) belong to the class of $s$-numbers, see \cite[Theorem~2.4.3 for $c_n$ and Theorem~2.5.3 for $d_n$]{Pietsch1987:s_numbers}. For Banach spaces $\calX, \calY, \calX_0, \calY_0$ and bounded linear operators $\calS: \calX_0 \to \calX$, $\calT: \calX \to \calY$, $\calU: \calY \to \calY_0$, any $s$-number $s_n$ satisfies
    \begin{align}\label{eq:s_number_submult}
        s_n(\calU\circ \calT \circ \calS)_{\calY_0} \leq \|\calU\|_{\calY \to \calY_0} \, s_n(\calT)_\calY \, \|\calS\|_{\calX_0 \to \calX}.
    \end{align}
\end{rem}

\subsection{\texorpdfstring{Projection error bounds via $n$-widths}{Projection error bounds via n-widths}}
A recently proven sharp relation between linear sampling numbers and Gelfand widths \cite{UllrichNeumayer2026:sharp_bound_gelfand} gives rise to our first projection error bound.
\begin{prop}[Projection error bound in uniform norm via Gelfand width]\label{prop:gelfand_proj_error}
        For every $n \in \bN$, there exists a set $X = \{x_1, \dots, x_{2n}\}$ such that
        \begin{align*}
            \|I - P_X \|_{\calH \to C_b(\Omega)} \leq 2 c_n(B_\calH)_\infty.
        \end{align*}
    \end{prop}
    \begin{proof}
        By \cite[Theorem 1.1]{UllrichNeumayer2026:sharp_bound_gelfand}, the choice $m = 2n$ yields
        \begin{align*}
            g_{2n}^\mathrm{lin}(B_\calH)_\infty \leq \frac{2n + 1}{n+1} c_n(B_\calH)_\infty.
        \end{align*}
        For any fixed set $X = \{x_1, \dots, x_{2n}\}$ and any $S_X: \calH \to C_b(\Omega)$, $S_X f= A\bsf_X$ with $A: \bR^{2n} \to C_b(\Omega)$, by \Cref{thm:rkhs_proj_optimality}\,\ref{item:rkhs_proj_optimal}, we have $\|I - P_X\|_{\calH \to C_b(\Omega)} \leq \| I - S_X\|_{\calH \to C_b(\Omega)}$. This implies
        \begin{align*}
            \inf_{|X| = 2n} \|I - P_X\|_{\calH \to C_b(\Omega)} \leq \inf_{\substack{|X| = 2n\\S_Xf = A\bsf_X }} \| I - S_X\|_{\calH \to C_b(\Omega)} = \inf_{\substack{|X| = 2n\\S_Xf = A\bsf_X }} \sup_{f \in B_\calH} \| f - A\bsf_X\|_{\infty} = g_{2n}^\mathrm{lin}(B_\calH)_\infty.
        \end{align*}
        In particular, for any $\varepsilon > 0$ there exists $X_\varepsilon = \{x_1, \dots, x_{2n}\}$ such that
        \begin{align*}
            \|I - P_{X_\varepsilon}\|_{\calH \to C_b} \leq \frac{2n+1}{n+1} c_n(B_\calH)_\infty + \varepsilon.
        \end{align*}
        Choosing $\varepsilon \leq \frac{c_n(B_\calH)_\infty}{n+1}$ yields the claim.
    \end{proof}

\begin{rem}[Optimality of \Cref{prop:gelfand_proj_error}]\label{rem:gelfand_proj_optimal}
    Since point evaluations are continuous on $\calH$, \eqref{e:gelfand_lower_alg} together with the optimality of $P_X$ from \Cref{thm:rkhs_proj_optimality}\,\ref{item:rkhs_proj_optimal} yields $c_m(B_\calH)_\infty \le g_m^{\mathrm{lin}}(B_\calH)_\infty \le \|I-P_X\|_{\calH\to C_b(\Omega)}$ for every set $X$ of $m$ points. Combined with \Cref{prop:gelfand_proj_error}, we obtain
    \begin{align*}
        c_{2n}(B_\calH)_\infty \;\le\; \inf_{|X|=2n}\|I-P_X\|_{\calH\to C_b(\Omega)} \;\le\; 2\,c_n(B_\calH)_\infty .
    \end{align*}
    Hence, if $c_{2n}(B_\calH)_\infty \gtrsim c_n(B_\calH)_\infty$, which holds, e.g., for widths decaying polynomially up to logarithmic factors, the best possible uniform projection error with $2n$ points is of the exact order $c_n(B_\calH)_\infty$. In this sense, the rate of \Cref{prop:gelfand_proj_error} is determined by the RKHS alone and cannot be improved, up to constants, by any other choice of $2n$ sampling points.
\end{rem}

In contrast to \Cref{prop:gelfand_proj_error}, the next result bounds the projection error in $L_2(\mu)$. It relies on a near-optimal subspace $V \subset C_b(\Omega)$ in the sense of the Kolmogorov width and on a sampling recovery operator $S_{V,X}$ whose sampling points are obtained by the subsampling technique of \cite{BartelSchaeferUllrich2023:constr_subsampling_recovery}, which is based on a Marcinkiewicz--Zygmund inequality. We note that the resulting $L_2(\mu)$-error is bounded by the Kolmogorov width in the uniform norm.

\begin{thm}[Projection error bound in $L_2$-norm via Kolmogorov width]\label{t:Kolmogorov_L2}
Let $\mu$ be a finite measure on $\Omega$. Then for every $n\in\N$, $n\ge 2$, there exists a set $X = \{x_1,\ldots,x_m\}\subset\Omega$, $m\le 2n$, such that
\begin{align}\label{e:Kolmogorov_L2}
\| I - P_X \|_{\calH\to L_2(\mu)}\,\le\,58 \,\sqrt{\mu(\Omega)}\cdot d_n(B_\calH)_\infty.
\end{align}
\end{thm}
\begin{proof}
Let $\veps>0$, and choose $V\in\calV_n(C_b(\Omega))$ such that $\sup_{f\in B_\calH}\inf_{g\in V}\|f - g\|_\infty\le d_n(B_\calH)_\infty + \veps$. Theorem 6.3 in \cite{BartelSchaeferUllrich2023:constr_subsampling_recovery} shows that there exists a sample set $X\subset\Omega$ consisting of no more than $2n$ points\footnote{This set is constructed in a two-step procedure: First, a suitable measure using an orthonormal basis of $V$ is constructed, from which $\mathcal{O}(n\log n)$ samples $\tilde X$ are drawn i.i.d. Then, a (deterministic) subsampling algorithm is applied to construct the subset $X\subset \tilde X$ with at most $2n$ samples.} such that
\[
\|f - S_{V,X}f\|_{L_2(\mu)}\,\le\,C_0\cdot\inf_{g\in V}\|f - g\|_\infty
\]
for a fixed $n$-dimensional subspace $V \subset C_b(\Omega)$ and all $f\in C_b(\Omega)$, where $C_0 < 58\sqrt{\mu(\Omega)} =: C$, cf.\ \Cref{app:kolm_approach}. Hence, taking \Cref{thm:rkhs_proj_optimality} into account, we obtain
\begin{align*}
\|I - P_X\|_{\calH\to L_2(\mu)}
&\le \|I - S_{V,X}\|_{\calH\to L_2(\mu)} = \sup_{f\in B_\calH}\|f - S_{V,X}f\|_{L_2(\mu)}\\
&\le C_0\cdot\sup_{f\in B_\calH}\,\inf_{g\in V}\|f - g\|_\infty \le C_0\cdot d_n(B_\calH)_\infty + C_0\veps.
\end{align*}
Choosing $\varepsilon > 0$ small enough such that $C_0 (d_n(B_\calH)_\infty + \varepsilon) \leq C\, d_n(B_\calH)_\infty$ proves \eqref{e:Kolmogorov_L2}.
\end{proof}

\begin{rem}[Projection error bound in uniform norm via Kolmogorov width]\label{rem:Kolmogorov_Cb}
    Based on results of \cite{Krie2026}, a similar approach as in \Cref{t:Kolmogorov_L2} combined with a discretization of the uniform norm yields a projection error bound for the ambient space $C_b(\Omega)$. One can show (see~\Cref{app:kolm_approach}) that for every $n\in\N$, $n\ge 2$, there exists a set $X = \{x_1,\ldots,x_m\}\subset\Omega$, $m=2n$, such that
    \begin{align}\label{e:Kolmogorov_Cb}
        \| I - P_X \|_{\calH\to C_b(\Omega)}\,\le\,59\sqrt n\cdot d_n(B_\calH)_\infty.
    \end{align}
    However, by \eqref{eq:width_comparisons_an_cn_dn} we have $2c_n(B_\calH)_\infty \le 2(\sqrt n+1)\,d_n(B_\calH)_\infty \le 59\sqrt n\,d_n(B_\calH)_\infty$, such that \Cref{prop:gelfand_proj_error} always yields the stronger uniform bound. We nevertheless state \eqref{e:Kolmogorov_Cb}, since the underlying discretization of the uniform norm from \cite{Krie2026} is also the key tool for the decoupled approximant in \Cref{s:decoupled}, cf.\ \Cref{l:disc_infty}. For example, the widths of isotropic Sobolev spaces $H^s(\bT^d)$ on the periodic domain $\bT^d = [-1/2,1/2]^d$ (torus) are known to be
    \begin{align*}
        d_n(B_{H^s(\bT^d)})_\infty \asymp n^{-s/d}, \quad c_n(B_{H^s(\bT^d)})_\infty = a_n(B_{H^s(\bT^d)})_\infty \asymp n^{-s/d+1/2}, \qquad s > d/2,
    \end{align*}
    see \cite{Teml2018,CobosKuhnSickel2016:sobolev_widths},
    while for Sobolev spaces of dominating mixed smoothness $\hmix^s(\bT^d)$ the bounds
    \begin{align*}
        d_n(B_{\hmix^s(\bT^d)})_\infty \asymp n^{-s} (\log n)^{(d-1) s + 1/2}, \quad c_n(B_{\hmix^s(\bT^d)})_\infty \asymp n^{-s+1/2} (\log n)^{(d-1)s}, \qquad s > 1/2,
    \end{align*}
    hold, see \cite{Dung2018} (upper bounds) and the recent paper \cite{BilykNeumayerUllrich2026:small_ball_sharp} (sharpness of upper bounds) as well as \Cref{prop:kolm_width_periodic_hmix}. In the first case, the implied projection error bounds coincide in order, whereas in the second case the upper bound obtained via the Gelfand width is smaller by a factor $\sqrt{\log n}$.
\end{rem}

\subsection{\texorpdfstring{Kernel EDMD error bounds via $n$-widths}{Kernel EDMD error bounds via n-widths}}
Under the assumption of RKHS invariance, we immediately obtain the following approximation error bound. For the bound in $L_2(\mu)$, we additionally require that $\calK$ is bounded on $L_2(\mu)$, which is ensured by the following assumption.
\begin{ass}[Measure]\label{ass:measure}
    The measure $\mu$ on $\Omega$ is finite, and $\mu\circ T^{-1}$ is absolutely continuous with respect to $\mu$ with density $\rho_T\in L_\infty(\mu)$.
\end{ass}
Indeed, under \Cref{ass:measure} we have $\|\calK f\|_{L_2(\mu)}^2=\int_\Omega|f|^2\,d(\mu\circ T^{-1})\le\|\rho_T\|_{L_\infty(\mu)}\|f\|_{L_2(\mu)}^2$.

\begin{thm}[Width-based kernel EDMD bounds under invariance]
\label{t:Kolmogorov_Koopman_bound}
Assume that $f\circ T\in\calH$ for all $f\in\calH$, i.e., $\calK\calH\subset\calH$. Then for every $n\in\N$ there exists a set $X=\{x_1,\ldots,x_{2n}\}\subset\Omega$ such that
\begin{align*}
\|\calK-P_X\calK P_X\|_{\calH\to C_b(\Omega)}
\le 2\big(1+\|\calK\|_{\calH\to\calH}\big)c_n(B_\calH)_\infty.
\end{align*}
If, in addition, $T$ is surjective, then for every set $X\subset\Omega$ of $m$ sampling points,
\begin{align*}
\|\calK-P_X\calK P_X\|_{\calH\to C_b(\Omega)}
\ge c_m(B_\calH)_\infty.
\end{align*}
In particular,
\begin{align*}
c_{2n}(B_\calH)_\infty
&\le \inf_{\substack{X\subset\Omega\\ |X|=2n}}
\|\calK-P_X\calK P_X\|_{\calH\to C_b(\Omega)} \le 2\big(1+\|\calK\|_{\calH\to\calH}\big)c_n(B_\calH)_\infty.
\end{align*}
Moreover, let $\mu$ satisfy \Cref{ass:measure}. Then for every $n\in\N$, $n\ge 2$, there exists a set $X=\{x_1,\ldots,x_m\}\subset\Omega$, $m\le 2n$, such that
\begin{align*}
\|\calK-P_X\calK P_X\|_{\calH\to L_2(\mu)}
\le 58\sqrt{\mu(\Omega)}
\big(\|\calK\|_{L_2(\mu)\to L_2(\mu)}
+\|\calK\|_{\calH\to\calH}\big)d_n(B_\calH)_\infty.
\end{align*}
If, in addition, $\rho_T\ge a$ $\mu$-almost everywhere for some $a>0$, then for every set $X\subset\Omega$ of $m$ sampling points,
\begin{align*}
\|\calK-P_X\calK P_X\|_{\calH\to L_2(\mu)}\ge \sqrt{a}\cdot c_m(B_\calH)_{L_2(\mu)}.
\end{align*}
\end{thm}
\begin{proof}
Setting $\calX=C_b(\Omega)$ in \Cref{thm:basic_kedmd_error_bound}, the uniform upper bound follows from \Cref{prop:gelfand_proj_error}. Analogously, $\calX=L_2(\mu)$ together with \Cref{t:Kolmogorov_L2} yields the upper bound in $L_2(\mu)$.

To prove the lower bounds, let $X\subset\Omega$ consist of $m$ sampling points and set
\begin{align*}
\calN_X:=\{f\in\calH:f(x)=0\text{ for all }x\in X\}.
\end{align*}
By the reproducing property, $\calN_X=\ker P_X$. Hence, for every $f\in\calN_X$,
\begin{align*}
(\calK-P_X\calK P_X)f=\calK f.
\end{align*}
If $T$ is surjective, then $\|\calK f\|_\infty=\|f\|_\infty$. Consequently,
\begin{align*}
\|\calK-P_X\calK P_X\|_{\calH\to C_b(\Omega)}
\ge \sup_{f\in B_\calH\cap\calN_X}\|\calK f\|_\infty =\sup_{f\in B_\calH\cap\calN_X}\|f\|_\infty \ge c_m(B_\calH)_\infty,
\end{align*}
by \eqref{e:gelfand_def}, since $\calN_X$ is closed in $\calH$ with $\codim \calN_X \leq m$.

Similarly, if $\rho_T\ge a$ $\mu$-almost everywhere, then
\begin{align*}
\|\calK f\|_{L_2(\mu)}^2 =\int |f|^2\rho_T\,d\mu
\ge a\|f\|_{L_2(\mu)}^2.
\end{align*}
Thus,
\begin{align*}
\|\calK-P_X\calK P_X\|_{\calH\to L_2(\mu)} \ge \sup_{f\in B_\calH\cap\calN_X}\|\calK f\|_{L_2(\mu)} \ge \sqrt{a}\sup_{f\in B_\calH\cap\calN_X}\|f\|_{L_2(\mu)} \ge \sqrt{a}\cdot c_m(B_\calH)_{L_2(\mu)}.
\end{align*}
This concludes the proof of the theorem.
\end{proof}

If $\calH$ is compactly embedded into $C_b(\Omega)$, the widths $d_n(B_\calH)_\infty$ and $c_n(B_\calH)_\infty$ tend to zero as $n\to\infty$, see \cite[Propositions~1.2 and 3.3]{Pink1985}. Hence, under the assumptions of \Cref{t:Kolmogorov_Koopman_bound}, kernel EDMD with suitable sampling sets converges to the Koopman operator in both operator norms.

\begin{rem}[Optimality for surjective dynamics]
\label{rem:koopman_width_optimality}
If $T$ is surjective\footnote{In fact, it suffices that $T(\Omega)$ is dense in $\Omega$.} and $c_{2n}(B_\calH)_\infty\gtrsim c_n(B_\calH)_\infty$, as is the case for widths decaying polynomially up to logarithmic factors, \Cref{t:Kolmogorov_Koopman_bound} yields
\begin{align*}
    \inf_{\substack{X\subset\Omega\\ |X|=2n}}
    \|\calK-P_X\calK P_X\|_{\calH\to C_b(\Omega)}
    \asymp c_n(B_\calH)_\infty.
\end{align*}
Hence, for surjective dynamics, the optimal uniform convergence rate of kernel EDMD is precisely determined by the Gelfand widths of the underlying RKHS unit ball.

In fact, the lower bound is not specific to kernel EDMD. Any, possibly nonlinear, algorithm $\Psi:\bR^m\to C_b(\Omega)$ that approximates $\calK f$ from the samples $\bsf_X=Af$, $A\in\calL(\calH,\bR^m)$, is admissible in \eqref{e:gelfand_lower_alg} with $\calT=\calK$. Since $\|\calK f\|_\infty=\|f\|_\infty$ for all $f\in\calH$ by surjectivity of $T$, we have $c_m(\calK)_\infty=c_m(B_\calH)_\infty$, and hence
\begin{align*}
    \sup_{f\in B_\calH}\|\calK f-\Psi(\bsf_X)\|_\infty \ge c_m(B_\calH)_\infty.
\end{align*}
Consequently, the uniform convergence rate achieved by kernel EDMD cannot be improved, up to multiplicative constants, by any recovery algorithm using the same number of observable samples, even if the dynamics are fully known to the algorithm.

An analogous argument applies to recovery in $L_2(\mu)$ under the additional assumption $\rho_T\ge a>0$ $\mu$-almost everywhere. In this case, the corresponding lower bound is $\sqrt{a}\,c_m(B_\calH)_{L_2(\mu)}$. Whether this lower bound matches the upper bound in \Cref{t:Kolmogorov_Koopman_bound} depends on the relation between the Gelfand widths in $L_2(\mu)$ and the Kolmogorov widths in the uniform norm.
\end{rem}

In case that the condition $\calK \calH \subset \calH$ does not hold, we state the analogous result for different domain and target spaces of $\calK$.

\begin{cor}[Width-based kernel EDMD bounds under inclusion] \label{cor:Kolmogorov_Koopman_bound_h1h2}
Let $\calH_1, \calH_2$ be RKHS over $\Omega$ and assume that the Koopman operator $\calK: \calH_1 \to \calH_2$ is well-defined and bounded. Then for every $n_1, n_2 \in \bN$ there exist sets $X_1 = \{x_1^{(1)}, \dots, x_{2n_1}^{(1)}\} \subset \Omega$ and $X_2 = \{ x_1^{(2)}, \dots, x_{2n_2}^{(2)}\} \subset \Omega$ such that
\begin{align*}
\|\calK - P_{X_2}\calK P_{X_1}\|_{\calH_1 \to C_b(\Omega)}\,\le\,2\bigl(c_{n_1}(B_{\calH_1})_\infty + \|\calK\|_{\calH_1\to \calH_2}\, c_{n_2}(B_{\calH_2})_\infty \bigr).
\end{align*}
In addition, let $\mu$ satisfy \Cref{ass:measure}. Then for every $n_1, n_2 \in \bN$, $n_1, n_2 \geq 2$, there exist sets 
\begin{align*}
X_1 = \left\{x_1^{(1)}, \dots, x_{m_1}^{(1)}\right\} \subset \Omega, \quad X_2 = \left\{ x_1^{(2)}, \dots, x_{m_2}^{(2)}\right\} \subset \Omega
\end{align*}
with $m_1 \leq 2n_1$ and $m_2 \leq 2n_2$ such that
\begin{align*}
\|\calK - P_{X_2}\calK P_{X_1}\|_{\calH_1\to L_2(\mu)}\,\le\,58\sqrt{\mu(\Omega)}\,
&\bigl(\|\calK\|_{L_2(\mu)\to L_2(\mu)} \, d_{n_1}(B_{\calH_1})_\infty 
+ \|\calK\|_{\calH_1 \to \calH_2} \, d_{n_2}(B_{\calH_2})_\infty \bigr).
\end{align*}
If $T$ is surjective, then for arbitrary finite sampling sets $X_1,X_2\subset\Omega$ with $|X_1|=m_1$, we have
\begin{align*}
\|\calK-P_{X_2}\calK P_{X_1}\|_{\calH_1\to C_b(\Omega)}
\ge c_{m_1}(B_{\calH_1})_\infty.
\end{align*}
Similarly, if $\mu$ satisfies \Cref{ass:measure} and $\rho_T\ge a$ $\mu$-almost everywhere for some $a>0$, then
\begin{align*}
\|\calK-P_{X_2}\calK P_{X_1}\|_{\calH_1\to L_2(\mu)}
\ge \sqrt{a}\,c_{m_1}(B_{\calH_1})_{L_2(\mu)}.
\end{align*}
\end{cor}
\begin{proof}
The upper bounds are a direct consequence of combining \Cref{t:koop_bound_h1h2} with \Cref{prop:gelfand_proj_error} for the $C_b$-bound, and with \Cref{t:Kolmogorov_L2} for the $L_2$-bound, respectively. The lower bounds follow by the same arguments as in the proof of \Cref{t:Kolmogorov_Koopman_bound}, observing that $(\calK-P_{X_2}\calK P_{X_1})f=\calK f$ for every $f\in\ker P_{X_1}$.
\end{proof}

\begin{rem}[Comparison with kernel interpolation bounds]
\label{rem:proj_error_santin_haasdonk_comparison}
Bounding projection errors $\|I-P_X\|_{\calH\to\calX}$ in an ambient space $\calX$ is a well-studied problem in kernel approximation theory. For sufficiently smooth kernels, estimates in terms of the \emph{fill distance} $h_{X, \Omega} = \sup_{x \in \Omega} \min_{x_i \in X} \|x - x_i \|_2$ yield uniform-norm error bounds in terms of the geometric distribution of the sampling points $X$ \cite{Wend2004}, with the error rate depending on the kernel smoothness (see, e.g., \cite{Koeh2025}). Alternatively, the \emph{$P$-greedy algorithm} constructs sampling points by maximizing the power function and provides $L_\infty$-convergence guarantees through the theory of greedy approximation \cite{DeVorePetrova2013:greedy_reduced_bases,SantinHaasdonk2017:P-greedy}. More recently, \cite{NeumayerPozharskaUllrich2026:greedy_sampling_uniform} established uniform-norm error bounds for $P$-greedy sampling in terms of Gelfand widths, under the assumption of polynomial width decay up to logarithmic terms.

Our approach is complementary: rather than analyzing a particular kernel family or sampling strategy, we derive projection error bounds in terms of the Gelfand and Kolmogorov widths of the unit ball of any RKHS $\calH$ which is continuously embedded in $C_b(\Omega)$. 
This connects the achievable error rates to intrinsic measures of approximation complexity. By \Cref{rem:gelfand_proj_optimal}, the uniform projection error bound is essentially optimal among all sets of $2n$ sampling points, provided that $c_{2n}(B_\calH)_\infty\gtrsim c_n(B_\calH)_\infty$. For surjective dynamics, \Cref{t:Kolmogorov_Koopman_bound,rem:koopman_width_optimality} show that this optimality carries over to Koopman operator approximation itself, even when compared with arbitrary nonlinear recovery algorithms using the same number of observable samples.
Moreover, we obtain bounds in both the uniform norm and in $L_2(\mu)$.
The latter can be sharper than the bound obtained from uniform estimates via $\|f\|_{L_2(\mu)}\le\sqrt{\mu(\Omega)}\,\|f\|_\infty$, namely whenever $d_n(B_\calH)_\infty$ decays faster than $c_n(B_\calH)_\infty$, e.g., by a factor $\sqrt n$ for Sobolev spaces, cf.\ \Cref{rem:sobolev_projection_comparison}. This extends the error analysis beyond the usually considered uniform norm estimates in kernel and greedy approximation. Combined with our Koopman error estimates, this yields a unified route from approximation widths to kernel EDMD error bounds.
\end{rem}

\section{Decoupled Koopman operator recovery without invariance condition}\label{s:decoupled}

The error bounds of \Cref{s:kolm_approach} rely on a mapping property of the Koopman operator on the RKHS, namely the invariance $\calK\calH\subseteq\calH$ or an inclusion of type $\calK \calH_1 \subset \calH_2$, cf.\ \Cref{t:Kolmogorov_Koopman_bound,cor:Kolmogorov_Koopman_bound_h1h2}. For isotropic Sobolev spaces, invariance holds for sufficiently smooth dynamics (\Cref{s:sobolev_example}), and for spaces of dominating mixed smoothness, a suitable inclusion can be quantified in terms of the dynamics (\Cref{s:hmix_example}). In this section, we present a complementary approach, which requires neither a mapping property of $\calK$ on $\calH$ nor boundedness of $\calK$ on $L_2(\mu)$. The price is that the approximant takes values in a prescribed
finite-dimensional space $V_\ell\subset C_b(\Omega)$ rather than in $\calH$.

The subsequent setting may be motivated as follows. We have two kinds of data, with different roles and different
cost (in applications): the ``cheap'' observable values $f(x_1),\ldots,f(x_m)$ on a finite set $X_m=\{x_1,\ldots,x_m\}\subset\Omega$ of pairwise distinct points, which require no
knowledge of the dynamics and of which there may be many. In addition we have the ``expensive''
snapshot pairs $(y_i,T(y_i))$, $i\le L$, on a finite set
$Y_L=\{y_1,\ldots,y_L\}\subset\Omega$, each of which requires evaluating the dynamics map. The decoupled approximant introduced below is the instance of \eqref{e:edmd_general} that separates these two kinds of data, cf.\ \Cref{tab:edmd_instances}. 

Throughout this section, we only use the standing \Cref{ass:kernel_bounded_continuous} on the kernel, which yields $\calH\hookrightarrow C_b(\Omega)$, and the continuity of $T:\Omega\to\Omega$ from \Cref{s:setup}. In particular, neither $\calK\calH\subseteq\calH$ nor boundedness of $\calK$ on $\calH$ or on $L_2(\mu)$ is required. Since $\calK$ is trivially bounded on $C_b(\Omega)$ with $\|\calK\|_{C_b(\Omega) \to C_b(\Omega)} \leq 1$, the set $\calK B_\calH$ is a bounded subset of $C_b(\Omega)$.

Recall from \eqref{eq:def_sampling_recovery_operator_new} that for a finite multiset
$Y_L=\{y_1,\ldots,y_L\}\subset\Omega$ and a finite-dimensional
$V\subset C_b(\Omega)$ the corresponding discrete least squares operator is
\begin{equation}\label{e:dec_S}
  S_{V,Y_L}\,g\;:=\;\argmin_{h\in V}\ \sum_{i=1}^{L}\big|g(y_i)-h(y_i)\big|^2 ,
  \qquad g\in B(\Omega) ,
\end{equation}
where $B(\Omega)$ denotes the space of bounded functions $g:\Omega\to\bR$. The operator $S_{V,Y_L}$ is well-defined and linear provided that the only $h\in V$ vanishing on $Y_L$ is $h=0$, which holds for the multisets of \Cref{l:disc_infty} by \eqref{e:disc_infty_nikol}. Otherwise, we use the linear minimizer given by the pseudoinverse formula in \eqref{eq:def_sampling_recovery_operator_new}. By \eqref{e:dec_S} the vector $\big((S_{V,Y_L}g)(y_i)\big)_{i=1}^{L}$ is the Euclidean orthogonal projection of $\big(g(y_i)\big)_{i=1}^{L}$ onto $\{(h(y_i))_{i=1}^{L}:h\in V\}\subseteq \bR^{L}$, so that
\begin{equation}\label{e:dec_contraction}
  \sum_{i=1}^{L}\big|(S_{V,Y_L}g)(y_i)\big|^2\;\le\;\sum_{i=1}^{L}\big|g(y_i)\big|^2 ,
  \qquad g\in B(\Omega).
\end{equation}

\begin{defn}[Decoupled kernel EDMD approximant]\label{def:decoupled_approx}
  Let $V_\ell \subset C_b(\Omega)$ be an $\ell$-dimensional subspace and let $X_m,Y_L\subset\Omega$ be finite. Further, let $P_{X_m}$ denote the $\calH$-orthogonal projection onto $\linspan\{k(x_j, \cdot):j\le m\}$. The decoupled kernel EDMD approximant is given as 
  \begin{equation}\label{e:decoupled_approx}
    \wh\calK_{X_m,Y_L,V_\ell}\;:=\;S_{V_\ell,Y_L}\,\calK\,P_{X_m}
    \;:\;\calH\longrightarrow V_\ell\subset C_b(\Omega).
  \end{equation}
\end{defn}

\begin{rem}[Computation of the approximant]\label{r:decoupled_computable}
  For the above approximation, only the values
  $(\calK P_{X_m}f)(y_i)=(P_{X_m}f)(T(y_i))$, $i\le L$, are needed. Explicitly, with a basis $\{b_1,\ldots,b_\ell\}$ of $V_\ell$ and $\mathbf B_{Y_L}=(b_r(y_i))_{i,r}$,
  \[
    \wh\calK_{X_m,Y_L,V_\ell}f=\sum_{r=1}^{\ell}\alpha_r b_r,
    \qquad
    \bsalpha = \mathbf B_{Y_L}^\dagger\,\mathbf K_{T(Y_L),X_m}\,\mathbf K_{X_m}^{-1}\bsf_{X_m} ,
  \]
  so the cheap data, the snapshot pairs, the kernel and the basis of $V_\ell$ suffice. The range of the approximant is $V_\ell\subset C_b(\Omega)$ which does not need to lie in
  $\calH$. This is exactly why no invariance hypothesis will occur below, in contrast to $P_X\calK P_X$ of \Cref{subs:koop_err_bounds_kedmd}, which applies an $\calH$-orthogonal projection to $\calK P_Xf$ and hence requires $\calK P_X f\in\calH$. Finally, only $\|f-P_{X_m}f\|_\infty$ will enter the analysis, so $P_{X_m}$ may be replaced by any map $R_{X_m}f=\varphi(f(x_1),\ldots, f(x_m))$ with values in $C_b(\Omega)$. By \Cref{thm:rkhs_proj_optimality}\,\ref{item:rkhs_proj_optimal}, kernel interpolation is the best such linear map in the worst case over $B_\calH$.
\end{rem}

We use the following two discretization results.

\begin{lem}[{\cite[Theorems 3 and 12]{Krie2026}}]\label{l:disc_infty}
  Let $V_\ell \subset B(\Omega)$ be an $\ell$-dimensional subspace. Then there exists a multiset
  $Y_L=\{y_1,\ldots,y_L\}\subset\Omega$ with $L=2\ell$ such that
  \begin{align}
    \|h\|_\infty&\;\le\;58\sqrt \ell\Big(\frac1L\sum_{i=1}^{L}|h(y_i)|^2\Big)^{1/2}
      &&\text{for all }h\in V_\ell, \label{e:disc_infty_nikol}\\
    \big\|g-S_{V_\ell,Y_L}g\big\|_\infty&\;\le\;\big(1+58\sqrt \ell\big)\inf_{h\in V_\ell}\|g-h\|_\infty
      &&\text{for all }g\in B(\Omega).\label{e:disc_infty_ls}
  \end{align}
\end{lem}

\begin{lem}[{\cite[Theorem 6.2]{BartelSchaeferUllrich2023:constr_subsampling_recovery}}, {\cite[Lemma 11]{Krie2026}}]\label{l:disc_l2}
  Let $\mu$ be a finite measure on $\Omega$, let $B_\mu(\Omega)$ denote the space of bounded $\mu$-measurable functions on $\Omega$ and let $V_\ell$ denote an $\ell$-dimensional subspace of $B_\mu(\Omega)$. There exists a multiset $Y_L=\{y_1,\ldots,y_L\}\subset\Omega$ with $L=2\ell$ such that
  \begin{align}
  \|h\|_{L_2(\mu)}&\;\le\;57\sqrt{\mu(\Omega)}\Big(\frac1L\sum_{i=1}^{L}|h(y_i)|^2\Big)^{1/2}
      &&\text{for all }h\in V_\ell, \label{e:disc_l2_frame}\\
    \big\|g-S_{V_\ell,Y_L}g\big\|_{L_2(\mu)}&\;\le\;58 \sqrt{\mu(\Omega)}\,\,\inf_{h\in V_\ell}\|g-h\|_\infty
      &&\text{for all }g\in B_\mu(\Omega).\label{e:disc_l2_ls}
  \end{align}
\end{lem}
\begin{proof}
    The inequalities \eqref{e:disc_l2_frame} and \eqref{e:disc_l2_ls} were originally proven for a probability measure on $\Omega$ (which was incorrectly omitted in \cite[Theorem 6.2]{BartelSchaeferUllrich2023:constr_subsampling_recovery} and corrected in \cite[Lemma 11]{Krie2026}). However, for any finite measure $\mu$ on $\Omega$, $\widetilde\mu = \mu/\mu(\Omega)$ is a probability measure on $\Omega$, and $\|h\|_{L_2(\mu)} = \sqrt{\mu(\Omega)} \| h \|_{L_2(\widetilde\mu)}$, such that the assertions above hold with the additional factor $\sqrt{\mu(\Omega)}$.
\end{proof}
In \Cref{l:disc_infty}, the multiset $Y_L$ is a subsampled Kiefer--Wolfowitz $D$-optimal design for $V_\ell$, and the factor $\sqrt \ell$ in \eqref{e:disc_infty_nikol} is the price of converting the discrete Euclidean norm back into the uniform norm.

Let us start with a ``local'' error control (for a specified function $f$). It is ``local'' in two respects: the first term is the best approximation error of the individual function $\calK f$ by $V_\ell$, not a width, and the second is the reconstruction error of the individual function $f$ from the cheap data. The set $X_m$ is arbitrary and given in advance, and only $Y_L$ comes from an existence result, which depends on $V_\ell$ alone.

\begin{thm}[Local bound for the decoupled approximant]\label{t:decoupled_local}
Let $V_\ell\subset C_b(\Omega)$ denote an $\ell$-dimen\-sional subspace. Let further $X_m\subset\Omega$ be an arbitrary finite set of pairwise distinct points.
\begin{enumerate}[label=(\alph*)]
\item\label{t:dec:infty}
With the multiset $Y_L$, $L=2\ell$, from \Cref{l:disc_infty} one has, for every $f\in\calH$,
\begin{equation}\label{e:decoupled_local_infty}
    \big\|\calK f-S_{V_\ell,Y_L}\calK P_{X_m}f\big\|_{\infty} \;\le\;59\sqrt{\ell}\ \Big(\inf_{h\in V_\ell}\|\calK f-h\|_\infty \;+\;\big\|f-P_{X_m}f\big\|_\infty\Big).
\end{equation}
\item\label{t:dec:l2}
Let $\mu$ be a finite measure on $\Omega$. With the multiset $Y_L$, $L=2\ell$, from \Cref{l:disc_l2} one has, for every $f\in\calH$,
\begin{equation}\label{e:decoupled_local_l2}
    \big\|\calK f-S_{V_\ell,Y_L}\calK P_{X_m}f\big\|_{L_2(\mu)} \;\le\;58\,\sqrt{\mu(\Omega)}\, \Big(\inf_{h\in V_\ell}\|\calK f-h\|_\infty \;+\;\big\|f-P_{X_m}f\big\|_\infty\Big).
\end{equation}
\end{enumerate}
\end{thm}
\begin{proof}
The proof is given in \Cref{app:decoupled}. 
\end{proof}

\begin{cor}[Width-based bound for the decoupled approximant]\label{c:decoupled_widths}
Let $\ell,n\in\bN$, and let $\mu$ be a finite measure on $\Omega$. There exist $V_\ell\in\calV_\ell(C_b(\Omega))$, a set $X_m\subset\Omega$ with $m=2n$ and a multiset $Y_L\subset\Omega$ with $L=2\ell$ such that
\begin{align}
    \big\|\calK-S_{V_\ell,Y_L}\calK P_{X_m}\big\|_{\calH\to C_b(\Omega)} &\;\le\;59\sqrt \ell\,\Big(d_\ell\big(\calK B_\calH\big)_\infty +2\,c_n\big(B_\calH\big)_\infty\Big), \label{e:decoupled_width_infty}\\
    \big\|\calK-S_{V_\ell,Y_L}\calK P_{X_m}\big\|_{\calH\to L_2(\mu)} &\;\le\;58\,\sqrt{\mu(\Omega)}\,\Big(d_\ell\big(\calK B_\calH\big)_\infty +2\,c_n\big(B_\calH\big)_\infty\Big). \label{e:decoupled_width_l2}
\end{align}
Here, the multiset $Y_L$ in \eqref{e:decoupled_width_l2} may differ from the one in \eqref{e:decoupled_width_infty}.
\end{cor}
\begin{proof}
The proof is given in \Cref{app:decoupled}.
\end{proof}

\begin{prop}[Lower bounds for the decoupled approximant]
\label{p:decoupled_lower_bounds}
Let $X_m\subset\Omega$ consist of $m$ sampling points, let $Y_L$ be a finite multiset in $\Omega$, and let $V_\ell\in\calV_\ell(C_b(\Omega))$. Then, for $\calX=C_b(\Omega)$ or $\calX=L_2(\mu)$ with a finite measure $\mu$ on $\Omega$, we have
\begin{align*}
    \|\calK-S_{V_\ell,Y_L}\calK P_{X_m}\|_{\calH\to\calX} \ge\max\big\{ c_m(\calK)_\calX 
    ,\,d_\ell(\calK B_\calH)_\calX \big\}.
\end{align*}
\end{prop}
\begin{proof}
Note that $\calK:\calH\to\calX$ is bounded, since $\calH\hookrightarrow C_b(\Omega)\hookrightarrow L_2(\mu)$ and $\calK$ is a contraction on $C_b(\Omega)$. The approximant depends on $f$ only through $\bsf_{X_m}=Af$ with $A\in\calL(\calH,\bR^m)$, so \eqref{e:gelfand_lower_alg} with $\calT=\calK$ yields the bound $c_m(\calK)_\calX$. Moreover, its range lies in $V_\ell$, so that $\|\calK f-S_{V_\ell,Y_L}\calK P_{X_m}f\|_\calX\ge\inf_{h\in V_\ell}\|\calK f-h\|_\calX$ for every $f\in B_\calH$, and taking the supremum over $B_\calH$ yields the bound $d_\ell(\calK B_\calH)_\calX$.
\end{proof}

\begin{rem}[Discussion of the decoupled bounds]\label{r:decoupled_cost}
{\em (i)} The two indices are independent: the expensive data enter only through $Y_L$ with $L=2\ell$, while the cheap data enter only through $X_m$ with $m=2n$. If $\calH$ is compactly embedded into $C_b(\Omega)$, the second term in \eqref{e:decoupled_width_infty} and \eqref{e:decoupled_width_l2} can be made arbitrarily small by increasing $n$ without acquiring a single additional snapshot. The resulting bounds are then essentially governed by the Kolmogorov width $d_\ell(\calK B_\calH)_\infty$ of the Koopman image of the RKHS unit ball, where $\ell$ is determined by the snapshot budget. The observable recovery error can be controlled independently of the dynamics through $\|I-P_{X_m}\|_{\calH\to C_b(\Omega)}$, a quantity depending on the kernel and $X_m$ alone.

{\em (ii)} The lower bounds in \Cref{p:decoupled_lower_bounds} reflect two intrinsic limitations of the decoupled approach: the finite number of observable samples and the finite dimension of the recovery space. With sufficiently many observable samples, the upper and lower bounds in the uniform norm differ by at most a factor of order $\sqrt{\ell}$. In $L_2(\mu)$, the bounds are of the same asymptotic order whenever the Kolmogorov widths of $\calK B_\calH$ in $L_2(\mu)$ and in the uniform norm decay at the same rate. Note that the lower bound involving the Kolmogorov width is a consequence of the finite dimension of the recovery space rather than of the limited number of snapshot pairs itself.

{\em (iii)} Since $\calK$ is a contraction on $C_b(\Omega)$, one always has
\begin{equation}\label{e:decoupled_crude}
    d_\ell(\calK B_\calH)_\infty\le d_\ell(B_\calH)_\infty,
\end{equation}
as one sees by using $\calK V=\{h\circ T:h\in V\}$, $\dim\calK V\le\ell$, as a competitor for a subspace $V$ nearly optimal for $B_\calH$. Hence, the width estimates of \Cref{s:sobolev_example} and \Cref{s:hmix_example} also apply here. However, the identity
\[
    \|\calK f-\calK g\|_\infty=\sup_{z\in T(\Omega)}|f(z)-g(z)|
\]
indicates that the widths of $\calK B_\calH$ may be substantially smaller than those of $B_\calH$, particularly for dynamics with a low-dimensional image.

{\em (iv)} The decoupled bound complements the bounds of \Cref{s:kolm_approach}. If $\calH$ is invariant under $\calK$, \Cref{t:Kolmogorov_Koopman_bound} yields the uniform bound $2(1+\|\calK\|_{\calH\to\calH})\,c_n(B_\calH)_\infty$ for kernel EDMD with $2n$ snapshot pairs, without the additional factor $\sqrt{\ell}$ and with an approximant taking values in $\calH$. Without any mapping property of $\calK$ on $\calH$, \Cref{c:decoupled_widths} still provides error bounds that separate the roles of cheap and expensive data.
\end{rem}

\begin{rem}[Decoupled approach and operator-image widths]
\label{r:decoupled_kedmd_projection}
{\em (i)} Applying \Cref{c:decoupled_widths} with the input RKHS $\calH_1$ yields the approximation $S_{V_\ell,Y_{2\ell}}\calK P_{X_{2n}}$, whose error is controlled by $d_\ell(\calK B_{\calH_1})_\infty$ and $c_n(B_{\calH_1})_\infty$, without any mapping property of $\calK$. As in \Cref{cor:Kolmogorov_Koopman_bound_h1h2}, cheap input samples $X_{2n}$ and expensive snapshot pairs on $Y_{2\ell}$ are separated. If $\calK:\calH_1\to\calH_2$ is bounded, then
\[
    d_\ell(\calK B_{\calH_1})_\infty\le\|\calK\|_{\calH_1\to\calH_2}\,d_\ell(B_{\calH_2})_\infty.
\]
However, the Koopman image may admit substantially better low-dimensional approximations than the entire unit ball $B_{\calH_2}$. Exploiting this additional approximation potential may reduce the number of expensive samples, particularly in view of the $L_2(\mu)$-bound of \Cref{c:decoupled_widths}, which carries no factor $\sqrt{\ell}$. This relies on a recovery space $V_\ell$ adapted to the Koopman image, whereas the optimality of $P_{X_2}$ in \Cref{thm:rkhs_proj_optimality}\,\ref{item:rkhs_proj_optimal} refers to the worst case over $B_{\calH_2}$ rather than over $\calK B_{\calH_1}$.

{\em (ii)} 
The recovery space $V_\ell$ and the snapshot sampling points $Y_{2\ell}$ in \Cref{c:decoupled_widths} generally depend on the dynamics. Thus, exploiting the potentially small widths of $\calK B_\calH$ in practice requires prior knowledge of the dynamics or a data-driven construction of a suitable recovery space. The latter remains an open problem.
For a class $\mathfrak{T}$ of continuous maps $T:\Omega\to\Omega$, this dependence can be avoided by choosing $V_\ell$ nearly optimal for the family
\[
    F_{\mathfrak{T}}:=\bigcup_{T\in\mathfrak{T}}\calK_T B_\calH.
\]
The same proof then yields
\[
    \sup_{T\in\mathfrak{T}}\|\calK_T-S_{V_\ell,Y_{2\ell}}\calK_TP_{X_{2n}}\|_{\calH\to C_b(\Omega)}
    \le 59\sqrt{\ell}\,\bigl(d_\ell(F_{\mathcal T})_\infty+2c_n(B_\calH)_\infty\bigr)
\]
with $X_{2n}$ and $Y_{2\ell}$ independent of the particular map $T\in \mathfrak{T}$, and an analogous $L_2(\mu)$-bound with $58\sqrt{\mu(\Omega)}$ in place of $59\sqrt{\ell}$. If the operators $\calK_T$ map $\calH$ boundedly into a Banach space $Z\hookrightarrow C_b(\Omega)$ with $M:=\sup_{\mathfrak{T}}\|\calK_T\|_{\calH\to Z}<\infty$, then $F_{\mathfrak{T}}\subset M B_Z$ and hence $d_\ell(F_{\mathfrak{T}})_\infty\le M d_\ell(B_Z)_\infty$. In contrast to \Cref{cor:Kolmogorov_Koopman_bound_h1h2}, $Z$ need not be an RKHS, and the corresponding $L_2(\mu)$-bound does not require the operators $\calK_T$ to be bounded on $L_2(\mu)$.
\end{rem}

\section{Application I: Kernel EDMD bounds for isotropic Sobolev spaces}\label{s:sobolev_example}

As our first example, we consider isotropic Sobolev spaces $H^s(\Omega)$, which illustrate the first setting from \Cref{s:intro}, i.e., invariance of the RKHS under the Koopman operator. They are a natural candidate class for two reasons. From the approximation-theoretic viewpoint, Sobolev spaces arise as native spaces of many positive definite kernels, including Matérn and Wendland kernels, such that the projection error of kernel interpolation is governed by the approximation properties of Sobolev spaces. From the dynamical viewpoint, Sobolev spaces are invariant under the Koopman operator of sufficiently smooth dynamics, such that \Cref{t:Kolmogorov_Koopman_bound} applies.
 
We briefly introduce Sobolev spaces and their RKHS realizations in \Cref{subs:sobolev_rkhs_def}. Afterwards, we transfer the well-known Kolmogorov and Gelfand widths on the torus to nonperiodic domains, giving rise to explicit projection error rates (\Cref{subs:kolm_width_sobol_spaces}). Together with the well-established invariance of Sobolev spaces under the Koopman operator, we then obtain kernel EDMD approximation bounds in \Cref{subs:sobolev_kedmd_bounds}.

\subsection{Isotropic Sobolev spaces and RKHS realization}\label{subs:sobolev_rkhs_def}

In this subsection, we briefly recall the isotropic Sobolev spaces required throughout the paper, necessitating complementary characterizations on periodic and nonperiodic domains. 

We first recall the derivative-based definition on bounded domains. Let $f\in L_2(\Omega)$ and let $\bsalpha \in \bN_0^d$ be a multi-index. If there exists a locally integrable function $g\in L^1_{\mathrm{loc}}(\Omega)$ such that
\begin{align}\label{eq:sobolev_weak_deriv_def}
    \int_\Omega f(x)\,(D^\bsalpha\varphi)(x)\,dx = (-1)^{|\bsalpha|} \int_\Omega g(x)\,\varphi(x)\,dx
\end{align}
for every test function $\varphi\in C_c^\infty(\Omega)$,
then $g$ is called the $\bsalpha$-th weak derivative of $f$ and is denoted by $D^\bsalpha f$. For the standard basis vectors $\mathbf{e_j}\in \bN_0^d$, we write $D^{\mathbf{e_j}}f=\partial_jf$. For $\ell\in\bN$, we define the Sobolev space
\begin{align}\label{eq:sobol_space_deriv_def}
H^\ell(\Omega) = W^{\ell,2}(\Omega) = \left\{
f\in L_2(\Omega): D^\bsalpha f\in L_2(\Omega) \text{ for all }|\bsalpha|\le\ell \right\}
\end{align}
and equip it with the norm $\|f\|_{H^\ell(\Omega)}^2 = \sum_{|\bsalpha|\le\ell} \|D^\bsalpha f\|_{L_2(\Omega)}^2$. 
Well-established approximation width results, however, are usually formulated for the periodic Sobolev spaces on the torus $\bT^d=(\bR/\bZ)^d$, which we will usually identify with the cube $[-1/2,1/2]^d$. For $f\in L_2(\bT^d)$ with Fourier coefficients $\widehat f(\mathbf{k}) = \int_{\bT^d} f(x)e^{-2\pi i \mathbf{k}\cdot x}\,dx$, $\mathbf{k}\in\bZ^d$, and $s\ge0$, we define
\begin{align}\label{eq:def_sobolev_space_torus_fourier_main}
    H^s(\bT^d) = \left\{ f\in L_2(\bT^d): \sum_{\mathbf{k}\in\bZ^d} (1+\|\mathbf{k}\|_2^2)^s |\widehat f(\mathbf{k})|^2 < \infty \right\}.
\end{align}

For integer smoothness $s = \ell\in\bN_0$, the Fourier coefficient-based norm above is equivalent to the derivative-based Sobolev norm on $\bT^d$, so both definitions coincide up to equivalent norms (see, e.g., \cite{KuehnSickelUllrich2015:mixed_smoothness_d_torus}). Motivated by \eqref{eq:def_sobolev_space_torus_fourier_main}, fractional Sobolev spaces of arbitrary smoothness $s > 0$ can also be defined for functions on $\bR^d$ as Bessel potential spaces
\begin{align*}
    H^s(\bR^d) = \left\{ f \in L_2(\bR^d): \xi \mapsto (1 + \|\xi\|_2^2)^{s/2} \widehat f(\xi) \in L_2(\bR^d) \right\}
\end{align*}
equipped with the norm $\|f \|_{H^s(\bR^d)}^2 = \int_{\bR^d} (1 + \|\xi\|_2^2)^{s} |\widehat{f}(\xi)|^2 d \xi $,
where $\widehat{f}(\xi) = \int_{\bR^d} f(x) e^{-2\pi i x \cdot \xi}\,dx$ denotes the (continuous) Fourier transform of $f$. On bounded Lipschitz domains $\Omega \subset \bR^d$, Sobolev spaces of nonperiodic functions $H^s(\Omega) = \{f|_\Omega: f \in H^s(\bR^d)\}$ can be defined as restriction spaces equipped with the corresponding restriction norm $\|f \|_{H^s(\Omega)} = \inf_{g \in H^s(\bR^d), g|_\Omega = f} \|g\|_{H^s(\bR^d)}$, in which case they correspond to complex interpolation spaces linked to the Riesz-Thorin theorem \cite{LionsMagenes1972:boundary_value, McLe2000}: For $s = m + \theta$ with $m \in \bN_0$ and $\theta \in (0,1)$, on bounded Lipschitz domains $\Omega$ the interpolation identity $H^s(\Omega) = [H^m(\Omega), H^{m+1}(\Omega)]_\theta$ holds with equivalent norms.  

Moreover, Sobolev spaces are reproducing kernel Hilbert spaces when point evaluation is continuous, which on bounded Lipschitz domains $\Omega \subset \bR^d$, by the Sobolev embedding theorem \cite{Adam2003}, is the case if and only if $s>d/2$. It is well-known that Sobolev spaces then can be regarded as RKHS induced by Matérn kernels (see, e.g., \cite{Porc2024} or \cite[Proposition 3]{AddyLatz26:lengthscale-informed}) and Wendland kernels \cite[Theorem 10.35]{Wend2004} with equivalent norms.

\begin{prop}[Sobolev RKHS from Wendland and Matérn kernels, \cite{Wend2004}]\label{prop:sobolev_rkhs_wendland_matern}
    Let $\rho > 0$, $d\in\bN$ and let $\Omega \subseteq \bR^d$ be a bounded Lipschitz domain. Further, let $K_\beta$, $\beta > 0$, denote the modified Bessel function of the second kind and $\varphi_{d,j}$ denote the Wendland function of order $j\in\bN_0$ \cite[Definition~9.11]{Wend2004}, with the additional assumption $d \geq 3$ if $j = 0$.
    Then the RKHS corresponding to the Mat\'ern and Wendland kernels
    \begin{align} 
        k_{\beta}^{\mathrm{Mat}}(x,x') &= \frac{2^{1-\beta}} {\Gamma(\beta)} \left(\sqrt{2\beta}\,\|x-x'\|_{2}\right)^\beta K_\beta \left(\sqrt{2\beta}\,\|x-x'\|_{2}\right), \label{eq:def_Matern_kernel}\\ 
        k_{d,j}^{\mathrm{Wen}}(x,x') &= \varphi_{d,j} \big(\rho^{-1} \|x-x'\|_2\big),  \label{eq:def_Wendland_kernel}
    \end{align}
satisfy
\[
    \calH_{k_{\beta}^{\mathrm{Mat}}}(\Omega) \simeq H^{\beta+\frac d2}(\Omega), 
    \qquad \calH_{k_{d,j}^{\mathrm{Wen}}}(\Omega) \simeq H^{j+\frac{d+1}{2}}(\Omega).
\]
\end{prop}

\subsection{\texorpdfstring{$n$-widths and projection errors in isotropic Sobolev spaces}{n-widths and projection errors in isotropic Sobolev spaces}} \label{subs:kolm_width_sobol_spaces}
The Kolmogorov widths of Sobolev spaces have been studied extensively in approximation theory. In the periodic setting, below we recall the well-established explicit asymptotic rates which are derived from the decay of Fourier coefficients.

\begin{prop}[Periodic Kolmogorov widths of Sobolev spaces]
\label{prop:periodic_kolm_width_sobolev}
    Let $\bT^d$ be the $d$-dimensional torus, which we identify with $[-1/2,1/2]^d$ with periodic boundary conditions, and let $s>d/2$. Then
    \begin{align*} 
        d_n(B_{H^s(\mathbb T^d)})_{C_b(\mathbb T^d)} \asymp  n^{-s/d}.
    \end{align*}
\end{prop}
\begin{proof}
    The proof is given in \Cref{app:sobolev_example}.
\end{proof}

In fact, since Kolmogorov widths are $s$-numbers (cf.\ \Cref{rem:s_numbers_properties}), this periodic estimate transfers to arbitrary bounded Lipschitz domains by means of a cutoff and periodization argument.

\begin{thm}[Nonperiodic Kolmogorov widths of Sobolev spaces]
\label{thm:kolm_width_transfer_sobolev_new_cutoff}
Let $\Omega\subset\bR^d$ be a bounded Lipschitz domain and let
$s > d/2$. Then
\begin{align*} 
    d_n(B_{H^s(\Omega)})_\infty  \asymp n^{-s/d}.
\end{align*}
\end{thm}
\begin{proof}
    The proof is given in \Cref{app:sobolev_example}.
\end{proof}

\begin{rem}[Gelfand widths on nonperiodic domains]\label{rem:proj_sobol_gelfand}
    The proof of the upper bound in \Cref{thm:kolm_width_transfer_sobolev_new_cutoff} only uses the submultiplicativity of $s$-numbers, cf.\ \Cref{rem:s_numbers_properties}. Hence, it applies verbatim to Gelfand widths (which are $s$-numbers) and yields
    \begin{align*}
        c_n(B_{H^s(\Omega)})_\infty \lesssim c_n(B_{H^s(\bT^d)})_\infty \asymp n^{-s/d + 1/2},
    \end{align*}
    where the periodic rate is taken from \cite{Teml2018,CobosKuhnSickel2016:sobolev_widths}, cf.\ \Cref{rem:Kolmogorov_Cb}.
\end{rem}

Combining the abstract projection error bounds of \Cref{s:kolm_approach} with these width estimates yields the following projection error bounds.

\begin{cor}[Width-based projection error bounds for $H^s(\Omega)$] \label{cor:Kolm_proj_bound_sobol}
    Let $\Omega \subset \bR^d$ be a bounded Lipschitz domain and $s > d/2$. Consider the Sobolev space $\calH = H^s(\Omega)$, which then is a reproducing kernel Hilbert space continuously embedded into $C_b(\Omega)$.
    For each $n \in \bN$, $n \geq 2$, there exists a set $X = \{x_1, \dots, x_m\} \subset \Omega$, $m = 2n$, such that $\| I - P_X \|_{\calH\to C_b(\Omega)}\,\lesssim n^{-s/d + 1/2}$.
    Furthermore, for a finite measure $\mu$ on $\Omega$, there exists a set $X = \{x_1, \dots, x_m\}$, $m \leq 2n$, such that $\| I - P_X \|_{\calH\to L_2(\mu)}\,\lesssim \, n^{-s/d}$.
\end{cor}
\begin{proof}
  This follows immediately by combining the projection error bounds from \Cref{prop:gelfand_proj_error,t:Kolmogorov_L2} with the width rates from \Cref{thm:kolm_width_transfer_sobolev_new_cutoff,rem:proj_sobol_gelfand}. 
\end{proof}
By \Cref{t:Kolmogorov_Koopman_bound}, these projection error bounds transfer to kernel EDMD as soon as $H^s(\Omega)$ is invariant under the Koopman operator, which we discuss next.

\subsection{Kernel EDMD error bounds for isotropic Sobolev spaces}
\label{subs:sobolev_kedmd_bounds}

RKHS invariance $\calK \calH \subset \calH$ for isotropic Sobolev spaces $\calH = H^s(\Omega)$ under the Koopman operator $\calK$ requires the transition map $T: \Omega \to \Omega$ to be reasonably well-behaved.\footnote{This assumption is already needed for the invariance of $L_2(\Omega) = H^0(\Omega)$ since a change-of-variables argument is used in \cite[Theorem 4.2]{Koeh2025}, necessitating a  well-conditioned Jacobian matrix of $T$.}

\begin{ass}[Dynamics]\label{a:transition_det_cond}
The transition map $T: \Omega \to \Omega$ on the bounded Lipschitz domain $\Omega \subset \bR^d$, defining the Koopman operator $\calK f = f \circ T$, is a $C^1$-diffeomorphism onto its image $T(\Omega)\subset\Omega$ which satisfies
\begin{align}\label{e:transition_det_cond}
\inf_{x \in \Omega} | \det \, DT(x)| > 0,
\end{align}
where $DT(x)$ denotes the Jacobian matrix of $T$ at $x \in \Omega$. 
\end{ass}

\Cref{a:transition_det_cond} implies that $\calK: L_2(\Omega) \to L_2(\Omega)$ is bounded: by change of variables,
\begin{align*}
    \int_\Omega |(\calK f)(x)|^2 \, dx = \int_{T(\Omega)} |f(y)|^2 \frac{1}{|\det DT(T^{-1}(y))|}\,dy \leq \frac{1}{\inf_{x\in\Omega}|\det DT(x)|} \|f\|_{L_2(\Omega)}^2,
\end{align*}
i.e., condition \eqref{e:transition_det_cond} ensures that $\calK$ is bounded on $L_2(\Omega)$. The assumption holds, e.g., for flows of ordinary differential equations.

\begin{ex}[ODE flows]
    For an ordinary differential equation (ODE) $\dot{x} = F(x)$, $x \in \Omega$, where $F$ is sufficiently smooth, under standard assumptions existence and uniqueness of the solution $\mathrm{Fl}_t(x)$ (the flow of the ODE) follow. The associated discrete-time (one-step) Koopman operator is obtained by fixing $\Delta t > 0$ and setting $T(x) := \mathrm{Fl}_{\Delta t}(x)$ and $\calK f = f \circ T = f\circ\mathrm{Fl}_{\Delta t}$, where we assume that $\Omega$ is forward invariant, i.e., $\mathrm{Fl}_t(\Omega)\subset\Omega$ for $t\in[0,\Delta t]$. 
    The invertibility of $T$ immediately follows by ``time reversal'', that is $T^{-1}(x) = \mathrm{Fl}_{-\Delta t}(x)$. 
    The Jacobian determinant satisfies Liouville's formula
    \begin{align*}
        \det DT(x) = \det D\,\mathrm{Fl}_{\Delta t}(x) = \exp\left(\int_0^{\Delta t} \mathrm{div} F(\mathrm{Fl}_{t}(x)) \,dt \right).
    \end{align*}
    In particular, if the divergence of $F$ is bounded, then the Jacobian determinant is bounded from above and below, and \Cref{a:transition_det_cond} holds. 
\end{ex}

\begin{cor}[Kernel EDMD error bounds in Sobolev spaces] \label{c:Kolmogorov_Koop_sobol_kEDMD}
    Let $\Omega\subset\bR^d$ be a bounded Lipschitz domain and $\calH = H^s(\Omega)$ with $s > d/2$, which then is a reproducing kernel Hilbert space. Furthermore, let $T \in C_b^{\lceil s \rceil}(\Omega, \Omega)$ satisfy \Cref{a:transition_det_cond}, so that $\calK H^s(\Omega) \subset H^s(\Omega)$.
    Then for every $n \in \bN$ there exists a set $X = \{x_1, \ldots,x_{2n}\}\subset\Omega$ such that
    \begin{align}\label{e:koop_kolmogorov_kedmd_bound_cb}
        \|\calK - P_X\calK P_X\|_{\calH\to C_b(\Omega)}\,\lesssim \, \bigl( 1 + \| \calK \|_{\calH \to \calH} \bigr) \, n^{-s/d + 1/2}.
    \end{align}
    In addition, let $\mu$ satisfy \Cref{ass:measure}. Then for every $n\in\N$, $n \geq 2$, there exists a set $X=\{x_1,\ldots,x_m\}\subset\Omega$, $m\le 2n$, such that
    \begin{align}\label{e:koop_kolmogorov_kedmd_bound_sob_l2}
        \|\calK - P_X\calK P_X\|_{\calH\to L_2(\mu)}\,\lesssim\,\big(\|\calK\|_{L_2(\mu)\to L_2(\mu)} + \|\calK\|_{\calH\to\calH}\big)\, n^{-s/d}.
    \end{align}
    The constants implied by $\lesssim$ only depend on $\Omega$, $s$, $d$ and, in the second estimate, on $\mu(\Omega)$.
\end{cor}
\begin{proof}
    By \cite[Theorem 4.2]{Koeh2025}, $\calK H^s(\Omega) \subset H^s(\Omega)$ holds under \Cref{a:transition_det_cond} and $T \in C_b^{\lceil s \rceil}(\Omega, \Omega)$, which by \cite[Lemma 3.1]{Koeh2025} implies $\|\calK\|_{\calH \to \calH} < \infty$. Moreover, $\|\calK\|_{L_2(\mu) \to L_2(\mu)} < \infty$ by \Cref{ass:measure}. 
    Both assertions now follow immediately from \Cref{t:Kolmogorov_Koopman_bound} and the respective projection error bounds from \Cref{cor:Kolm_proj_bound_sobol}. 
\end{proof}

\begin{rem}[Comparison with existing kernel approximation bounds] \label{rem:sobolev_projection_comparison}
Our width-based approach complements standard kernel approximation estimates in two respects. First, it provides uniform-norm projection error bounds for Sobolev RKHS of arbitrary real smoothness $s>d/2$, with rate $n^{-s/d+1/2}$ using $2n$ sampling points. This recovers the rate established for $P$-greedy approximation in \cite[Theorem 8]{SantinHaasdonk2017:P-greedy} for integer smoothness, while extending the width-based analysis to fractional smoothness. Moreover, for Matérn kernels with $s=\beta+d/2$, our rate becomes $n^{-\beta/d}$. This agrees with the well-established uniform-norm interpolation rate obtained from \cite[Corollary 11.33]{Wend2004} whenever its smoothness condition is satisfied, and even yields an extension for small values of $\beta$. More precisely, writing $s=M+\sigma$, with $M\in\bN$ and $\sigma\in(0,1]$, \cite[Corollary 11.33]{Wend2004} requires $M > d/2$ or equivalently $\beta>\sigma$, which only holds for $\beta > 1$ when $d$ is even and $\beta > 1/2$ when $d$ is odd. In contrast, our width-based result \Cref{c:Kolmogorov_Koop_sobol_kEDMD} extends to arbitrary real smoothness $s>d/2$, including the remaining parameter range.\footnote{\cite[Corollary 11.33]{Wend2004} applied with $m = 0$ and $q = \infty$ gives the interpolation (i.e., orthogonal projection) error estimate
$\|f - P_X f\|_\infty \lesssim h_{X, \Omega}^{\tau - d/2} \|f\|_{H^\tau(\Omega)}$ for smoothness parameter $\tau = M + \sigma$ with $\bN \ni M > d/2$ and $\sigma \in (0,1]$. This yields $M = \tau - \sigma = \lceil \tau \rceil - 1$, which for Matérn native spaces means $\beta + d/2 = \tau = M + \sigma$ with the condition $\lceil \beta + d/2 \rceil - 1 = M > d/2$. If $d$ is even, $d/2 \in \bN$ and the condition is violated for $0 \leq \beta \leq 1$, since then $\lceil \beta + d/2 \rceil - 1 = d/2 + 1 - 1 = d/2$. If $d$ is odd, analogously the condition is violated for $0 < \beta \leq 1/2$. In those two cases, \cite[Corollary 11.33]{Wend2004} cannot be applied directly, whereas our rate from \Cref{c:Kolmogorov_Koop_sobol_kEDMD} makes no such restriction.}
For Wendland kernels, the well-established estimate \cite[Theorem 11.17]{Wend2004} already yields the same uniform-norm rate $n^{-s/d+1/2}$.

A link between greedy sampling and width-based approximation is also established in \cite{NeumayerPozharskaUllrich2026:greedy_sampling_uniform}, which derives uniform-norm error bounds for $P$-greedy interpolation in terms of Gelfand widths under suitable polynomial width-decay assumptions. Together with the corresponding width estimates for Sobolev spaces, this provides a route to recovering the uniform-norm rate for Matérn kernels with arbitrary real smoothness using $P$-greedy points. However, the width-based projection bounds of this paper are existential and do not prescribe a sampling algorithm.

Second, our framework also yields an $L_2(\mu)$-projection error bound of order $n^{-s/d}$ for finite measures $\mu$, under the assumptions of \Cref{cor:Kolm_proj_bound_sobol}. Direct $L_2(\Omega)$-error estimates of the same order are classical for Sobolev kernel interpolation under additional regularity and sampling assumptions; see, e.g., \cite[Theorem 4.2]{Narcowich2006}. In particular, these results cover quasi-uniform sampling and require $d/2<\lfloor s\rfloor$ when applied with the full native-space smoothness $s$. Our result obtains the same rate within the width-based framework, for arbitrary finite measures and without restricting the RKHS to Sobolev spaces. This also allows us to transfer the projection error estimates to convergence bounds for Koopman approximation by kernel EDMD, as an immediate and practically relevant application of
\Cref{c:Kolmogorov_Koop_sobol_kEDMD}.
\end{rem}

\section{Application II: Kernel EDMD bounds for Sobolev spaces of dominating mixed smoothness}\label{s:hmix_example}

Our second example illustrates the second setting from \Cref{s:intro}, i.e., an inclusion $\calK\calH_1\subset\calH_2$ between different RKHS. We consider Sobolev spaces of dominating mixed smoothness, whose widths decay at a rate that, up to logarithmic factors, does not deteriorate with the dimension, which makes them favorable in high dimensions, cf.\ \cite{RiegWend26:efficient-dimension,AddyLatz26:lengthscale-informed}. While isotropic Sobolev spaces are invariant under Koopman operators of sufficiently smooth dynamics \cite{Koeh2025}, Sobolev spaces of dominating mixed smoothness exhibit more complex behavior under Koopman composition. Since mixed derivatives of $f\circ T$ involve higher-order derivatives of $f$, such spaces are generally \emph{not invariant} under the Koopman operator, and instead a loss of mixed smoothness is incurred. We therefore consider Koopman operators $\calK: \calH_1 \to \calH_2$, where the RKHS $\calH_1$ and $\calH_2$ are both Sobolev spaces of dominating mixed smoothness, but not necessarily of the same regularity.

We first introduce mixed smoothness spaces and their RKHS realization with their corresponding Kolmogorov width estimates (\Cref{subs:hmix_rkhs_def}) before analyzing the regularity loss under Koopman composition in \Cref{subs:hmix_koop_incl_regularity}. Combining these ingredients yields kernel EDMD approximation bounds for mixed smoothness spaces (\Cref{subs:hmix_kedmd_bounds}).

\subsection{\texorpdfstring{$n$-widths of Sobolev spaces of dominating mixed smoothness}{n-widths of Sobolev spaces of dominating mixed smoothness}}
\label{subs:hmix_rkhs_def}

In contrast to isotropic Sobolev spaces, mixed smoothness spaces measure regularity independently in each coordinate direction. They possess a natural tensor-product structure, which is responsible for many of their approximation-theoretic advantages in high dimensions. Therefore, throughout this section, we assume that the domain is of tensor structure, that is,
\begin{align*}
    \Omega = \prod_{i=1}^d(a_i,b_i)\subset\bR^d.
\end{align*}
For $\ell\in\bN$, we define the Sobolev space of (integer) dominating mixed smoothness as
\begin{align}
\label{eq:hmix_definition}
    \hmix^\ell(\Omega) := \left\{ f\in L_2(\Omega): D^\bsalpha f\in L_2(\Omega) \;\forall\; \bsalpha\in\{0,\ldots,\ell\}^d \right\},
\end{align}
equipped with the norm $\|f\|_{\hmix^\ell(\Omega)}^2 := \sum_{\bsalpha\in\{0,\ldots,\ell\}^d} \|D^\bsalpha f\|_{L_2(\Omega)}^2$. Unlike the isotropic Sobolev space $H^\ell(\Omega)$, which requires all weak
derivatives of \emph{total} order at most $\ell$ ($\|\bsalpha\|_1 = |\bsalpha| \leq \ell$), the mixed space
$\hmix^\ell(\Omega)$ requires derivatives up to order $\ell$ in \emph{every} coordinate separately ($\|\bsalpha\|_\infty \leq \ell$). Consequently, the regularity requirement is in every component individually, basically ``independent'' of the ambient dimension. 

The object usually studied in approximation theory, however, is the \emph{periodic} Sobolev space of dominating mixed smoothness, which for any real $s>0$ is characterized by decay of the Fourier coefficients $\widehat{f}(\mathbf{k})$, $\mathbf{k} = (k_1, \dots, k_d)^\top \in \bZ^d$, through
\begin{align*}
    \hmix^s(\bT^d) = \left\{ f\in L_2(\bT^d): 
    \sum_{k\in\bZ^d} |\widehat f(\mathbf{k})|^2 \prod_{j=1}^d (1+k_j^2)^s < \infty \right\},
\end{align*}
equipped with the norm $\|f\|_{\hmix^s(\bT^d)}^2  = \sum_{\mathbf{k}\in \bZ^d} |\widehat f(\mathbf{k})|^2 \prod_{j=1}^d (1+k_j^2)^s$, cf.\ the isotropic analogue \eqref{eq:def_sobolev_space_torus_fourier_main}. Again, for integer $s = \ell \in \bN$, both definitions above agree up to equivalent norms, and the definition via Fourier coefficients can be extended to mixed smoothness spaces of nonperiodic functions on tensor domains $\Omega$.

The defining structural property of mixed smoothness spaces is that they are Hilbert space tensor products of one-dimensional Sobolev spaces. For $\Omega=\prod_{i=1}^d(a_i,b_i)$ and $s \geq 0$, we have the identity
\begin{align*}
    \hmix^s(\Omega) &\simeq  \underset{i=1, \dots, d}{\widehat{\bigotimes}} H^s((a_i,b_i)) \\
    &= \operatorname{cl}\left({\linspan\left\{f:\Omega \to \bR:  f(x) = \prod_{i=1}^d f_i(x_i) \; \forall x \in \Omega, \; f_i \in H^s((a_i,b_i)) \right\}}\right)
\end{align*}
in the sense of equivalent norms, where $\widehat\bigotimes$ denotes the Hilbert space tensor product and $\operatorname{cl}$ denotes the closure with respect to Hilbert tensor product norm, i.e., the norm obtained from the one-dimensional Sobolev inner products. We refer to \cite{SickelUllrich2009:tensor_product_sobol_besov,SickelUllrich2011:splineinterpol_sparsegrids,KuehnSickelUllrich2015:mixed_smoothness_d_torus} for details. 
The tensor product representation immediately implies that $\hmix^s(\Omega)$ is an RKHS whenever each one-dimensional Sobolev space $H^s((a_i,b_i))$ is an RKHS. In particular, if $k_i: (a_i, b_i) \times (a_i, b_i) \to \bR$ denotes the reproducing kernel of $H^s((a_i,b_i))$, then
\begin{align*}
    k: \Omega \times \Omega \to \bR, \quad k(x,y) = \prod_{i=1}^d k_i(x_i,y_i),
\end{align*}
constitutes a reproducing kernel of $\hmix^s(\Omega)$. Consequently, choosing each $k_i$ as a Sobolev-generating kernel (for example
a Matérn or Wendland kernel) yields such an RKHS realization, cf.\ \Cref{prop:sobolev_rkhs_wendland_matern}.

Mixed smoothness spaces demonstrate favorable approximation behavior in high dimensions. Whereas the Kolmogorov widths of isotropic Sobolev spaces decay like $n^{-s/d}$, mixed smoothness spaces are known to exhibit an essentially dimension-independent rate up to logarithmic factors. 
\begin{prop}[Periodic Kolmogorov widths of mixed smoothness spaces {\cite[Theorem 1.3(i)]{BilykNeumayerUllrich2026:small_ball_sharp}}]\label{prop:kolm_width_periodic_hmix}
    Let $s>1/2$ and $d\ge 2$. Then
    \begin{align}\label{e:hmix_kolmogorov_bound}
        d_n(B_{\hmix^s(\bT^d)})_{\infty} \asymp n^{-s}(\log n)^{(d-1)s+1/2}.
    \end{align}
\end{prop}
Before the recent paper \cite{BilykNeumayerUllrich2026:small_ball_sharp} proved the exact order above, sharp $L_\infty$-bounds were only known in the case $d=2$ \cite[Theorem 5.3.18]{Teml2018}, while for $d \geq 3$ a $\sqrt{\log n}$-gap between upper and lower bound remained and sharpness was only conjectured \cite[Conjecture~4.3.15]{Dung2018}. 

Leveraging the tensor product structure of mixed smoothness spaces, similar arguments as in \Cref{thm:kolm_width_transfer_sobolev_new_cutoff} allow us to transfer the periodic Kolmogorov width bounds to the nonperiodic setting.

\begin{prop}[Nonperiodic Kolmogorov widths of mixed smoothness spaces]\label{prop:kolm_width_transfer_mixed_cutoff}
    Let $s > 1/2$, $d\ge 2$, and let $\Omega = \prod_{i=1}^d(a_i,b_i)\subset\bR^d$ be a tensor domain. Then
    \begin{align*}
        d_n(B_{\hmix^s(\Omega)})_\infty \asymp \, n^{-s} \, (\log n)^{(d-1)s + 1/2}.
    \end{align*}
\end{prop}
\begin{proof}
    The proof is given in \Cref{app:hmix_example}.
\end{proof}

\begin{rem}[Gelfand widths of mixed smoothness spaces on nonperiodic domains]\label{rem:proj_hmix_gelfand}
    The arguments of \Cref{prop:kolm_width_transfer_mixed_cutoff} again apply verbatim to Gelfand widths, see~\Cref{rem:proj_sobol_gelfand}, so that
    \begin{align*}
        c_n(B_{\hmix^s(\Omega)})_\infty \asymp c_n(B_{\hmix^s(\bT^d)})_\infty \asymp n^{-s+1/2} \, (\log n)^{(d-1) s}
    \end{align*}
follows from the known Gelfand widths in the periodic setting (cf.\ \cite{Dung2018,BilykNeumayerUllrich2026:small_ball_sharp} and \Cref{rem:Kolmogorov_Cb}).
\end{rem}

Combining \Cref{prop:kolm_width_transfer_mixed_cutoff,rem:proj_hmix_gelfand} with the results of \Cref{s:kolm_approach} immediately yields the following projection error bounds for mixed smoothness spaces. We note that using the Gelfand width estimate for the uniform projection error bound saves a $\sqrt{\log n}$-factor when compared to the rate based on Kolmogorov width, cf.\ \Cref{rem:Kolmogorov_Cb}.

\begin{cor}[Width-based projection error bounds for $\hmix^s(\Omega)$] \label{cor:Kolm_proj_bound_hmix}
    Let $s > 1/2$ and $\calH = \hmix^s(\Omega)$, which is a reproducing kernel Hilbert space continuously embedded into $C_b(\Omega)$.
    For each $n\in\bN$, $n\ge 2$, there exists a set $X = \{x_1, \dots, x_m\} \subset \Omega$, $m = 2n$, such that 
    \begin{align*}
    \| I - P_X \|_{\calH\to C_b(\Omega)}\,\lesssim
    \, n^{-s + 1/2} \,(\log n)^{(d-1)s}. 
    \end{align*}
    Furthermore, for a finite measure $\mu$ on $\Omega$, there exists a set $X = \{x_1, \dots, x_m\}$, $m \leq 2n$ such that 
    \begin{align*}
        \| I - P_X \|_{\calH\to L_2(\mu)}\,\lesssim \, n^{-s} \, (\log n)^{(d-1)s + 1/2}.
    \end{align*}
\end{cor}

Under the invariance assumption $\calK \hmix^s(\Omega) \subset \hmix^s(\Omega)$, the projection error bounds of \Cref{cor:Kolm_proj_bound_hmix} yield analogous kernel EDMD error bounds to those in \Cref{c:Kolmogorov_Koop_sobol_kEDMD}. However, invariance is a highly restrictive assumption on spaces of dominating mixed smoothness: There, composition with a general transition map $T$ can require higher-order derivatives of the observable $f$ that are not controlled by the mixed smoothness norm. We illustrate this failure below and subsequently establish more general error bounds by considering mappings between different RKHS.

\subsection{Koopman operator mapping properties on spaces of dominating mixed smoothness} \label{subs:hmix_koop_incl_regularity}

The following basic example illustrates why invariance under $\calK$ generally fails even for first-order mixed smoothness spaces. 

\begin{ex}[Failure of Koopman invariance for mixed smoothness spaces]\label{ex:hmix_invariance_counterex}
    Consider the case $d=2$. For sufficiently smooth functions $f:\Omega\to\bR$ and $T=(T_1,T_2):\Omega\to\Omega$, the chain rule yields
    \begin{align*}
        \partial_{12}(\calK f)
        &= (\partial_{12}T_1)(\partial_1 f)\circ T
         + (\partial_{12}T_2)(\partial_2 f)\circ T \\
        &\quad + (\partial_1T_1)(\partial_2T_1)(\partial_{11}f)\circ T \\
        &\quad + \bigl[(\partial_1T_1)(\partial_2T_2)
                  + (\partial_1T_2)(\partial_2T_1)\bigr](\partial_{12}f)\circ T \\
        &\quad + (\partial_1T_2)(\partial_2T_2)(\partial_{22}f)\circ T.
    \end{align*}
    Thus, for a general map $T$, the mixed derivative $\partial_{12}(\calK f)$ involves the pure second derivatives $\partial_{11}f$ and $\partial_{22}f$, whose existence as $L_2$-functions is not guaranteed by membership in $\hmix^1(\Omega)$.

    To illustrate that this may indeed lead to a failure of Koopman invariance, let $\Omega=(-1,1)^2$ and consider the linear transition map
    \[
        T(x_1,x_2)=\frac{1}{2}(x_1+x_2,x_1-x_2).
    \]
    Note that $T(\Omega)\subset\Omega$ and $T$ is a diffeomorphism onto its image with $|\det DT|=1/2$. The function
    \[
        f(x_1,x_2)=|x_1|^{3/2}
    \]
    belongs to $\hmix^1(\Omega)$ since $\partial_1 f\in L_2(\Omega)$ and $\partial_2 f=\partial_{12}f=0$. However, its Koopman image is given by
    \[
        (\calK f)(x_1,x_2)
        =\left|\frac{x_1+x_2}{2}\right|^{3/2}.
    \]
    Away from the line $x_1+x_2=0$, we have
    \[
        \partial_{12}(\calK f)(x_1,x_2)
        =\frac{3}{16}\left|\frac{x_1+x_2}{2}\right|^{-1/2}.
    \]
    Since this expression is not square-integrable over $\Omega$, we conclude that $\calK f\notin\hmix^1(\Omega)$. Hence, even linear transition maps may fail to preserve spaces of dominating mixed smoothness.
\end{ex}

\Cref{ex:hmix_invariance_counterex} suggests that, in general, $f \in \hmix^2(\Omega)$ is only sufficient for $\calK f \in \hmix^1(\Omega)$, that is $\calK \hmix^2(\Omega) \subset \hmix^1(\Omega)$, wherein a factor of $d=2$ in the smoothness parameter is lost. 
Via Sobolev space invariance under $\calK$, we can generalize this relation and establish a basic mapping property of the Koopman operator on $\hmix$-spaces, constituting a ``worst-case loss of smoothness'' by Koopman composition. 

\begin{thm}[Worst-case $\hmix$-mapping property of the Koopman operator]\label{t:koop_inclusions_naive}
    Let $\ell \in \bN$ with $\ell > d/2$, and let $T \in C_b^{\ell}(\Omega, \Omega)$ satisfy \Cref{a:transition_det_cond}. 
    Then we have the inclusions
    \begin{align}\label{e:hmix_inclusion_l}
    \calK \hmix^\ell(\Omega) \subset \calK H^\ell(\Omega) \subset H^\ell(\Omega) \subset \hmix^{\lfloor \ell/d \rfloor}(\Omega).
    \end{align}
    In particular, for $\ell = j d$, $j \in \bN$, we have $\calK \hmix^{\ell}(\Omega) \subset \calK H^{\ell}(\Omega) \subset H^{\ell}(\Omega) \subset \hmix^{j}(\Omega)$.
\end{thm}
\begin{proof}
The first inclusion in \eqref{e:hmix_inclusion_l} holds because of $\hmix^{\ell}(\Omega) \subset H^{\ell}(\Omega)$, while $\calK H^{\ell}(\Omega) \subset H^{\ell}(\Omega)$ is precisely the statement that Sobolev spaces are invariant under the Koopman operator \cite[Theorem 4.2]{Koeh2025}, which holds under \Cref{a:transition_det_cond}. For the final inclusion, note that all $\bsalpha \in \{0, \dots, \lfloor \ell/d \rfloor \}^d$ satisfy $|\bsalpha| \leq d \,\lfloor \ell/d\rfloor \leq \ell$, hence for all those multi-indices $\bsalpha$ and $f \in H^{\ell}(\Omega)$ we have $D^\bsalpha f \in L_2(\Omega)$. 
\end{proof}

The embeddings $\hmix^\ell(\Omega)\subset H^\ell(\Omega)$ and $H^{dj}(\Omega)\subset\hmix^j(\Omega)$ used in \Cref{t:koop_inclusions_naive} cannot be improved in general. 
In the special case that $\ell = d j$, $H^{\ell}(\Omega)$ is the smallest-order Sobolev space that guarantees $D^{(j, \dots, j)}f \in L_2(\Omega)$, which must hold for $f \in \hmix^{j}(\Omega)$. Analogously, $\hmix^{\ell}(\Omega)$ is the lowest-order mixed smoothness space that is still contained in $H^\ell(\Omega)$, as instanced by the requirement $D^{(\ell,0,...0)} f \in L_2(\Omega)$. However, it has been noted that in the inclusion $H^{dj}(\Omega) \subset \hmix^{j}(\Omega) \subset H^{j}(\Omega)$, the mixed smoothness space is much ``closer'' to the space on its left-hand side than to the space on its right-hand side, as is reflected in the approximation numbers of the corresponding spaces \cite{KuehnSickelUllrich2015:mixed_smoothness_d_torus}.    

\Cref{t:koop_inclusions_naive} suggests that, for general transition map $T$, the loss of mixed smoothness under $\calK$ scales with space dimension $d$. However, sharpness only holds for ``worst-case'' transition maps where the highest-order pure derivatives of $f \in \hmix^\ell(\Omega)$ actually appear in the mixed derivatives of $\calK f = f \circ T$. By a multivariate chain rule argument, structural properties on $T$, particularly the dependence of its components on the $d$ variables of the state space, characterize the behavior of mixed smoothness spaces under Koopman composition. 

For this, we invoke Faà di Bruno's (multivariate) formula \cite[Theorem 2.1]{Cons1996} for an explicit expression of the (classical) derivatives of the composition $\calK f = f \circ T$. For $f: \bR^d \to \bR$ and $T: \bR^d \to \bR^d$ of sufficient smoothness, and $\bsalpha = (\alpha_1, \dots, \alpha_d)\in \{0, \dots, \ell\}^d$, it holds that
\begin{align}\label{e:faa_di_bruno_multivar}
    D^\bsalpha (f \circ T)(x) = \sum_{1 \leq |\bsbeta| \leq |\bsalpha|} (D^\bsbeta f)(T(x)) \sum_{\bsalpha, \bsbeta, \bsgamma} C_{\bsalpha, \bsbeta, \bsgamma} \prod_{r=1}^{|\bsbeta|} D^{\bsgamma^{(r)}} T_{i_r}(x),
\end{align}
where the appearing terms satisfy
\begin{enumerate}[label=(\roman*)]
    \item $C_{\bsalpha, \bsbeta, \bsgamma} > 0$ are constants depending on the multi-indices $\bsalpha, \bsbeta, \bsgamma \in \bN_0^d$;
    \item $\bsgamma^{(r)} \neq 0$, and $\bsgamma^{(1)} + \dots + \bsgamma^{(|\bsbeta|)} = \bsalpha$ for given $\bsalpha, \bsbeta$; 
    \item the indices $i_r \in \{1, \dots, d\}$ are such that each $i$ appears exactly $\beta_i$ times.
\end{enumerate}

In the following, we formulate Koopman inclusions of the form $\calK \hmix^{\ell_1}(\Omega) \subset \hmix^{\ell_2}(\Omega)$, where the relation between $\ell_1, \ell_2 \in \bN$ depends on coordinate mixing properties of $T$. For this, we define an \emph{interaction degree} or \emph{coordinate mixing order}.
\begin{defn}[Maximum interaction degree]\label{def:interact_degree_mixing_order}
    Let $T: \Omega \to \Omega, T(x) = (T_1(x), \dots, T_d(x))$ be sufficiently differentiable. For $i = 1, \dots, d$, set $S_i := \{ j \in \{1, \dots, d\}: \partial_{x_j} T_i \not \equiv 0 \}$, and define the \emph{interaction degree}
\begin{align}\label{e:interaction_degree}
    m(T) := \max_{1 \leq i \leq d} |S_i|.
\end{align}
\end{defn}
The quantity $m(T)$ from \Cref{def:interact_degree_mixing_order} measures a sort of ``worst-case interaction degree'' that essentially controls the latter terms appearing in the chain-rule expression~\eqref{e:faa_di_bruno_multivar}. We briefly give some basic examples of interaction degrees in interesting special cases of dynamic maps $T$. 

\begin{ex}[Some interaction degrees]\label{ex:mixed_order_examples}
\begin{enumerate}[label=(\roman*)]
    \item[]
    \item \textbf{Diagonal maps}. For maps of the form $T(x) = \bigl(T_1(x_1), \dots, T_d(x_d)\bigr)$ (or a permutation thereof), we have $m(T) = 1$. 
    \item \textbf{Linear maps}. Assume $T(x) = Ax$ with some constant matrix $\bsA = (a_{ij})_{i,j=1}^d \in \bR^{d \times d}$. We have $T_i(x) = \sum_{j=1}^d a_{ij} x_j$ and $\partial_j T_i(x) = a_{ij}$, so $m(T) = \max_{1 \leq i \leq d} |\{j: a_{ij} \neq 0 \}|$ is the maximum of nonzero entries in a single row of $\bsA$.
    \item \textbf{Discretized heat equation}. Consider the semilinear heat equation
    \[
        \frac{\partial u}{\partial t} = \kappa\frac{\partial^2 u}{\partial x^2}-u^3,
    \qquad \kappa>0,
    \]
in one spatial dimension. We discretize the spatial domain on a uniform grid with spacing $h$, using second-order finite differences,
\[
    \frac{\partial^2 u}{\partial x^2}(x_i,t)
    \approx \frac{u_{i+1}-2u_i+u_{i-1}}{h^2}.
\]
With the state vector $u=(u_1,\dots,u_N)^\top$, this yields the nonlinear ODE
\[
    \dot u=\bsA u-u^{\circ 3},
\]
where $u^{\circ 3}=(u_1^3,\dots,u_N^3)^\top$ denotes the component-wise cube and $\bsA$ is the discrete Laplacian matrix, given by
\[
    \bsA=\frac{\kappa}{h^2}
    \begin{pmatrix}
        -2 & 1 & 0 & \dots \\
        1 & -2 & 1 & \dots \\
        0 & 1 & -2 & \dots \\
        \vdots & & & \ddots
    \end{pmatrix}.
\]
An explicit Euler discretization with time step $\Delta t$ gives
\[
    u^{t+\Delta t}
    =u^t+\Delta t\bigl(\bsA u^t-(u^t)^{\circ 3}\bigr)
    =:T(u^t).
\]
In the resulting (nonlinear) map $T$, each component still depends on at most three state variables, namely the corresponding grid point and its two nearest neighbors. Hence, $m(T)=3$, independently of the number $N$ of spatial discretization points.

    \item \textbf{Integrator chains}. Let $T(x) = (x_2, x_3, \dots, T_d(x_1, \dots, x_d))^\top$ with terminal component function $T_d: \bR^d \to \bR$. Then $m(T) = \max\{1, |\{j: \partial_j T_d \not \equiv 0\}|\}$ is determined by the terminal component $T_d$. 
\end{enumerate}
\end{ex}

The following theorem establishes a mapping property of the Koopman operator on Sobolev spaces of dominating mixed smoothness that is of independent interest beyond Koopman operator approximation. It shows that the loss of mixed smoothness is governed not by the ambient dimension $d$, but by the interaction degree $m(T)$ of the transition map. In particular, for dynamics with local interactions, the guaranteed mixed smoothness of the Koopman image need not deteriorate with increasing dimension.

\begin{thm}[Koopman action on mixed smoothness spaces]\label{t:koop_hmix_inclusion_mixed_order}
    Let $\ell \in \bN$, and let $T \in C_b^{d\ell}(\Omega, \Omega)$ satisfy \Cref{a:transition_det_cond} with interaction degree $m(T) \in \{1, \dots, d\}$, cf.~\Cref{def:interact_degree_mixing_order}. Then we have the inclusion $\calK \hmix^{\ell\,m(T)}(\Omega) \subset \hmix^{\ell}(\Omega)$. In particular, for any $j \in \bN$ with $T\in C_b^{d \lfloor j/m(T) \rfloor}(\Omega,\Omega)$ satisfying \Cref{a:transition_det_cond}, the inclusion $\calK \hmix^j(\Omega) \subset \hmix^{\lfloor j/m(T)\rfloor}(\Omega)$ holds.
\end{thm}
\begin{proof}
Let $\ell \in \bN$ be given and write $T = (T_1, \dots, T_d) \in C_b^{d\ell}(\Omega, \Omega)$. By \Cref{a:transition_det_cond}, $\calK f = f \circ T \in L_2(\Omega)$. Hence, we fix a multi-index $\bsalpha \in \{0, \dots, \ell\}^{d}$, $\bsalpha \neq 0$, and show that for every $f \in \hmix^{\ell m(T)}(\Omega)$, the weak derivative $D^\bsalpha(f \circ T)$ exists and belongs to $L_2(\Omega)$.
Since $\Omega$ is a tensor domain, $C^\infty(\Omega) \cap \hmix^{\ell m(T)}(\Omega)$ is dense in $\hmix^{\ell m(T)}(\Omega)$. Hence, let $(f_n)_{n\in\bN} \subset C^\infty(\Omega) \cap \hmix^{\ell m(T)}(\Omega)$ satisfy $f_n \to f$ in $\hmix^{\ell m(T)}(\Omega)$. By \Cref{a:transition_det_cond}, we also have $f_n\circ T \to f\circ T$ in $L_2(\Omega)$.
For each $n \in \bN$, Faà di Bruno's formula \eqref{e:faa_di_bruno_multivar} gives
\[
    D^\bsalpha(f_n \circ T)(x)
    =
    \sum_{1 \leq |\bsbeta| \leq |\bsalpha|}
    (D^\bsbeta f_n)(T(x))
    \sum_{\bsalpha,\bsbeta,\bsgamma}
    C_{\bsalpha,\bsbeta,\bsgamma}
    \prod_{r=1}^{|\bsbeta|}
    D^{\gamma^{(r)}}T_{i_r}(x),
\]
where the indices $i_r \in \{1,\dots,d\}$ are such that each $i$ appears exactly $\beta_i$ times, and
\[
    \bsgamma^{(1)} + \dots+ \bsgamma^{(|\bsbeta|)} =\bsalpha.
\]
Since the sum is over all admissible choices of $\bsbeta$, $\bsgamma^{(r)} \neq 0$ and $i_r$, for the terms to be well-defined in the limit we need to guarantee that the corresponding derivatives $D^\bsbeta f$ exist. We show this via the following counting argument: Every nonvanishing term satisfies
\begin{align}\label{e:beta_sum_condition}
    \beta_i\leq \sum_{j\in S_i}\alpha_j, \qquad i=1,\ldots,d.
\end{align}
By definition, we have $\beta_i = |\{r \in \{1, \dots, |\beta|\}: i_r = i \}|$. Moreover, since $\bsgamma^{(r)} \neq 0$, we have $|\bsgamma^{(r)}| \geq 1$. Finally, if $D^{\bsgamma^{(r)}}T_i\not\equiv0$, then necessarily
$\operatorname{supp}\bsgamma^{(r)}\subseteq S_i$. Hence
\begin{align*}
    \beta_i = \sum_{\substack{r=1\\i_r=i}}^{|\bsbeta|} 1
    &\leq \sum_{\substack{r=1\\i_r=i}}^{|\bsbeta|}
    |\bsgamma^{(r)}|
    = \sum_{\substack{r=1\\i_r=i}}^{|\bsbeta|}
    \sum_{j\in S_i}\bsgamma_j^{(r)}
    \leq \sum_{j\in S_i}\alpha_j,
\end{align*}
where we used $\sum_r\bsgamma^{(r)}=\bsalpha$. Since $\alpha_j\leq\ell$ and $|S_i|\leq m(T)$, it follows that
\[
    \beta_i\leq \ell |S_i|\leq \ell m(T),
    \qquad i=1,\ldots,d,
\]
and consequently $\max_i\beta_i\leq\ell m(T)$. 
By the definition of $\hmix^{\ell m(T)}(\Omega)$, we therefore have $D^\bsbeta f_n\to D^\bsbeta f$ in $L_2(\Omega)$ for every multi-index $\beta$ occurring in the Faà di Bruno formula. By \Cref{a:transition_det_cond}, also $(D^\bsbeta f_n)\circ T\to(D^\bsbeta f)\circ T$ in $L_2(\Omega)$ holds. Moreover, $T\in C_b^{d\ell}(\Omega,\Omega)$ implies that all derivatives $D^{\bsgamma^{(r)}}T_{i_r}$ occurring above are bounded. Hence, defining
\[
    G_\bsalpha := \sum_{1 \leq |\bsbeta| \leq |\bsalpha|}  (D^\bsbeta f)\circ T \sum_{\bsalpha,\bsbeta,\bsgamma}  C_{\bsalpha,\bsbeta,\bsgamma} \prod_{r=1}^{|\bsbeta|}  D^{\bsgamma^{(r)}}T_{i_r},
\]
we obtain $D^\bsalpha(f_n\circ T)\to G_\bsalpha$ in $L_2(\Omega)$.
In particular, $G_\bsalpha\in L_2(\Omega)$. Finally, for every $\varphi\in C_c^\infty(\Omega)$, the classical derivative formula for $f_n\circ T$ gives
\[
    \int_\Omega (f_n\circ T)D^\bsalpha\varphi\,dx  =
    (-1)^{|\bsalpha|} \int_\Omega D^\bsalpha(f_n\circ T)\varphi\,dx.
\]
Passing to the limit using the $L_2$-convergences above yields
\[
    \int_\Omega (f\circ T)D^\bsalpha\varphi\,dx  =  (-1)^{|\bsalpha|} \int_\Omega G_\bsalpha\varphi\,dx.
\]
Thus $G_\bsalpha$ is the weak derivative $D^\bsalpha(f\circ T)$. Since $\bsalpha\in\{0,\ldots,\ell\}^d$ was arbitrary, we conclude that $f\circ T\in\hmix^\ell(\Omega)$, i.e., $\calK\hmix^{\ell m(T)}(\Omega)\subset \hmix^\ell(\Omega)$. 

The special case follows from setting $\ell = \lfloor j / m(T) \rfloor \in \bN$ and noting $\ell m(T) \leq j$, such that $\hmix^j(\Omega) \subset \hmix^{\ell m(T)}(\Omega)$. This implies $\calK \hmix^j(\Omega) \subset \calK \hmix^{\ell m(T)}(\Omega) \subset \hmix^\ell(\Omega)$. Note that in the case $j < m(T)$ we have $\lfloor j/m(T)\rfloor = 0$, for which the stated inclusion $\calK \hmix^j(\Omega) \subset \calK L_2(\Omega) \subset L_2(\Omega) = \hmix^0(\Omega)$ follows directly from \Cref{a:transition_det_cond}.
\end{proof}

We immediately see that in the special case $m(T) = 1$, we get $\hmix^j$-invariance. However, this only holds for essentially ``non-mixing'' maps $T$, i.e., $T$ is a (permutation of a) diagonal map in the sense of \Cref{ex:mixed_order_examples}. In the ``worst case'' of ``full-order mixing'' in $T$, we merely recover the inclusion $\calK \hmix^{dj}(\Omega) \subset \hmix^j(\Omega)$, see \Cref{t:koop_inclusions_naive}. 

\begin{rem}[Smoothness assumption on the transition map]\label{rem:smoothness_ass_trans_mix}
    The assumption $T \in C_b^{d\ell}(\Omega, \Omega)$ in \Cref{t:koop_hmix_inclusion_mixed_order}, while sufficient for existence and boundedness of the derivatives $D^{\bsgamma^{(r)}} T_{i_r}$, can be relaxed. In particular, the proof shows that existence and boundedness of the derivatives $D^{\bsgamma} T_i$, $0 \leq \gamma_j \leq \ell$, where $\supp(\bsgamma) \subset S_i$, is sufficient. A condition that is stronger than the above while still relaxing full $d\ell$-regularity would be the following notion of mixed smoothness:
    \begin{align*}
        T \in (C_\mathrm{mix}^\ell(\Omega))^d, \quad \text{where}\;  C_\mathrm{mix}^\ell(\Omega) := \{u \in C(\Omega): D^\bsalpha u \in C_b(\Omega)~\text{for all } \bsalpha \in \{0, \dots, \ell\}^d \}.
    \end{align*}
\end{rem}

\subsection{Kernel EDMD error bounds for Sobolev spaces of dominating mixed smoothness}\label{subs:hmix_kedmd_bounds}

\Cref{t:koop_hmix_inclusion_mixed_order} now specifies the admissible domain and range choices for the Koopman operator $\calK: \calH_1 \to \calH_2$ acting on mixed smoothness spaces to be well-defined, for example $\calH_1 = \hmix^{\ell m(T)}(\Omega)$ and $\calH_2 = \hmix^\ell(\Omega)$. Consequently, \Cref{t:koop_bound_h1h2} suggests that a kernel EDMD approximation requires two sampling sets $X_1, X_2 \subset \Omega$ (and corresponding approximation spaces $V_{X_1}, V_{X_2}$) and projection error rates in two different RKHS. The resulting total error rate hence consists of two differently decaying error contributions, with the slower decay in the less smooth range space.

For notational convenience, we refrain from using additional indices in the orthogonal projections corresponding to different (mixed smoothness) RKHS. We write $P_X$ for the $\hmix^j(\Omega)$-orthogonal projection onto $V_X = \linspan \{k_{\hmix^j(\Omega)}(x, \cdot): x \in X\}$ when the ambient RKHS is clear from context.

\begin{thm}[Kernel EDMD error bounds between $\hmix$-spaces]\label{t:koop_kEDMD_bounds_hmix_mixed_order}
    Let $\ell \in \bN$, and let $T \in C_b^{d\ell}(\Omega, \Omega)$ satisfy \Cref{a:transition_det_cond} with interaction degree $m(T) \in \{1, \dots, d\}$. Then for every $j \in \{1, \dots, \ell\}$ the associated Koopman operator satisfies $\calK \hmix^{j m(T)}(\Omega) \subset \hmix^j(\Omega)$, and for all $n_1, n_2 \in \bN$, $n_1, n_2 \geq 2$, there exist sets
    \begin{align*}
        X_1 = \{x_1^{(1)}, \dots, x_{m_1}^{(1)}\} \subset \Omega, \;m_1 = 2n_1,\qquad X_2 = \{x_1^{(2)}, \dots, x_{m_2}^{(2)}\} \subset \Omega,\; m_2 = 2n_2,
    \end{align*} 
    such that
    \begin{align*}
        \left\| \calK - P_{X_2} \calK P_{X_1} \right\|_{\hmix^{j m(T)} \to C_b} \lesssim \, \, n_1^{-j m(T) + 1/2}\, (\log n_1)^{(d-1)jm(T)} +  \, n_2^{-j + 1/2}\, (\log n_2)^{(d-1)j}.
    \end{align*}
    In addition, let $\mu$ satisfy \Cref{ass:measure}. 
    Then, for every $n_1, n_2 \in \bN$, $n_1,n_2\ge 2$, there exist sets 
    \begin{align*}
        X_1 = \{x_1^{(1)}, \dots, x_{m_1}^{(1)}\} \subset \Omega, \; m_1 \leq 2n_1,\quad X_2 = \{x_1^{(2)}, \dots, x_{m_2}^{(2)}\} \subset \Omega,\; m_2 \leq 2n_2,
    \end{align*} 
    such that 
    \begin{align*} 
        &\left\| \calK - P_{X_2} \calK P_{X_1} \right\|_{\hmix^{j m(T)} \to L_2(\mu)}\lesssim\, \,n_1^{-j m(T)}\, (\log n_1)^{(d-1)j m(T) +1/2} + \,  n_2^{-j}\, (\log n_2)^{(d-1)j +1/2}.
    \end{align*}
    The constants implied by $\lesssim$ depend on $j$, $m(T)$, $d$, $\Omega$, $\mu$, and the respective Koopman operator norms.
\end{thm}
\begin{proof}
    $\calK: \hmix^{j m(T)}(\Omega) \to \hmix^j(\Omega)$ is well-defined and bounded by \Cref{t:koop_hmix_inclusion_mixed_order}.
    With the bound from \Cref{t:koop_bound_h1h2}, we have
    \begin{align*}
        \| \calK - \widetilde \calK \|_{\hmix^{j m(T)} \to C_b} \leq \| I - P_{X_1} \|_{\hmix^{j m(T)} \to C_b} + \| I - P_{X_2} \|_{\hmix^j \to C_b} \, \| \calK \|_{\hmix^{j m(T)} \to \hmix^j}.
    \end{align*}
    Applying the bound from \Cref{cor:Kolm_proj_bound_hmix} to both of the projection errors yields the first claim. The $L_2$-bound follows analogously.
\end{proof}

\begin{rem}[Dominant order and error balancing]
   For given $T$ and $\ell \in \bN$ with $\ell \geq m(T)$, we have $\calK \hmix^\ell(\Omega) \subset \hmix^{\lfloor\ell/m(T)\rfloor}(\Omega)$ by \Cref{t:koop_hmix_inclusion_mixed_order}. The dominant order clearly stems from the projection error in the lower-smoothness space $\hmix^{\lfloor\ell/m(T)\rfloor}(\Omega)$. To balance the errors, one could set $\gamma = \frac{-\ell+1/2}{-\lfloor \ell/m(T)\rfloor + 1/2} \geq 1$. With $n_1 = n$ and $n_2 = \calO(n^\gamma)$ we obtain
   \begin{align*}
       \| \calK - P_{X_2} \calK P_{X_1} \|_{\hmix^{\ell} \to C_b} \lesssim n^{-\ell + 1/2} (\log n)^{(d-1) \ell}
   \end{align*}
   for sets $|X_1| = 2n$, $|X_2| = \calO(n^\gamma)$. Since $\gamma \approx m(T)$, the number of sampling points in the second set roughly grows like $|X_2| \approx \calO(n^{m(T)})$. 
\end{rem}
 
\begin{rem}[Error rates with isotropic vs.\ mixed smoothness image space]
    Given $\ell > d/2$, the ``worst-case inclusion'' from \Cref{t:koop_inclusions_naive} also gives $\calK \hmix^\ell(\Omega) \subset H^{\ell}(\Omega) \subset H^s(\Omega)$ for any $0 \leq s \leq \ell$. Using the projection error bound from \Cref{cor:Kolm_proj_bound_sobol} in range space then gives
    \begin{align*}
        \| \calK - \widetilde \calK \|_{\hmix^{\ell} \to C_b} \lesssim n_1^{-\ell + 1/2}\, (\log n_1)^{(d-1)\ell} + \| \calK \|_{\hmix^\ell \to H^\ell}\, n_2^{-\ell/d + 1/2}.
    \end{align*}
    In comparison, under the assumption $\ell \geq m(T)$ \Cref{t:koop_kEDMD_bounds_hmix_mixed_order} yields
    \begin{align*}
        \| \calK - \widetilde \calK \|_{\hmix^{\ell} \to C_b} &\lesssim \,n_1^{-\ell + 1/2}\, (\log n_1)^{(d-1)\ell} \\
        &\quad+ \| \calK \|_{\hmix^\ell \to \hmix^{\lfloor \ell/m(T)\rfloor}}\, n_2^{-\lfloor \ell/m(T) \rfloor + 1/2} (\log n_2)^{(d-1)\lfloor \ell / m(T) \rfloor}.
    \end{align*}
    Since $m(T) \leq d$, it will often hold that $\lfloor \ell /m(T) \rfloor \geq \ell/d$, but generally only $\lfloor \ell/m(T) \rfloor + 1 > \ell/d$ is guaranteed. 
    However, the mixed-order-based bounds from \Cref{t:koop_kEDMD_bounds_hmix_mixed_order} are significantly better in cases where $m(T) \ll d$, for instance when $m(T)$ does not depend on space dimension $d$.
\end{rem}

\section{Conclusion}\label{s:conclusion}
We have analyzed the approximation error of EDMD for the Koopman operator through the lens of approximation theory. The key observation is that EDMD amounts to sampling recovery of Koopman images and that, in kernel EDMD, the RKHS-orthogonal projection is optimal in the worst case among all linear recovery operators that use the same function values. 
This allows us to transfer recent bounds for sampling recovery to Koopman operator approximation, such that the achievable error is governed by $n$-widths of the underlying function spaces. How much of this carries over depends on the mapping properties of the Koopman operator, which we have analyzed in three settings. (i) If the RKHS is invariant under the Koopman operator, there exist sets of at most $2n$ sampling points for which the uniform error is bounded, up to constants, by the Gelfand width, and the $L_2$-error by the Kolmogorov width of the RKHS unit ball (\Cref{t:Kolmogorov_Koopman_bound}). 
For surjective dynamics, the corresponding lower bounds establish the rate optimality of kernel EDMD in the uniform norm under a mild regularity assumption on the decay of the Gelfand widths.
For isotropic Sobolev spaces, we have transferred periodic width estimates to nonperiodic domains and obtained explicit rates for arbitrary real smoothness. (ii) If the Koopman operator maps between different RKHS, the error bound consists of one width term for each space. For Sobolev spaces of dominating mixed smoothness, we have quantified the loss of mixed smoothness by the interaction degree of the dynamics and derived bounds whose polynomial orders do not deteriorate with the dimension. (iii) Without any mapping property on the RKHS, a decoupled approximant that separates cheap observable values from expensive snapshot pairs yields a bound that is governed by the Kolmogorov width of the image of the RKHS unit ball under the Koopman operator, once sufficiently many observable values are available. Future work could address constructive counterparts of these existence results, e.g., via greedy or subsampling-based selection of the sampling points \cite{NeumayerPozharskaUllrich2026:greedy_sampling_uniform,BartelSchaeferUllrich2023:constr_subsampling_recovery}, as well as a numerical illustration of the derived rates.

\bibliographystyle{abbrv}
\bibliography{literature}

\appendix
\section{Technical details and proofs}\label{app:proof_material}
In this part, we provide proofs of results that were omitted above. 
\subsection{\texorpdfstring{Proofs of \Cref{s:setup}}{Proofs of Section 2}}\label{app:setup}
\begin{proof}[Proof of \Cref{thm:rkhs_proj_optimality}]

\noindent\ref{item:rkhs_proj_formula}: In the orthogonal projection characterization $P_X f = \bsPhi_X^\top \bsA_{\bsPhi}^\dagger \bsb_{f, \bsPhi}$ (cf.\ \eqref{eq:general_orthogonal_proj_formula}), apply the reproducing property to calculate:
    \begin{align*}
        (\bsA_{\bsPhi})_{i,j} =  \langle \phi_{x_i}, \phi_{x_j}\rangle_\calH = k(x_i, x_j),\quad 
        (\bsb_{f, \bsPhi})_i = \langle f, \phi_{x_i}\rangle_\calH = f(x_i),
    \end{align*}
    which yields $\bsA_{\bsPhi} = \mathbf{K}_X$ and $\bsb_{f, \bsPhi} =\bsf_X$. Since the points in $X$ are pairwise distinct and kernel $k$ is strictly positive definite, $\mathbf{K}_X$ is invertible, and $P_X f = \bsPhi_X^\top \, \mathbf{K}_X^{-1}\bsf_X$ follows. 

    \noindent \ref{item:rkhs_proj_sampling_recovery}: We compute the entries of the matrix ${\bsPsi}_X$ for the particular choice ${\bsPsi} = \bsPhi_X= [\phi_{x_1}, \dots, \phi_{x_m}]^\top$:
    \begin{align*}
        ({\bsPsi}_X)_{i,j} = \psi_j(x_i) = \phi_{x_j}(x_i) = k(x_j, x_i) = k(x_i, x_j),
    \end{align*}
    where we used reproducing property and kernel symmetry. By \eqref{eq:def_sampling_recovery_operator_new}, this gives ${\bsPsi}_X = \mathbf{K}_X$ and $S_{V_X, X} f = P_X f$ for every $f \in \calH$. 

    \noindent \ref{item:rkhs_proj_optimal}: Let $S_X = A\bsf_X$  and $f\in\calH$, and set $g = (I - P_X)f$. By part \ref{item:rkhs_proj_formula}, we have 
    \begin{align*}
        (P_X f)(x) = (\phi_{x_1}(x), \dots, \phi_{x_m}(x)) \mathbf{K}_X^{-1}\bsf_X,
    \end{align*}
    which immediately gives $\mathbf{g}_X =\bsf_X - (P_X f)_X =\bsf_X - \mathbf{K}_X \mathbf{K}_X^{-1}\bsf_X = 0$. Thus, we have \begin{align*}
        S_X(I - P_X)f = S_Xg = A \mathbf{g}_X = 0.
    \end{align*}
    Also, by orthogonality, $\|f\|^2_{\calH} = \|f - P_X f\|^2_\calH + \|P_X f\|^2_\calH = \|g \|^2_\calH + \|P_X f \|^2_\calH$. Hence,
    \begin{align*}
    \sup_{\|f\|_\calH\le 1}\|(I-S_X)f\|_\calX \ge \sup_{\|f\|_\calH\le 1}\|(I-S_X)(I-P_X)f\|_\calX = \sup_{\|f\|_\calH\le 1}\|(I-P_X)f\|_\calX,
    \end{align*}
    which proves the assertion. 
\end{proof}

\subsection{\texorpdfstring{Proofs of \Cref{s:kolm_approach}}{Proofs of Section 3}}\label{app:kolm_approach}

\begin{proof}[Computation of the constants $C_0$ and $C$ in \Cref{t:Kolmogorov_L2}]
    Recall that the near-optimal subspace $V$ depends on $\veps > 0$, which we suppress in the notation for the sake of readability. To compute the constant $C_0 > 0$ in the inequality $\|f - S_{V,X} f \|_{L_2(\mu)} \leq C_0 \cdot \inf_{g \in V} \|f - g\|_\infty$, we mostly follow \cite[Theorems 6.2, 6.3]{BartelSchaeferUllrich2023:constr_subsampling_recovery} with $b=2$. Note that in our notation the indices $n$ and $m$ are interchanged compared to \cite{BartelSchaeferUllrich2023:constr_subsampling_recovery} and that the underlying finite measure is required to be a probability measure, which was incorrectly omitted in \cite[Theorem 6.2]{BartelSchaeferUllrich2023:constr_subsampling_recovery}. Given subspace $V \subset C_b(\Omega)$ and sampling set $X \subset \Omega$, for all $g \in V$ we have
    \begin{align*}
        \|f - S_{V,X } f\|_{L_2(\mu)} \leq \|f - g\|_{L_2(\mu)} + \|g - S_{V,X}f \|_{L_2(\mu)} = \|f - g\|_{L_2(\mu)} + \|S_{V,X}(g - f) \|_{L_2(\mu)}
    \end{align*}
    by triangle inequality\footnote{We also note that in the proof of \cite[Theorem 6.3]{BartelSchaeferUllrich2023:constr_subsampling_recovery} the Pythagorean formula $\|f - S_{V,X} f\|_{L_2(\widetilde{\mu})}^2 = \| f- g\|_{L_2(\widetilde{\mu})}^2 + \|g - S_{V,X}f \|_{L_2(\widetilde{\mu})}^2$ was used incorrectly, since $S_{V,X}$ is not the orthogonal projection in $L_2(\widetilde{\mu})$. The desired inequalities follow nonetheless, as demonstrated above.}. For the first summand, we have the simple inequality $\|f - g\|_{L_2(\mu)} \leq \sqrt{\mu(\Omega)}\|f-g\|_\infty$.
    For the second summand, we define the probability measure $\widetilde{\mu} := \mu/\mu(\Omega)$ on $\Omega$ which then satisfies $\|S_{V,X}(g-f)\|_{L_2(\mu)} = \sqrt{\mu(\Omega)} \|S_{V,X} (f-g)\|_{L_2(\widetilde{\mu})}$.
    By \cite[Theorem 6.2]{BartelSchaeferUllrich2023:constr_subsampling_recovery} with $b=2$, for the $n$-dimensional subspace $V \subset C_b(\Omega)$ there exists a set $X = \{x_1, \dots ,x_m\} \subset \Omega$, $m \leq \lceil bn \rceil = 2n$, such that
    \begin{align*}
        \|S_{V,X}(g - f) \|_{L_2(\widetilde\mu)}^2 \leq \frac{178 (b+1)^2}{(b-1)^3 (1-t)} \frac{1}{n} \sum_{i=1}^m |(S_{V,X}(f-g))(x_i)|^2 
    \end{align*}
    for arbitrary $t \in (0,1)$. We set $C_1 := \frac{178 (b+1)^2}{(b-1)^3 (1-t)}$. The right-hand side is further bounded by
    \begin{align*}
        \frac{C_1}{n} \sum_{i=1}^m |(S_{V,X}(f-g))(x_i)|^2 \leq \frac{C_1}{n} \sum_{i=1}^m |(f-g)(x_i)|^2 
        \leq \frac{2C_1}{m} \sum_{i=1}^m |(f-g)(x_i)|^2 \leq 2C_1 \|f-g\|_\infty^2 
    \end{align*} 
    where we used the fact that $S_{V,X}$ is the orthogonal projection onto $V$ w.r.t.\ the discrete $L_2$-norm induced by the points $X$, thus a contraction, and $m \leq 2n$. 
    This yields
    \begin{align*}
        \|S_{V,X} (g-f) \|_{L_2(\widetilde\mu)} \leq \sqrt{\frac{2 \cdot 178 (2+1)^2}{(2-1)^3 (1-t)}}\|f-g\|_\infty = \sqrt{\frac{3204}{1-t} }\|f-g\|_\infty,
    \end{align*}
    which implies $\|S_{V,X} (g-f) \|_{L_2(\mu)} \leq \sqrt{\mu(\Omega)\cdot 3204/(1-t)} \|f-g\|_\infty$ for all $t \in (0,1)$.
    Since the bounds above hold for all $g \in V$, choosing $t$ small enough such that $3204/(1-t) \leq 3205$ gives
    \begin{align*}
        \|f - S_{V,X}f\|_{L_2(\mu)} &\leq \inf_{g \in V}\left( \sqrt{\mu(\Omega)} \|f-g\|_\infty  +\sqrt{\frac{\mu(\Omega) \cdot3204}{1-t}} \|f-g\|_\infty \right) \\
        &\leq \underbrace{\sqrt{\mu(\Omega)} \left( 1 + \sqrt{3205} \right)}_{\substack{=: C_0}} \inf_{g \in V} \|f-g\|_\infty
    \end{align*}
    for the set $X$ and subspace $V$ constructed according to \cite{BartelSchaeferUllrich2023:constr_subsampling_recovery}. Since $\sqrt{3205} \in (56, 57)$, we conclude $C_0 < 58 \sqrt{\mu(\Omega)} =: C$.
\end{proof}

\begin{proof}[Proof of \eqref{e:Kolmogorov_Cb} in \Cref{rem:Kolmogorov_Cb}]
Let $\veps_1>0$, and choose a subspace $V\in\calV_n(C_b(\Omega))$ such that 
\begin{align*}
    \sup_{f\in B_\calH} \inf_{g\in V} \|f - g\|_\infty\le d_n(B_\calH)_\infty + \veps_1.
\end{align*}
Combining \cite[Proposition 9 and Lemma 11]{Krie2026}, for any $\varepsilon_2> 0$ there exists $X = \{x_1,\ldots,x_{2n}\}\subset\Omega$, such that for all $f\in V$ we have $\|f\|_\infty\le 57(\sqrt{n} + \varepsilon_2) \|f\|_{L_2(\rho)}$, where $\rho = \frac 1{2n}\sum_{k=1}^{2n}\delta_{x_k}$. In particular, $\|f\|_\infty \leq C_1 \|f\|_{L_2(\rho)}$ for $f \in V$ with $C_1 = 57(\sqrt{n}+\varepsilon_2)$. For these points $X$ and subspace $V$, \cite[Lemma 16]{Krie2026} yields $\|f - S_{V,X}f\|_\infty\,\le\,(1 + C_1)\inf_{g\in V}\|g - f\|_\infty$ 
for any $f\in C_b(\Omega)$. Hence,
\begin{align*}
\|I - P_X\|_{\calH\to C_b(\Omega)}
&\le \|I - S_{V,X}\|_{\calH\to C_b(\Omega)} = \sup_{f\in B_\calH}\|f - S_{V,X}f\|_\infty\\
&\le\,(1+C_1)\sup_{f\in B_\calH}\;\inf_{g\in V}\|g - f\|_\infty\,\le\,(1 + 57(\sqrt n+\varepsilon_2))\big(d_n(B_\calH)_\infty + \veps_1\big).
\end{align*}
Choosing $\varepsilon_1, \veps_2 > 0$ small enough and noting that $1 + 57(\sqrt n + \veps_2) \le 58\sqrt n + 57 \veps_2$ finally yields $\|I - P_X\|_{\calH \to C_b(\Omega)} \leq 59 \sqrt{n} d_n(B_\calH)_\infty$. 

\end{proof}

\subsection{\texorpdfstring{Proofs of \Cref{s:decoupled}}{Proofs of Section 4}} \label{app:decoupled}
\begin{proof}[Proof of \Cref{t:decoupled_local}]
  Write $S:=S_{V_\ell,Y_L}$ and put
  \[
    u\;:=\;\calK f-\calK P_{X_m}f\;=\;\calK\big(f-P_{X_m}f\big)\;\in\;C_b(\Omega).
  \]
  Since $S$ is linear,
  \begin{equation}\label{e:decoupled_splitting}
    \calK f-S\,\calK P_{X_m}f \;=\;\big(\calK f-S\,\calK f\big)  \;+\;S\,u.
  \end{equation}
  Only boundedness of $\calK f$ in $L_\infty$ is used below, and $\calK f\in\calH$ is nowhere
  required. Moreover, since $T$ maps $\Omega$ into itself, we have $T(y_i)\in\Omega$ and hence
  \begin{equation}\label{e:decoupled_noise_pointwise}
    |u(y_i)|=\big|\big(f-P_{X_m}f\big)\big(T(y_i)\big)\big|
    \;\le\;\big\|f-P_{X_m}f\big\|_\infty ,\qquad i=1,\ldots,L .
  \end{equation}

  \emph{Part \ref{t:dec:infty}.} By \eqref{e:disc_infty_ls},
  $$\|\calK f-S\,\calK f\|_\infty\le(1+58\sqrt \ell)\inf_{h\in V_\ell}\|\calK f-h\|_\infty\,.$$ Since
  $Su\in V_\ell$, the inequalities \eqref{e:disc_infty_nikol},
  \eqref{e:dec_contraction} and \eqref{e:decoupled_noise_pointwise} give
\begin{equation}
\begin{split}
    \|Su\|_\infty
    &\;\le\;58\sqrt \ell\Big(\frac1L\sum_{i=1}^{L}\big|(Su)(y_i)\big|^2\Big)^{1/2} \;\le\;58\sqrt \ell\Big(\frac1L\sum_{i=1}^{L}\big|u(y_i)\big|^2\Big)^{1/2}\\
    &\;\le\;58\sqrt \ell\Big(\frac1L\sum_{i=1}^{L}\big|f(Ty_i)-P_{X_m}f(Ty_i)\big|^2\Big)^{1/2} \;\le\;58\sqrt \ell\;\|f-P_{X_m}f\|_\infty .
  \end{split}
  \end{equation}
  As $1+58\sqrt\ell\le59\sqrt\ell$ for $\ell\ge1$, this proves
  \eqref{e:decoupled_local_infty}.

  \emph{Part \ref{t:dec:l2}.} By \eqref{e:disc_l2_ls},
  $\|\calK f-S\,\calK f\|_{L_2(\mu)}\le 58\sqrt{\mu(\Omega)}\,\inf_{h\in V_\ell}\|\calK f-h\|_\infty$, and since
  $Su\in V_\ell$, the same three inequalities with \eqref{e:disc_l2_frame} in place of
  \eqref{e:disc_infty_nikol} yield
  $\|Su\|_{L_2(\mu)}\le57 \sqrt{\mu(\Omega)}\,\|f-P_{X_m}f\|_\infty$.
\end{proof}

\begin{proof}[Proof of \Cref{c:decoupled_widths}]
  Let $\veps>0$ and choose $V_\ell$ with $\sup_{f\in B_\calH}\inf_{h\in V_\ell}\|\calK f-h\|_\infty\le d_\ell(\calK B_\calH)_\infty+\veps$, which is possible by the definition of the Kolmogorov width of the bounded set $\calK B_\calH\subset C_b(\Omega)$. Let $Y_L$ be the associated node set from \Cref{l:disc_infty} resp.\ \Cref{l:disc_l2}.

  For the second term, $\sup_{f\in B_\calH}\|f-P_{X_m}f\|_\infty =\|I-P_{X_m}\|_{\calH\to C_b(\Omega)}$, and by \Cref{thm:rkhs_proj_optimality}\,\ref{item:rkhs_proj_optimal}, the operator $P_{X_m}$ is optimal among all linear algorithms using the samples at $X_m$ only, so that   $\inf_{|X|= m}\|I-P_{X}\|_{\calH\to C_b(\Omega)}=g_m^{\mathrm{lin}}(B_\calH)_\infty$.
  By \cite[Theorem 1.1]{UllrichNeumayer2026:sharp_bound_gelfand}, see also Proposition \ref{prop:gelfand_proj_error} above, the latter is at most $\frac{m+1}{m-n+1}c_n(B_\calH)_\infty$, so for $m=2n$ there exists a set $X_m$ with 
  \begin{align*}
      \|I-P_{X_m}\|_{\calH\to C_b(\Omega)} \le \frac{2n+2}{n+1}c_n(B_\calH)_\infty
  = 2c_n(B_\calH)_\infty.
  \end{align*}
  Since $V_\ell$ and $Y_L$ depend on $\veps$, we cannot pass to the limit $\veps\to0$ directly to insert both estimates into \Cref{t:decoupled_local}. Instead, we use the estimates
  \begin{align*}
    \big\|\calK f-S_{V_\ell,Y_L}\calK P_{X_m}f\big\|_\infty
      &\le (1+58\sqrt \ell)\inf_{h\in V_\ell}\|\calK f-h\|_\infty + 58\sqrt \ell\,\big\|f-P_{X_m}f\big\|_\infty,\\
    \big\|\calK f-S_{V_\ell,Y_L}\calK P_{X_m}f\big\|_{L_2(\mu)}
      &\le 58 \sqrt{\mu(\Omega)}\,\inf_{h\in V_\ell}\|\calK f-h\|_\infty + 57\sqrt{\mu(\Omega)}\,\big\|f-P_{X_m}f\big\|_\infty,
  \end{align*}
  established in the proof of \Cref{t:decoupled_local}. For $f\in B_\calH$, inserting the two estimates above (and using the definition of the operator norm) yields the upper bounds $(1+58\sqrt \ell)\big(d_\ell(\calK B_\calH)_\infty+\veps\big)+116\sqrt \ell\,c_n(B_\calH)_\infty$ and $58\sqrt{\mu(\Omega)}\big(d_\ell(\calK B_\calH)_\infty+\veps\big) + 114\sqrt{\mu(\Omega)}\,c_n(B_\calH)_\infty$, respectively. Since $1+58\sqrt \ell\le59\sqrt \ell$, these are bounded by the right-hand sides of \eqref{e:decoupled_width_infty} and \eqref{e:decoupled_width_l2} if $(1+58\sqrt \ell)\,\veps\le2\sqrt \ell\,c_n(B_\calH)_\infty$ and $58\,\veps\le2\,c_n(B_\calH)_\infty$. Such $\veps>0$ exists, since $c_n(B_\calH)_\infty>0$. Indeed, under \Cref{ass:kernel_bounded_continuous} the space $\calH$ is infinite-dimensional, such that $a_n(B_\calH)_\infty>0$, since the operators of rank at most $n$ form a closed set. Hence, $c_n(B_\calH)_\infty>0$ by \eqref{eq:width_comparisons_an_cn_dn}.
\end{proof}

\subsection{\texorpdfstring{Proofs of \Cref{s:sobolev_example}}{Proofs of Section 5}}\label{app:sobolev_example}
\begin{proof}[Proof of \Cref{prop:periodic_kolm_width_sobolev}]
    \cite[(4.18)]{Teml2018} gives the upper bound $d_n(B_{NH^\mathbf{R}_2(\bT^d)})_\infty \lesssim n^{-g(\mathbf{R})}$, where by $NH^\mathbf{R}_2(\bT^d)$ we denote the Besov-Nikolskii space of order $\mathbf{R} = (R_1, \dots, R_d)$, $R_i > 0$ for $i = 1, \dots, d$, and $g(\mathbf{R}) = \left( \sum_{i=1}^d R_i^{-1} \right)^{-1}$. The choice $\mathbf{R} = (s, \dots, s)^\top$ recovers the isotropic Besov-Nikolskii space, in which case $g(R) = s/d$ and $H^s(\bT^d) \subset NH^R_2(\bT^d)$ with $\|f \|_{NH^R_2(\bT^d)} \lesssim \|f \|_{H^s(\bT^d)}$. This yields the upper bound 
    \begin{align*}
        d_n(B_{H^s(\bT^d)})_\infty \lesssim d_n(B_{NH^R_2(\bT^d)})_\infty \lesssim n^{-s/d}.
    \end{align*}
    The lower bound follows immediately from Hölder's inequality, by which $\|f\|_{L_2} \leq \sqrt{|\bT^d|} \|f \|_\infty = \|f \|_\infty$ (since we identify $\bT^d $ with the domain $[-1/2, 1/2]^d$ of Lebesgue measure one), and the classical result for $n$-widths in $L_2$-spaces \cite{Pink1985}, that is, $d_n(B_{H^s(\bT^d)})_\infty \gtrsim d_n(B_{H^s(\bT^d)})_{L_2} \gtrsim n^{-s/d}$, where we used that every $n$-dimensional subspace $V \subset C_b(\bT^d)$ is also a subspace of $L_2(\bT^d)$. 
\end{proof}

\begin{proof}[Proof of \Cref{thm:kolm_width_transfer_sobolev_new_cutoff}]
    By the scaling property of Kolmogorov widths, assume $\Omega \subset [-1/8, 1/8]^d$ without loss of generality. By the classical Sobolev extension theorem, see, e.g., \cite{Adam2003}, there exists a bounded extension operator $E: H^s(\Omega) \to H^s(\bR^d)$. We consider a smooth cutoff function $\psi \in C^\infty(\bR^d, \bR)$ such that $\psi(x) = 1$ for all $x \in [-1/8,1/8]^d$ and $\psi(x) = 0$ for all $x \notin [-1/4, 1/4]^d$, and denote the corresponding cutoff operator by $M$, i.e., $Mf = \psi \cdot f$ for a function $f: \bR^d \to \bR$.  

    Furthermore, consider the periodization operator $\Pi$ from the bounded cube $[-1/4,1/4]^d$ to the periodic domain $\bT^d$, which we identify with $[-1/2,1/2]^d$. We obtain the operator $J = \Pi \circ M \circ E$ which maps Sobolev functions on $\Omega$ to Sobolev functions on $\bT^d$.
    \begin{align*}
        J: H^s(\Omega) \to H^s(\bT^d), \quad \underset{\in H^s(\Omega)}{f} \overset{E}{\longmapsto} \underset{\substack{\in H^s(\bR^d)\\ =f~\text{on}~\Omega}}{Ef} \overset{M}{\longmapsto} \underset{\substack{= f~\text{on}~\Omega \\ = 0~\text{outside}~[-1/4,1/4]^d}} {M(Ef)} \overset{\Pi}{\longmapsto} \underset{\in H^s(\bT^d)}{\Pi (MEf)}.
    \end{align*}
    Since the operators $E$, $M$ and $\Pi$ are all bounded, the composition operator $J$ is also bounded. Furthermore, consider the canonical restriction operator $R: C_b(\bT^d) \to C_b(\Omega)$. Since $d_n(B_{H^s(\Omega)})_\infty = d_n(\mathrm{Id}_\Omega)_\infty$, where $\mathrm{Id}_\Omega: H^s(\Omega) \to C_b(\Omega)$ is the canonical inclusion operator, we consider the factorization
    \begin{align*} 
        \mathrm{Id}_\Omega = R \circ \mathrm{Id}_{\bT^d} \circ J,
    \end{align*}
    where $\mathrm{Id}_{\bT^d}: H^s(\bT^d) \to C_b(\bT^d)$ analogously denotes the canonical inclusion operator on $\bT^d$. By the submultiplicativity of Kolmogorov widths (cf.\ \Cref{rem:s_numbers_properties}), we conclude
    \begin{align*}
        d_n(\mathrm{Id}_\Omega)_\infty = d_n(R \circ \mathrm{Id}_{\bT^d} \circ J)_\infty \leq \underbrace{\|R\|_{C_b(\bT^d) \to C_b(\Omega)}}_{\substack{\leq 1}} \cdot \underbrace{d_n(\mathrm{Id}_{\bT^d})_\infty}_{\substack{\asymp n^{-s/d}}} \cdot \underbrace{\|J\|_{H^s(\Omega) \to H^s(\bT^d)}}_{\substack{< \infty}} \lesssim n^{-s/d}.
    \end{align*}
    To prove the converse inequality, note that $\| g \|_{L_2(\Omega)} \leq |\Omega|^{1/2} \| g \|_{L_\infty(\Omega)}$ for $g \in L_\infty(\Omega)$. Taking the infimum over all approximation spaces of dimension at most $n$ yields the well-known lower bound
    \begin{align*}
        d_n(B_{H^s(\Omega)})_{L_2(\Omega)} \lesssim d_n(B_{H^s(\Omega)})_\infty.
    \end{align*}
    We then apply \cite[Theorem 4.6, eq.\ (4.5)]{Vybi08:widths} with the parameter choices\footnote{\cite[Theorem 4.6]{Vybi08:widths} considers the width of the Besov-space embedding $\mathrm{Id}: B_{p_1, q_1}^{s_1}(\Omega) \to B_{p_2, q_2}^{s_2}(\Omega)$ on a bounded Lipschitz domain $\Omega \subset \bR^d$, which is compact under $s_1 - s_2 > d(\frac{1}{p_1} - \frac{1}{p_2})_+$. In our case, $H^s(\Omega) = B_{2,2}^s(\Omega)$ and $L_2(\Omega) = B_{2,2}^0(\Omega)$ and the compactness condition reduces to $s > 0$. } $s_1 = s > d/2$, $s_2 = 0$, $p_1 = p_2 = q_1 = q_2 = 2$, which gives
    \begin{align*}
        d_n(B_{H^s(\Omega)})_\infty \gtrsim d_n(B_{H^s(\Omega)})_{L_2(\Omega)} \asymp n^{-(s_1 - s_2)/d + (1/p_1 - 1/p_2)_+} = n^{-s/d}
    \end{align*}
    and concludes the proof. 
\end{proof}

\subsection{\texorpdfstring{Proofs of \Cref{s:hmix_example}}{Proofs of Section 6}}\label{app:hmix_example}
\begin{proof}[Proof of \Cref{prop:kolm_width_transfer_mixed_cutoff}]
    Without loss of generality (rescaling, if necessary), assume that $\Omega = \prod_{i=1}^d (a_i, b_i) \subset [-1/8,1/8]^d$, and recall that $\hmix^s(\Omega) = H^s((a_1, b_1)) \, \widehat{\otimes} \, \cdots \, \widehat{\otimes} \, H^s((a_d, b_d))$ \cite{SickelUllrich2009:tensor_product_sobol_besov,SickelUllrich2011:splineinterpol_sparsegrids}. For each $i = 1, \dots, d$, by the Sobolev extension theorem we can choose a bounded extension operator $E_i: H^s((a_i, b_i)) \to H^s(\bR)$ with $(E_if)|_{(a_i, b_i)} =f$. On elementary tensors, we define 
    \begin{align*}
        E := E_1 \,\otimes \, \cdots \, \otimes \, E_d, \quad E(f_1 \otimes \cdots \otimes f_d) = (E_1 f_1) \otimes \cdots \otimes (E_d f_d).
    \end{align*}
    By the Hilbert tensor product property, this extends to a bounded operator
    \begin{align*}
        E: \hmix^s(\Omega) \to \hmix^s(\bR^d), \quad \|E\| \leq \prod_{i=1}^d \|E_i\|,
    \end{align*}
    which, by construction, agrees with the identity after restriction to $\Omega$ on elementary tensors, and hence on finite linear combinations of elementary tensors. Since these linear combinations are dense in $\hmix^s(\Omega)$ (in the $\hmix^s$-norm and hence also in uniform norm), boundedness of $E$ and continuity of the restriction operator imply $(Ef)|_\Omega=f$ for all $f\in\hmix^s(\Omega)$, i.e., $E$ is a bounded extension operator from $\hmix^s(\Omega)$ to $\hmix^s(\bR^d)$.

    We now largely follow the arguments of \Cref{thm:kolm_width_transfer_sobolev_new_cutoff}. Choose a tensor-product cutoff $\psi(x) = \prod_{i=1}^d \psi_i(x_i)$ where each $\psi_i \in C_c^\infty(\bR)$ equals one on $[-1/8,1/8]$ and vanishes on the complement of $[-1/4,1/4]$. Multiplication with this cutoff is bounded in $\hmix^s(\bR^d)$, giving rise to a bounded map $J: \hmix^s(\Omega) \to \hmix^s(\bT^d)$ with $(Jf)|_\Omega = f$. If we additionally consider the (bounded) restriction $R: C_b(\bT^d) \to C_b(\Omega)$, we obtain
    \begin{align*}
        d_n(B_{\hmix^s(\Omega)})_\infty \leq \| R \|_{C_b(\bT^d) \to C_b(\Omega)} \, d_n(B_{\hmix^s(\bT^d)})_\infty \, \|J\|_{\hmix^s(\Omega) \to \hmix^s(\bT^d)} \lesssim n^{-s} \, (\log n)^{(d-1) s + 1/2},
    \end{align*}
    where we used the $s$-number property (cf.\ \Cref{rem:s_numbers_properties}) and \Cref{prop:kolm_width_periodic_hmix}. 

    For the lower bound, we employ a rescaling argument. Writing $l_i=b_i-a_i$, consider an affine map $\Phi:\bT^d\to\overline{\Omega}$, where the $i$-th component of $\Phi$ is given by $(\Phi(y))_i= l_i (y_i+1/2) + a_i$, $i = 1, \dots, d$, and $\bT^d$ is identified with $[-1/2,1/2]^d$ modulo periodicity. For $f\in\hmix^s(\bT^d)$, define $(J_\Omega f)(x) = f(\Phi^{-1}(x))$, $ x\in\Omega$, where $f$ is understood as its periodic representative on $\bR^d$. By the tensor-product structure of the mixed smoothness spaces, the one-dimensional rescaling operators $J_i:H^s(\bT)\to H^s((a_i,b_i))$ defined by $(J_i f)(x)=f(\frac{x-a_i}{l_i} - \frac{1}{2})$ are bounded, hence their tensor product
    \begin{align*}
        J_\Omega=J_1\otimes\cdots\otimes J_d: \hmix^s(\bT^d)\to\hmix^s(\Omega)
    \end{align*}
    is also bounded by the Hilbert space tensor product characterization of $\hmix^s(\Omega)$.
    Now consider the affine pullback $U_\Omega:C_b(\Omega)\to L_\infty(\bT^d), (U_\Omega g)(y)=g(\Phi(y))$, which is an isometry.\footnote{We use $L_\infty(\bT^d)$ as the target space since the pullback $g\mapsto g\circ\Phi$ is not, in general, a map from $C_b(\Omega)$ into $C_b(\bT^d)$, as continuity across opposite faces of the fundamental domain is not guaranteed.} Denoting the canonical embeddings by $\mathrm{Id}_\Omega:\hmix^s(\Omega)\to C_b(\Omega)$ and $\mathrm{Id}_{\bT^d}:\hmix^s(\bT^d)\to L_\infty(\bT^d)$, we obtain the factorization $\mathrm{Id}_{\bT^d} = U_\Omega\circ\mathrm{Id}_\Omega\circ J_\Omega$. By the submultiplicativity of Kolmogorov widths, it follows that
    \begin{align*}
        d_n(B_{\hmix^s(\bT^d)})_\infty \leq \|U_\Omega\|\,  d_n(B_{\hmix^s(\Omega)})_\infty\, \|J_\Omega\| \lesssim d_n(B_{\hmix^s(\Omega)})_\infty.
\end{align*}
Together with the previously established upper bound, this
concludes the proof.
\end{proof} 

\end{document}